\documentclass[14pt]{article}
\usepackage[a4paper, margin = 3cm]{geometry}
\usepackage{amsmath, amssymb, amsthm, bbm, tikz-cd, url, hyperref}
\usepackage{thmtools}
\usepackage[affil-it]{authblk}

\usepackage{amsmath, amsthm, stmaryrd, amsfonts, cleveref, tikz-cd, enumitem, braket}
\usepackage{multicol}

\newcommand{\ind}{\leavevmode{\parindent=15pt\indent}}

\usepackage{aliascnt}

\makeatletter
\newcommand{\newsharedtheorem}[3]{%
  \@ifpackageloaded{thmtools}%
    {\newtheorem{#1}[theorem]{#2}}%
    {\newaliascnt{#1}{theorem}%
     \newtheorem{#1}[#1]{#2}%
     \aliascntresetthe{#1}}%
  \Crefname{#1}{#2}{#3}%
  \expandafter\def\csname #1autorefname\endcsname{#2}%
}
\makeatother

\theoremstyle{plain} 
\newtheorem{theorem}{Theorem}[section]
\newtheorem*{theorem*}{Theorem}
\newsharedtheorem{corollary}{Corollary}{Corollaries}
\newtheorem*{corollary*}{Corollary}
\newsharedtheorem{proposition}{Proposition}{Propositions}
\newtheorem*{proposition*}{Proposition}
\newsharedtheorem{lemma}{Lemma}{Lemmas}
\newtheorem*{lemma*}{Lemma}
\newsharedtheorem{fact}{Fact}{Facts}
\newtheorem*{fact*}{Fact}
\newsharedtheorem{conjecture}{Conjecture}{Conjectures}
\newtheorem*{conjecture*}{Conjecture}
\newsharedtheorem{criterion}{Criterion}{Criteria}
\newtheorem*{criterion*}{Criterion}
\newsharedtheorem{assertion}{Assertion}{Assertions}
\newtheorem*{assertion*}{Assertion}
\newsharedtheorem{lem_def}{Lemma-Definition}{Lemma-Definitions}
\newtheorem*{lem_def*}{Lemma-Definition}
\newsharedtheorem{prop_def}{Proposition-Definition}{Proposition-Definitions}
\newtheorem*{prop_def*}{Proposition_Definition}
\newsharedtheorem{thm_def}{Theorem-Definition}{Theorem-Definitions}
\newtheorem*{thm_def*}{Theorem-Definition}

\theoremstyle{definition} 
\newsharedtheorem{example}{Example}{Examples}
\newtheorem*{example*}{Example}
\newsharedtheorem{examples}{Examples}{Examples}
\newtheorem*{examples*}{Examples}
\newsharedtheorem{definition}{Definition}{Definitions}
\newtheorem*{definition*}{Definition}
\newsharedtheorem{condition}{Condition}{Conditions}
\newtheorem*{condition*}{Condition}
\newsharedtheorem{problem}{Problem}{Problems}
\newtheorem*{problem*}{Problem}
\newsharedtheorem{exercise}{Exercise}{Exercises}
\newtheorem*{exercise*}{Exercise}
\newsharedtheorem{algorithm}{Algorithm}{Algorithms}
\newtheorem*{algorithm*}{Algorithm}
\newsharedtheorem{subroutine}{Subroutine}{Subroutines}
\newtheorem*{subroutine*}{Subroutine}
\newsharedtheorem{question}{Question}{Questions}
\newtheorem*{question*}{Question}
\newsharedtheorem{axiom}{Axiom}{Axioms}
\newtheorem*{axiom*}{Axiom}
\newsharedtheorem{property}{Property}{Properties}
\newtheorem*{property*}{Property}
\newsharedtheorem{assumption}{Assumption}{Assumptions}
\newtheorem*{assumption*}{Assumption}
\newsharedtheorem{hypothesis}{Hypothesis}{Hypotheses}
\newtheorem*{hypothesis*}{Hypothesis}

\theoremstyle{remark} 
\newsharedtheorem{remark}{Remark}{Remarks}
\newsharedtheorem{remarks}{Remarks}{Remarks}
\newtheorem*{remark*}{Remark}
\newsharedtheorem{note}{Note}{Notes}
\newtheorem*{note*}{Note}
\newsharedtheorem{scholium}{Scholium}{Scholia}
\newtheorem*{scholium*}{Scholium}
\newsharedtheorem{notation}{Notation}{Notations}
\newtheorem*{notation*}{Notation}
\newsharedtheorem{claim}{Claim}{Claims}
\newtheorem*{claim*}{Claim}
\newsharedtheorem{summary}{Summary}{Summaries}
\newtheorem*{summary*}{Summary}
\newsharedtheorem{acknowledgment}{acknowledgment}{acknowledgments}
\newtheorem*{acknowledgment*}{acknowledgment}
\newsharedtheorem{acknowledgement}{acknowledgement}{acknowledgements}
\newtheorem*{acknowledgement*}{acknowledgement}
\newsharedtheorem{case}{Case}{Cases}
\newtheorem*{case*}{Case}
\newsharedtheorem{conclusion}{Conclusion}{Conclusions}
\newtheorem*{conclusion*}{Conclusion}
\makeatletter
\def\thmheadbrackets#1#2#3{%
  \thmname{#1}\thmnumber{\@ifnotempty{#1}{ }\@upn{#2}}%
  \thmnote{ {\the\thm@notefont[#3]}}}
\makeatother

\newtheoremstyle{brackets}
  {}
  {}
  {\itshape}
  {}
  {\bfseries}
  {.}
  { }
  {\thmheadbrackets{#1}{#2}{#3}}

\theoremstyle{brackets}
\newsharedtheorem{theorembrackets}{Theorem}{Theorems}
\newtheorem*{theorembrackets*}{Theorem}

\makeatletter
\def\thmheadnoparens#1#2#3{%
  \thmname{#1}\thmnumber{\@ifnotempty{#1}{ }\@upn{#2}}%
  \thmnote{ {\the\thm@notefont#3}}}
\makeatother

\newtheoremstyle{noparens}
  {}
  {}
  {\itshape}
  {}
  {\bfseries}
  {.}
  { }
  {\thmheadnoparens{#1}{#2}{#3}}

\theoremstyle{noparens}
\newsharedtheorem{theoremnoparens}{Theorem}{Theorems}
\newtheorem*{theoremnoparens*}{Theorem}

\usepackage{xparse}
\DeclareDocumentCommand{\newmathcommand}{mO{0}m}{%
  \expandafter\let\csname old\string#1\endcsname=#1
  \expandafter\newcommand\csname new\string#1\endcsname[#2]{#3}
  \DeclareRobustCommand#1{%
    \ifmmode
      \expandafter\let\expandafter\next\csname new\string#1\endcsname
    \else
      \expandafter\let\expandafter\next\csname old\string#1\endcsname
    \fi
    \next
  }%
}

\newcommand{\C}{\mathbb{C}}

\newmathcommand{\H}{{\mathbb{H}}}

\newcommand{\K}{\mathbb{K}}
\newmathcommand{\L}{\mathbb{L}}

\newmathcommand{\O}{\mathbb{O}}
\newmathcommand{\P}{\mathbb{P}}

\newcommand{\R}{\mathbb{R}}
\newmathcommand{\S}{\mathbb{S}}

\newcommand{\Z}{\mathbb{Z}}
\newcommand{\Ac}{\mathcal{A}}

\newcommand{\Gc}{\mathcal{G}}

\newcommand{\Ic}{\mathcal{I}}

\newcommand{\Lc}{\mathcal{L}}
\newcommand{\Mc}{\mathcal{M}}

\newcommand{\Pc}{\mathcal{P}}

\newcommand{\Uc}{\mathcal{U}}

\newcommand{\Af}{\mathfrak{A}}

\DeclareMathOperator{\face}{face}

\DeclareMathOperator{\spn}{span}

\DeclareMathOperator{\Inw}{Int}

\newmathcommand{\deg}{\operatorname{deg}}

\DeclareMathOperator{\Aut}{Aut}

\DeclareMathOperator{\Ad}{Ad}

\newmathcommand{\Big}{{\mathrm{Big}}}

\DeclareMathOperator{\hull}{hull}

\DeclareMathOperator{\co}{co}

\DeclareMathOperator{\JB}{JB}

\DeclareMathOperator{\OZ}{OZ}
\DeclareMathOperator{\IZ}{IZ}
\DeclareMathOperator{\MZ}{MZ}
\DeclareMathOperator{\tr}{tr}

\newmathcommand{\dv}{\operatorname{div}}
\newmathcommand{\inw}{\operatorname{int}}

\newmathcommand{\epi}{\operatorname{epi}}
\newmathcommand{\diam}{\operatorname{diam}}
\newmathcommand{\diag}{\operatorname{diag}}
\newmathcommand{\regn}{\operatorname{regn}}
\newmathcommand{\relinw}{\operatorname{relint}}

\newmathcommand{\char}{\operatorname{char}}
\DeclareMathOperator{\Spec}{Spec}
\DeclareMathOperator{\Id}{Id}

\newmathcommand{\unr}{\mathrm{unr}}

\newcommand{\1}{\mathbbm{1}}

\newmathcommand{\Un}{\operatorname{Un}}

\newmathcommand{\sl}{\mathfrak{s}\mathfrak{l}}

\DeclareMathOperator{\aut}{\mathfrak{a}\mathfrak{u}\mathfrak{t}}
\DeclareMathOperator{\intl}{\mathfrak{i}\mathfrak{n}\mathfrak{t}}

\newmathcommand{\un}{\mathfrak{u}}
\newmathcommand{\su}{\mathfrak{s}\mathfrak{u}}

\makeatletter
\renewcommand{\@cite}[2]{[{#1\if@tempswa ,\nobreakspace #2\fi}]}
\makeatother

\makeatletter
\def\@maketitle{%
  \newpage
  \null
  \vskip 2em%
  \begin{center}%
  \let \footnote \thanks
    {\Large\bfseries \@title \par}%
    \vskip 1.5em%
    {\normalsize
      \lineskip .5em%
      \begin{tabular}[t]{c}%
        \@author
      \end{tabular}\par}%
    \vskip 1em%
    {\normalsize \@date}%
  \end{center}%
  \par
  \vskip 1.5em}
  
\makeatother

\title{\sc \huge A generalization of Kadison's anti-lattice theorem}

\author{Mark Roelands%
\thanks{Email: \texttt{m.roelands@math.leidenuniv.nl}}}
\affil{Mathematical Institute, Leiden University, 2300 RA Leiden,
The Netherlands}

\author{Samuel Tiersma%
\thanks{Email: \texttt{s.j.tiersma@math.leidenuniv.nl}}}
\affil{Mathematical Institute, Leiden University, 2300 RA Leiden,
The Netherlands}

\begin{document}

\date{}
\maketitle
\vspace{-5mm}
\vspace{-5mm}

\begin{abstract}
\noindent
Kadison's anti-lattice theorem asserts that a von Neumann algebra $\Mc$ is a factor if and only if its self-adjoint part $\Mc_{sa}$ is an anti-lattice, that is, two elements in $\Mc_{sa}$ admit an infimum only when they are comparable. We generalize this theorem in several directions. First, to the setting of JB-algebras: a JB-algebra is prime if and only if it is an anti-lattice. Second, we show that non-trivial infima of finite subsets of a prime JB-algebra do not exist. Third, we show that prime JB-algebras are joint-disjointness-free.\\
\ind For this purpose, we give a functional representation of the Riesz completion of approximate order unit spaces in terms of pure states. Moreover, we prove that unital JB-algebras have sufficiently many inner automorphisms in the sense of Alfsen--Andersen.\\
\ind Finally, we describe the order centre of a (non-unital) JB-algebra, and show it agrees with the ideal centre, the multiplier centre and the bounded continuous functions on its spectrum.
\end{abstract}





\section{Introduction}\label{IntroSect}
Algebraic properties of a C*-algebra $\Ac$ are intimately related to order-theoretic properties of its self-adjoint part $\Ac_{sa} := \{x\in \Ac: x^* = x\}$, ordered by the cone $\Ac_+ := \{x^2: x \in \Ac_{sa}\}$. Sherman \cite{Sher51} showed that a C*-algebra $\Ac$ is commutative if and only if $\Ac_{sa}$ is lattice-ordered, i.e.\ every pair in $\Ac_{sa}$ has an infimum. Kadison examined in his seminal work \cite{KadAL} the `vestiges of lattice structure' which may remain in a noncommutative C*-algebra. He called an ordered vector space $E$ an \emph{anti-lattice} if the infimum of $\{x,y\}\subset E$ exists if and only if $x\le y$ or $y\le x$. 
He showed that a von Neumann algebra $\Mc$ is a factor if and only if $\Mc_{sa}$ is an anti-lattice. Later, Archbold showed that a C*-algebra $\Ac$ is prime if and only if $\Ac_{sa}$ is an anti-lattice \cite[Thm.\ 3.7]{Archbold}.\\
\ind Assume $\Ac$ is a prime C*-algebra. Archbold's result implies that a two-element subset of $\Ac_{sa}$ has an infimum only in the trivial case where it has a smallest element. A natural follow-up question is whether it is possible for an arbitrary finite subset of $\Ac_{sa}$ to have a non-trivial infimum. We show this is not possible: a finite subset of $\Ac_{sa}$ has an infimum only when it has a smallest element.\\
\ind Moreover, we will prove that $\Ac_{sa}$ is \emph{disjointness-free}, that is, if $x,y\in \Ac_{sa}$ are disjoint \cite{vGKDisj} in the sense that the sets $\{x+y, -x-y\}$ and $\{x-y,y-x\}$ have the same upper bounds in $\Ac_{sa}$, then $x=0$ or $y=0$. We also prove the analogous property for arbitrary finite subsets, called joint-disjointness-freeness.\\
\ind In fact, we will prove these results for JB-algebras, which generalize the self-adjoint parts of C*-algebras and provide a versatile framework to study their order structure. A \emph{JB-algebra} is a real Banach space $A$ with a commutative bilinear product
$\circ $ satisfying the \emph{Jordan identity} $$x^2 \circ (y \circ x) = (x^2 \circ y) \circ x$$
and whose norm obeys $\lVert x\circ y\rVert \le \lVert x\rVert \lVert y\rVert$ and $\lVert x\rVert^2 \le \lVert x^2+y^2\rVert$ for all $x,y\in A$. If $\Ac$ is a C*-algebra, then $A := \Ac_{sa}$ is a JB-algebra for the Jordan product $x \circ y := \frac{1}{2}(xy+yx)$. Therefore, the equivalences in our main theorem mutatis mutandis hold for the self-adjoint parts of C*-algebras as well (in which case (i) $\iff$ (ii) and (i) $\iff$ (vi) are Archbold's resp.\ Kadison's results, as the analogues of von Neumann algebras for JB-algebras are called \emph{JBW-algebras}). We discuss conditions (iii), (iv) and (v) further below.

\begin{theorem}\label{INTROJBAL}Let $A \neq 0$ be a JB-algebra. Then the following are equivalent:
\begin{enumerate}
    \item $A$ is prime;
    \item $A$ is an anti-lattice;
    \item $A$ is joint-disjointness-free;
    \item for each countable set $F \subset A \setminus \{0\}$ there is a \emph{pure} state $\psi$ on $A$ with $\psi(x)\neq 0$ for all $x \in F$;
    \item the irreducible spectrum $\hat{A}$ of $A$ is an irreducible topological space;
\end{enumerate}
If $A$ is a JBW-algebra, these statements are further equivalent to:
\begin{enumerate}[start=6]
    \item $A$ is a factor.
\end{enumerate}
\end{theorem}

We also study the order centre of JB-algebras. For a directed ordered Banach space $E$, the \emph{order centre} $\OZ(E)$ is the order ideal generated by $\Id_E$ in the ordered vector space $\Lc(E)$ of bounded operators on $E$. It has been shown in \cite[Thm.\ 8.12]{KaRovG} that the order centre of a unital JB-algebra is isomorphic to its algebraic centre $Z(A)$. For a possibly non-unital JB-algebra, the order centre may be described in any of the following ways, cf.\ \Cref{OZThm}.

\begin{theorem}\label{IntroOZTHM} Let $A$ be a JB-algebra. Then there exist natural isometric lattice isomorphisms between the following AM-spaces with unit:
\begin{enumerate}[label={\upshape(\alph*)}]
    \item the order centre $\OZ(A) := \{T\in \Lc(A): -\lambda \Id_A \le T \le \lambda \Id_A\text{ for some }\lambda>0\}$;
    \item the ideal centre $\IZ(A) := \{w \in Z(A^{**}): w \circ A \subset A\}$;
    \item the multiplier centre $\MZ(A) := \{T \in \Lc(A): T(x \circ y) = x \circ T(y)\text{ for all }x,y\in A\}$;
    \item the space $C_b(\hat{A})$ of bounded continuous functions on the irreducible spectrum $\hat{A}$.
\end{enumerate}
\end{theorem}
The isomorphism between (a) and (d) is deduced from a work by Wils \cite{Wils} describing the order centre of GM-spaces. Dixmier introduced the ideal centre for C*-algebras \cite{IdealCentre} and proved that (b) and (d) are isomorphic. The last isomorphism, between (c) and (d), may be viewed as a version of the Dauns--Hoffman theorem for JB-algebras. Our arguments are mostly adaptations of those for C*-algebras and relatively short in comparison with our principal result, \Cref{INTROJBAL}, to which we now return.\\

The proof of \Cref{INTROJBAL} relies on the theory of the Riesz completion of an Archimedean directed ordered vector space $E$ (or more generally, pre-Riesz space $E$). The \emph{Riesz completion} of $E$ is a suitable embedding $\iota\colon E \to E^{\rho}$ of $E$ into a vector lattice $E^{\rho}$ which preserves all suprema. By \cite[Thm.\ 4.1]{vGKDisj}, $x, y \in E$ are disjoint if and only if $|\iota(x)|\wedge |\iota(y)|=0$ in $E^{\rho}$. By extension, we say that $x_1, \ldots, x_n \in E$ are \emph{jointly disjoint} in $E$ if $\bigwedge_{i=1}^n |\iota(x_i)| = 0$ in the vector lattice $E^{\rho}$. We call $E$ \emph{joint-disjointness-free} if $x_1,\ldots,x_n \in E$ being jointly disjoint implies $x_i=0$ for some $i$, as in condition (iii).\\
\ind In order to study disjointness and the existence of infima in $E$, it would be desirable to have an explicit description of its Riesz completion, but one is not known in general. However, for order unit spaces $E$ such as unital JB-algebras, a functional representation of the Riesz completion in terms of pure states was given in \cite[Thm.\ 10]{KaLevG}. In \Cref{JBVLC}, we give a similar representation for the class of \emph{approximate order unit spaces} studied by Ng in \cite{NgDual}, which includes each (non-unital) JB-algebra $A$.
Consequently, $x_1, \ldots, x_n \in A$ are jointly disjoint if and only if
for each pure state $\psi$ there exists $i \in \{1, \ldots, n\}$ such that $\psi(x_i) = 0$. The analogous statement for countable subsets is
false, since $\inf\{\frac{1}{n}a : n \in \Z_{>0}\} = 0$ for each
non-zero $a \in A_+$. Nevertheless, if $A$ is prime, we will show that (iv) holds.


\ind Each JB-algebra $A$ has an injective \emph{atomic representation}
\begin{equation}
A \to A^{**}_{at} := \bigoplus\nolimits_{c\in \hat{A}} A^{**}_c,\quad x \mapsto (c \circ x)_{c\in \hat{A}},
\end{equation}
where $\hat{A}$ is the set of central projections $c$ in $A^{**}$ for which $A^{**}_c$ is an atomic JBW-factor. We will call $\hat{A}$ the \emph{irreducible spectrum} of $A$ since its points correspond to isomorphism classes of irreducible representations of $A$, cf.\ \Cref{NewLem}. The set $\hat{A}$ is endowed with the \emph{Jacobson topology}, for which the closed sets are $\hull(D) := \{c\in \hat{A}: c \circ D \subset \{0\}\}$ for $D \subset A$. We also define the \emph{primitive spectrum} $\check{A}$ of $A$ as the set of kernels of irreducible representations endowed with the hull-kernel topology and show in \Cref{T0Q} that $\check{A}$ is the largest $T_0$-quotient of $\hat{A}$.\\
\ind A non-empty topological space $X$ is called \emph{irreducible} if it is not the union of two proper closed subsets. Note that a reduced commutative ring $R$ is prime (equivalently, an integral domain) if and only if its Zariski spectrum $\Spec R$ is irreducible, and (i) $\iff$ (v) is the analogue of this fact for JB-algebras.\\
\ind In \Cref{disjElem} we prove that elements $x_1,\ldots, x_n\in A$ are jointly disjoint in $A$ if and only if $\hat{A} = \bigcup_{i=1}^n \hull(x_i)$.
Consequently, $A$ is joint-disjointness-free if and only if $\hat{A}$ cannot be covered by finitely many proper closed subsets $\hull(x)$ with $x\neq 0$. In this way we prove (iii) $\iff$ (v) and complete the proof of \Cref{INTROJBAL} in \Cref{JBAL}.\\
\ind In \Cref{PrelatHom} we study directed order ideals $I$ in a JB-algebra $A$. We show that each JB-algebra is \emph{localizable} in the sense of \cite{JankoLoc}, and deduce that for $x_1,\ldots, x_n \in I$, joint disjointness in $I$ is equivalent to joint disjointness in $A$.\\
\ind A subset $B$ of a pre-Riesz space $E$ is called a \emph{band} if it is the disjoint complement of a subset of $E$. It has been shown by Gl\"uck that the projection bands in a pre-Riesz space form a Boolean algebra \cite{GluckBands}. We will prove the following result in \Cref{BandThm} and \Cref{BandBool}.

\begin{theorem}
The set of all bands in a JB-algebra $A$, ordered by inclusion, is a complete Boolean algebra that is isomorphic to the Boolean algebra of regular open subsets of $\hat{A}$.
\end{theorem}
The above three theorems have in common the appearance of the irreducible spectrum $\hat{A}$. In \Cref{TransSect}, we will investigate $\hat{A}$ as a topological space. Specifically, we will prove as \Cref{FQI} that the \emph{central carrier map} sending a pure state $\phi \in \partial_e S(A)$ to the unique $c\in \hat{A}$ with $\phi(c)=1$,
\begin{equation}\label{introccm}
c\colon \partial_e S(A) \to \hat{A}, \phi \mapsto c(\phi),
\end{equation}
 is a topological quotient map for the action of a certain group of `inner automorphisms' of $A$. As noted by Glimm \cite{GlimmI}, this implies that $\hat{A}$ is a Baire space, see \Cref{hatBaire}. Later, we found out Hanche-Olsen \cite{HOSplit} had proven that the primitive spectrum $\check{A}$ is Baire, which implies readily that $\hat{A}$ is Baire. He writes, however, that his proof `is rather different from Glimm's proof because of the lack of inner automorphisms.' In \Cref{suffMany}, we will show that each unital JB-algebra $A$ admits sufficiently many inner automorphisms in the sense of Alfsen and Andersen \cite{AlfAnd}. 

\begin{theorem}\label{INTROSUF}
Each unital JB-algebra admits sufficiently many inner automorphisms.
\end{theorem}

The main ingredient in the proof of \Cref{INTROSUF} is \Cref{GcThm} asserting that $\Aut^0(A)$ acts transitively on each fibre of the central carrier map \eqref{introccm}. Here, $\Aut^0(A)$ denotes the identity component of $\Aut(A)$ in the operator norm, which consists of inner automorphisms by \Cref{GA}.\\ \ind One may object that for an automorphism $g\in \Aut(A)$ to be rightfully called `inner', it ought to have additional properties. Namely, $g$ should be defined in terms of the algebraic structure of $A$ and hence extend to each JB-algebra $B$ containing $A$. It is not clear to the authors that the elements in $\Aut^0(A)$ are `inner' in this narrower sense, so we introduce in \Cref{GcDef} a normal subgroup $\Gc(A) \subset \Aut^0(A)$ which does satisfy these additional requirements and still acts transitively on the fibres of \eqref{introccm}. The group $\Gc(A)$ is topologically generated by the image under the exponential map of the Lie algebra of inner derivations of $A$. In the process, we prove certain results about trace-class elements and about approximating automorphisms and derivations by inner ones, building on work of Upmeier \cite{UpmDer, UpmAut}. We then prove in \Cref{hatBaire}, following Glimm, that $\hat{A}$ is a Baire space, which enables us to prove (i) $\implies$ (iv) in \Cref{INTROJBAL}.\\
\newpage




\section{Preliminaries}\label{PrelSect}
The first four subsections cover preliminaries on ordered vector spaces; the last four treat JB-algebras. In \Cref{OVSSect} we define order unit spaces and the order centre. In \Cref{AOUSect}, following \cite{NgDual}, we consider approximate order unit spaces. \Cref{PLSect} is a primer on vector prelattices (or pre-Riesz spaces), followed by a discussion of bands and disjointness in \Cref{ADBSect}. We discuss JB-algebras and JBW-algebras in \Cref{JBSect} resp.\ \Cref{JBWSect}. We discuss prime JB-algebras in \Cref{PrimeSec}, where we also show that a JBW-algebra is prime if and only if it is a factor. Finally, in \Cref{AtRepSect} we discuss the atomic representation of a JB-algebra $A$. This embedding of $A$ into an atomic JBW-algebra will be instrumental in characterizing disjointness.

\subsection{Order unit spaces}\label{OVSSect}
Let $A$ be a partially ordered vector space with positive cone $A_+$. We denote by $A^{\vee}$ the algebraic dual of $A$ and by $A^{\vee}_+$ the dual wedge in $A^{\vee}$ consisting of all positive linear functionals on $A$. The \emph{order interval} between elements $a,b\in A$ with $a\le b$ is defined as the set $$[a,b]:=\{x\in A: a \le x\le b\}.$$ We say that $A$ is \emph{Archimedean} if for each $x\in A$ the set $\{tx: t\in \R_{\ge 0}\}$ has an upper bound only if $x\le 0$. A subset $S$ of $A$ is called \emph{full} if $x\le y\le z$ and $x,z\in S$ imply $y\in S$. An \emph{order ideal} of $A$ is a full linear subspace. The \emph{principal order ideal} generated by an element $a \in A_+$ is the set
\begin{equation*}
I_a = \{x \in A: -ta \le x \le ta\text{ for some }t\in \R_{\ge 0}\}.
\end{equation*}
An element $e\in A_+$ is called a (strong) order unit if $A = I_e$. A seminorm $\lVert\cdot\rVert_e$ on $A$ is then defined by
$$\lVert x\rVert_e = \inf\{t>0: -t e \le x \le te\}.$$
Note that $\lVert\cdot\rVert_e$ is the Minkowski functional of the order interval $[-e, e]$. The cone $A_+$ is $\lVert\cdot\rVert_e$-closed if and only if $A$ is Archimedean. If $A$ is Archimedean with order unit $e$, then we call the triple $(A, A_+, e)$ an \emph{order unit space}.
In this case, $\lVert\cdot\rVert_e$ is a norm on $A$ called the \emph{order-unit norm}. We denote the norm dual of $A$ by $A^{*}$, endowed with the weak*-topology. The \emph{state space} of $(A, A_+, e)$ is the weak*-compact convex set
\begin{equation*}
    S(A) := \{f\in A^{\vee}_+: f(e) = 1\} = \{f\in A^*: \lVert f\rVert = f(e) = 1\} \subset A^{*}.
\end{equation*}

To each compact convex subset $K$ of a locally convex vector space $E$ corresponds an order unit space $A(K)$, consisting of the affine continuous real-valued functions on $K$. The following representation theorem of an order unit space is due to Kadison.

\begin{theorem}\label{KadThm}
Let $A$ be an order unit space with state space $S := S(A)$. Then the natural map $\rho_S\colon A \to A(S)$, $\rho_S(x)(\phi) = \phi(x)$, where $x \in A$ and $\phi \in S(A)$, is an isometric order embedding with dense range. Moreover, $A$ is complete if and only if $\rho_S$ is surjective.
\end{theorem}
\begin{proof}
See \cite[Thm.\ II.1.8]{Alfsen71}.
\end{proof}


We now define the order centre $\OZ(A)$ of a directed ordered vector space $A$ as the principal order ideal generated by the identity operator $\Id_A$ in the space of regular operators.

\begin{definition}
The \emph{order centre} of $A$ is the real associative algebra
$$\OZ(A) := \{T\colon A \to A \text{ linear} \mid -\lambda \Id_A \le T \le \lambda \Id_A \text{ for some }\lambda \in \R\}.$$
\end{definition}

One encounters also the terms \emph{ideal centre} or simply \emph{centre} in the literature. If $A$ is order complete (resp.\ Archimedean), then the same holds for $\OZ(A)$. Hence, if $A$ is Archimedean, then $\OZ(A)$ is an order unit space with order unit $\Id_A$, which we endow with the \emph{order unit norm} $\lVert\cdot\rVert_{\Id_A}$.

\subsection{Approximate order unit spaces}\label{AOUSect}
A non-unital JB-algebra does not have a strong order unit. However, it does have an approximate identity, which makes it into a so-called GM-space. In this section, we define GM-spaces, consider their dual spaces and state a result of Wils describing the order centre of a GM-space.\\
\\
Let $A$ be an ordered vector space. Following \cite{NgDual}, an increasing net $\mathbf{e} := (e_\lambda)_{\lambda \in \Lambda}$ in $A_+$ is called an \emph{approximate order unit} if $A = \bigcup_{\lambda} I_{e_\lambda}$. Then the set $\bigcup_{\lambda \in \Lambda} [-e_{\lambda}, e_\lambda]$ is convex, full, symmetric and absorbing at $0$. The corresponding Minkowski functional is the seminorm
\begin{equation}\label {nmelambda}
\lVert x\rVert_{\mathbf{e}} := \inf\{t>0: -te_\lambda \le x \le te_\lambda\text{ for some }\lambda \in \Lambda\}.
\end{equation}
Let $A$ be an ordered normed space. Following \cite{NgDual}, we say that $A$ is an approximate order unit space if the cone $A_+$ is closed and the norm on $A$ can be defined by an approximate order unit. We say that $A$ is \emph{1-normal} if $x\le y\le z$ implies $\lVert y\rVert \le \max\{\lVert x\rVert, \lVert z\rVert\}$. We remark that $1$-normality of $\lVert\cdot\rVert$ is equivalent to fullness of the open unit ball. Also, $A$ is called \emph{boundedly positively generated} if $\{x-y: x,y \in A_+ \cap B_A\}$ is a neighbourhood of $0$, where $B_A$ denotes the closed unit ball of $A$. A \emph{GM-space} is a complete approximate order unit space.

\begin{lemma}\label{NgLem}
Let $A$ be an ordered normed space with closed cone $A_+$. Then the following are equivalent:
\begin{enumerate}
    \item $A$ is an approximate order unit space;
    \item the open unit ball of $A$ is full and directed upwards;
    \item $A$ is 1-normal, boundedly positively generated and the dual norm is additive on $A^*_+$.
\end{enumerate}
\end{lemma}
\begin{proof}
If $A$ is a Banach space, these equivalences have been shown by Ng \cite{NgDual}. An inspection of the proof yields that the completeness assumption on $A$ is only used in order to apply the Krein--Smulian theorem in the proof of \cite[Prop.\ 3 and Prop.\ 6]{NgDual}. If $A$ is boundedly positively generated but not necessarily complete, one can invoke the following fact instead. Let $(g_\alpha)_\alpha$ and $(f_\alpha)_\alpha$ be nets in $A^*_+$ such that $g_\alpha \le f_\alpha$. If $(f_\alpha)_\alpha$ weak*-converges to some $f\in A^*_+$, then a subnet of $(g_\alpha)_\alpha$ weak*-converges to some $g\in A^*_+$ with $g\le f$. Indeed, after passing to a subnet we obtain a positive linear functional $g \colon A \to \R$ such that $g_\alpha(x) \to g(x) \in [0, f(x)]$ for all $x\in A_+$. Since $A$ is boundedly positively generated and $f$ is continuous, it follows from $0\le g\le f$ that $g$ is continuous.
\end{proof}

Let $A$ be an approximate order unit space, and let $E := A^*$ be its norm dual endowed with the weak*-topology. 
If $(e_\lambda)_{\lambda \in \Lambda}$ is an approximate order unit defining the norm as in \eqref{nmelambda}, then for $\phi \in E_+$ one has $\lVert \phi \rVert = \lim_\lambda \phi(e_\lambda)$. Therefore, the norm on $E_+$ is additive. The \emph{quasi-state space} of $A$ is defined to be
\begin{equation*}
    Q(A) = \{\psi \in E_+: \lVert \psi\rVert \le 1\}.
\end{equation*}
By the Banach--Alaoglu theorem, $Q(A)$ is a weak*-compact convex subset of $A^*$ containing $0$. We denote the \emph{state space} of $A$ by
\begin{equation*}
    S(A) = \{\psi \in E_+: \lVert \psi \rVert = 1\}.
\end{equation*}
We note that if $A$ is complete, then $S(A)$ is not weak*-closed unless the norm of $A$ is defined by an order unit. We have the following analogue of \Cref{KadThm} for approximate order unit spaces, in which we denote by $A_0(Q(A))$ the space of weak*-continuous affine real-valued functions on $Q(A)$ which vanish at the origin $0_{A^*} \in Q(A)$.

\begin{theorem}\label{KadQThm}
Let $A$ be an approximate order unit space with quasi-state space $Q := Q(A)$. Then the natural map $\rho_Q\colon A \to A_0(Q(A))$, $\rho_Q(x)(\phi) = \phi(x)$, where $x\in A$ and $\phi \in Q$, is an isometric order embedding with dense range. Moreover, $A$ is complete if and only if $\rho_Q$ is surjective.
\end{theorem}
\begin{proof}
See \cite[Lemma 6 and Thm.\ 8]{NgDual}.
\end{proof}

Now assume in addition that $A$ is complete, i.e.\ $A$ is a GM-space.\\
\ind A face $F$ of $E_+$ is called \emph{split} if there exists a face $G$ of $E_+$ such that $F+G=E_+$ and $(F-F)\cap (G-G)=\{0\}$, equivalently, if the map $F \times G \to E_+$, $(x,y) \mapsto x+y$ is bijective. According to \cite[Corollary to Lemma 2.1]{Wils}, the partially ordered set of split faces of $E_+$ forms a complete Boolean algebra.\\
\ind We denote by $\Delta(A)$ the set of non-zero $\phi \in E_+$ such that $\R_+ \phi$ is an extremal ray of $E_+$.
The set of intersections of weak*-closed split faces of $E_+$ with $\Delta(A)$ forms the closed sets of a topology on $\Delta(A)$ called the \emph{facial topology} \cite[Lemma 2.2]{Wils}. Note that $\Delta(A)$ is far from being $T_0$. In fact, each open or closed subset of $\Delta(A)$ is the union of a set of rays $\R_{>0} \psi$ with $\psi \in \Delta(A)$.

\ind Wils \cite{Wils} determined the order centre of GM-spaces. We write $C_b(\Delta(A))$ for the space of bounded real-valued facially continuous functions on $\Delta(A)$. Note that each such function is constant on every ray $\R_{>0}\psi$ with $\psi \in \partial_e S(A)$.

\begin{theorem}[Wils]\label{WilsThm} Let $A$ be a GM-space. For each $T \in \OZ(A)$ there exists a unique function $\lambda_T \in C_b(\Delta(A))$ such that $T^*(\psi) = \lambda_T(\psi)\psi$ for all $\psi \in \Delta(A)$. Moreover, the map
\begin{equation*}
\lambda\colon \OZ(A) \to C_b(\Delta(A)),\quad T \mapsto \lambda_T
\end{equation*}
is a unital isometric isomorphism.
\end{theorem}
\begin{proof}
This is shown in \cite[Prop.\ 2.5 and Thm.\ 2.8]{Wils}. We note that $\lambda$ is isometric, because it is an isomorphism of order unit spaces with $\lambda(\Id_A)=\1_{\Delta(A)}$.
\end{proof}

In the special case of a complete order unit space, \Cref{WilsThm} has been obtained independently by Alfsen and Andersen \cite{CenterAK}.

\subsection{Vector prelattices}\label{PLSect}

Let $A$ be a partially ordered vector space and let $D\subset A$ be a subset. The set of upper (resp.\ lower) bounds of $D$ in $A$ is denoted $D^{u}$ (resp.\ $D^{l}$). We write $\sup_A D$ for the supremum (least upper bound) of $D$ in $A$ and dually $\inf_A D$ for the infimum (greatest lower bound) of $D$ in $A$, if these exist. We call $A$ a \emph{vector lattice} if each non-empty finite subset of $A$ has a supremum in $A$. Ordered vector spaces which are not vector lattices abound, since a JB-algebra is lattice-ordered if and only if it is associative (see \cite{Sher51} for the case of C*-algebras).\\
\ind Van Haandel introduced the following concept \cite{vanHaandel}, which permits one to study the order structure of a large class of ordered vector spaces through embeddings into a vector lattice. A linear subspace $E$ of an ordered vector space $V$ is called \emph{order dense} if for all $x\in V$ it holds that
$$x = \inf_V \{y \in E: y \ge x\}.$$
The usefulness of this concept for us derives from the following basic lemma, which asserts that order dense embeddings of ordered vector spaces preserve and reflect suprema in the following sense.

\begin{lemma}\label{ODsup} Let $E$ be an order dense linear subspace of an ordered vector space $V$. Let $D\subset E$ and let $d\in E$. Then $d = \sup_E D$ if and only if $d = \sup_V D$.
\end{lemma}
\begin{proof}
See \cite[Prop.\ 1.6.2]{preRsz}.
\end{proof}

Plainly, if $E'$ and $V'$ are vector spaces such that $E \subset E' \subset V' \subset V$, then $E$ being order dense in $V$ implies $E'$ being order dense in $V'$. Van Haandel introduced the following concepts \cite{vanHaandel}.

\begin{definition}[van Haandel] Let $A$ be an ordered vector space.\\
(1) A \emph{vector lattice cover} (or \emph{Riesz cover}) of $A$ is a pair $(L, \iota)$ where $L$ is a vector lattice and $\iota\colon A \to L$ is a bipositive linear map such that $\iota(A)$ is order dense in $L$.\\
(2) A \emph{vector lattice completion} (or \emph{Riesz completion}) of $A$ is a vector lattice cover $(L, \iota)$ such that $\iota(A)$ generates $L$ as a vector lattice.\\
(3) We say that $A$ is a \emph{vector prelattice} (or \emph{pre-Riesz space}) if it admits a vector lattice cover.
\end{definition}

Let $A$ be a vector prelattice and let $(L, \iota)$ be some vector lattice cover of $A$. Let $A^{\rho}$ be the vector sublattice of $L$ generated by $\iota(A)$. Then $(A^{\rho}, \iota)$ is a vector lattice completion of $A$. Further, the vector lattice completion of $A$ is unique up to a unique isomorphism and will be denoted $(A^{\rho}, \iota_A)$.\\
\ind The right notion of a homomorphism of vector prelattices is given in the following definition.

\begin{definition}[van Haandel] Let $A$ and $B$ be vector prelattices with vector lattice completions $(A^{\rho}, \iota_A)$ and $(B^{\rho}, \iota_B)$, respectively. A \emph{prelattice homomorphism} is a linear map $T\colon A \to B$ such that there exists a lattice homomorphism $T^{\rho}\colon A^{\rho} \to B^{\rho}$ satisfying $T^{\rho} \circ \iota_A = \iota_B \circ T$, that is, making the following diagram commute:
\begin{center}
\begin{tikzcd}
A^{\rho} \arrow[r, "T^{\rho}"]        & B^{\rho}               \\
A \arrow[r, "T"] \arrow[u, "\iota_A"] & B \arrow[u, "\iota_B"].
\end{tikzcd}
\end{center}
\end{definition}
The map $T^{\rho}$ is uniquely determined and called the \emph{van Haandel extension} of $T$.
We remark that prelattice homomorphisms are commonly referred to as Riesz* homomorphisms in the literature. Each prelattice homomorphism is positive. The following theorem gives two intrinsic characterizations of prelattice homomorphisms.

\begin{theorem}\label{TFG}
Let $T\colon A \to B$ be a linear map between vector prelattices $A$ and $B$. Then the following are equivalent:
\begin{enumerate}
    \item $T$ is a prelattice homomorphism;
    \item for all non-empty finite subsets $F$ and $G$ of $A$ one has
    $$F^{u} = G^{u} \implies T[F]^{u}=T[G]^{u};$$
    \item for each non-empty finite subset $F$ of $A$ one has
    $$T[F^{ul}] \subset T[F]^{ul}.$$
\end{enumerate}
\end{theorem}
\begin{proof}
This theorem is proved in \cite[Thm.\ 2.3.12]{preRsz}.
\end{proof}

\ind All Archimedean directed ordered vector spaces are vector prelattices (see \cite[Thm.\ 2.4.5]{preRsz}). However, a convenient representation of the vector lattice completion is not known in general. For order unit spaces, van Gaans--Kalauch--Lemmens gave the following representation.\\
\ind Let $(A, A_+, e)$ be an order unit space. According to Kadison's \Cref{KadThm}, $A$ is identified with a dense subspace of $A(S(A))$. Let $\Lambda = \partial_e S(A)$ be the extremal boundary of $S(A)$ and denote by $\overline{\Lambda}$ the weak*-closure of $\Lambda$ in $S(A)$.

\begin{theorem}\label{CLambda}
The map $\iota\colon A \to C(\overline{\Lambda})$ given by $\iota(x)(\phi)=\phi(x)$ is a vector lattice cover of $A$.
\end{theorem}
\begin{proof}
See {\cite[Thm.\ 10]{KaLevG}}.
\end{proof}

We will give a similar pure-state representation of the vector lattice completion of approximate order unit spaces in \Cref{RieszcSect}. 

\subsection{Anti-lattices, disjointness and bands}\label{ADBSect}

\ind An important notion in vector lattice theory is disjointness. Let $L$ be a vector lattice. Recall that $x,y\in L$ are \emph{disjoint} if $|x| \wedge |y| = 0$, and that this is equivalent to $|x+y|=|x-y|$. The latter characterization has been used to extend the notion of disjointness to vector prelattices.
\\
\ind Let $A$ be a vector prelattice. Following Kalauch and Van Gaans \cite{vGKDisj}, we say that $x,y\in A$ are \emph{disjoint} if
\begin{equation*}
\{x+y,-x-y\}^u = \{x-y,y-x\}^u.
\end{equation*}
They have shown that disjointness of $x$ and $y$ is equivalent to $|\iota(x)|\wedge |\iota(y)| = 0$ in $L$, see
\cite[Prop.\ 4.1.4]{preRsz}, where $(L, \iota)$ is the vector lattice completion of $A$. Similarly, we shall say that elements $x_1, x_2, \ldots, x_n \in A$ are \emph{jointly disjoint} if $
|\iota(x_1)| \wedge |\iota(x_2)| \wedge \ldots \wedge |\iota(x_n)| = 0$ in $L$.
Note that positive elements $x_1,x_2,\ldots, x_n \in A_+$ are jointly disjoint if and only if $\inf_A \{x_1,x_2,\ldots, x_n\}=0$ in view of the order density of $\iota(A)$ in $L$ and \Cref{ODsup}.\\
\ind Following Kadison, we call $A$ an \emph{anti-lattice}
if $\inf_A \{x,y\}$ exists only if $x\le y$ or $y\le x$. Since $z = \inf_A \{x,y\}$ is equivalent to $\inf_A\{x-z, y-z\}=0$, it follows that $A$ is an anti-lattice if and only if there do not exist two non-zero positive disjoint elements in $A$.\\
\ind Kalauch and van Gaans introduced the following definition. We say $A$ is \emph{disjointness-free} if there do not exist two non-zero disjoint elements in $A$. We will call $A$ \emph{joint-disjointness-free} if $x_1,x_2,\ldots, x_n \in A$ being jointly disjoint implies $x_i=0$ for some $i=1,2,\ldots, n$. Of course, if $A$ is joint-disjointness-free then $A$ is disjointness-free, and if $A$ is disjointness-free then $A$ is an anti-lattice. An example of an anti-lattice which is not disjointness-free is given in \cite[Example 4.1.2]{preRsz}. The following example shows that joint-disjointness-freeness is not implied by disjointness-freeness.

\begin{example}\label{dnjd}
Let $n\ge 5$ and let $K \subset \R^2$ be a compact convex set whose boundary is an $n$-gon. Then $A(K)$ is disjointness-free but not joint-disjointness-free. In fact, choose $m := \lceil n/2\rceil$ edges $e_1, \ldots, e_m$ of $K$ which cover all vertices, and let $x_i \in A(K)_+ \setminus \{0\}$ such that $x_i$ vanishes on $e_i$. The vector lattice completion of $A(K)$ is $C(\partial_e K) \cong \R^n$ by \Cref{CLambda}, whereupon one readily sees that $\inf_{A(K)} \{x_1,\ldots,x_m\} = 0$ but that fewer than $m$ elements in $A(K)\setminus \{0\}$ cannot be jointly disjoint.
\end{example}

 Given a subset $D \subset A$, the \emph{disjoint complement} of $D$ in $A$ is defined to be the set
$$D^d := \{x\in A: x\text{ is disjoint to each element of } D\}.$$
It is known that $D^d$ is an order ideal of $A$ \cite[Prop.\ 4.1.5]{preRsz}.\\
\ind In the theory of vector lattices, a subset $B$ of an Archimedean vector lattice $L$ is called a band if $B = B^{dd} (= (B^d)^d)$. This definition has been generalized by Kalauch--Lemmens--van Gaans in \cite{KLvGBands} to directed Archimedean ordered vector spaces, i.e.\ Archimedean vector prelattices.

\begin{definition}
Let $A$ be a directed Archimedean ordered vector space. A subset $B$ of $A$ is called a \emph{band} if $B = B^{dd}$.
\end{definition}

For each subset $D\subset A$ it holds that $D^{ddd}=D^d$, hence $D^d$ is a band in $A$. Thus, the bands in $A$ are precisely the disjoint complements of subsets of $A$. We remark that a non-zero vector prelattice $A \neq 0$ is disjointness-free if and only if it has precisely two bands.

\subsection{JB-algebras}\label{JBSect}
\ind We define JB-algebras and related concepts. A JB-algebra is partially ordered by its cone of squares. It is known that JB-algebras are GM-spaces. We show in \Cref{IisAOUS} that each, not necessarily norm closed, directed order ideal in a JB-algebra is an approximate order unit space.
A (real) \emph{Jordan algebra} is a real vector space $A$ endowed with a commutative (not necessarily associative) bilinear multiplication $A \times A \to A$, $(x, y) \mapsto x \circ y$ satisfying the following \emph{Jordan identity} for all $x,y \in A$:
\begin{equation*}
x^2 \circ (y \circ x) = (x^2 \circ y) \circ x,
\end{equation*}
where we recursively define $x^{n+1} := x^n \circ x$ for all $n\ge 1$. A Jordan algebra is strongly power associative \cite[Satz 1.5]{BraKoe}, that is, $x^n \circ x^m = x^{n+m}$ and $x^n \circ (x^m \circ y) = x^m \circ (x^n \circ y)$ for all $x,y\in A$ and $n,m\ge 1$. We call $A$ \emph{unital} if it has an \emph{identity element} $1_A$ such that $1_A \circ x = x$ for all $x\in A$. For each $a\in A$, we define the multiplication map $T_a\colon A \to A$ by $T_a(x) = a \circ x$. We call $a$ \emph{central} if $T_a$ commutes with $T_x$ for all $x\in A$. The central elements in $A$ form an associative Jordan subalgebra $Z(A)$, called the \emph{centre} of $A$. Following tradition, if $z\in Z(A)$ and $x\in A$, we will sometimes write $zx$ for $z\circ x$ when there is no risk of ambiguity.\\ 
\ind The \emph{triple product} in $A$ is the trilinear composition $\{\cdot,\cdot,\cdot\}\colon A \times A \times A \to A$ defined by
\begin{equation*}
\{x,y,z\}=x\circ (y\circ z)+(x\circ y)\circ z - (x \circ z) \circ y.
\end{equation*}
For each $a\in A$, we define the \emph{quadratic representation operator} $U_a\colon A \to A$ by
$$U_a(x) = \{a, x, a\} =2a\circ (a\circ x)-a^2 \circ x.$$ These operators satisfy the \emph{fundamental formula}
\begin{equation}\label{ff}
U_{U_a(b)}=U_aU_bU_a.
\end{equation}
Given two subsets $S,T\subset A$, we will write
\begin{equation*}
    S \circ T := \{s\circ t: s\in S, t \in T\}.
\end{equation*}
In case $S = \{s\}$ is a singleton, we also write $s \circ T := \{s \circ t: t \in T\}$. A linear subspace $I$ of $A$ is called a \emph{Jordan ideal} if $A \circ I \subset I$.


\begin{example}
Let $\Ac$ be a real associative *-algebra. The linear subspace of self-adjoint elements $\Ac_{sa} := \{x\in \Ac: x^* = x\}$ is a Jordan algebra under the \emph{Jordan product} defined by
\begin{equation}\label{circ}
x \circ y := \tfrac{1}{2}(xy+yx).
\end{equation}
The triple product and quadratic transformations are given, for $a,x,y,z\in \Ac_{sa}$, by
$$\{x, y, z\} = \tfrac{1}{2}(xyz+zyx), \quad U_a(x)=axa.$$
\end{example}

A Jordan algebra which is simultaneously a Banach space under a suitable norm is called a JB-algebra.

\begin{definition} A \emph{JB-algebra} is a real Jordan algebra $A$ with a complete norm $\lVert\cdot\rVert$ satisfying for all $x,y \in A$:
\begin{enumerate}
    \item $\lVert x\circ y\rVert \le \lVert x\rVert \lVert y\rVert$;
    \item $\lVert x^2\rVert = \lVert x\rVert^2$;
    \item $\lVert x^2\rVert \le \lVert x^2+y^2\rVert$.
\end{enumerate}
A \emph{homomorphism of JB-algebras} is a Jordan homomorphism. A \emph{JB-subalgebra} (resp.\ \emph{JB-ideal}) of $A$ is a closed Jordan subalgebra (resp.\ ideal).
\end{definition}

Each homomorphism of JB-algebras is contractive, cf.\ \cite[Prop.\ 1.35]{AS03}. A JB-subalgebra is called \emph{hereditary} if it is also an order ideal.\\
\ind The prototypical example of a JB-algebra is the self-adjoint part of a C*-algebra.

\begin{example}(1) Let $\Ac$ be a C*-algebra and let $ \Ac_{sa} := \{x\in \Ac: x^*=x\}$. Then $\Ac_{sa}$ is a JB-algebra for the Jordan product \eqref{circ} and the restriction of the C*-norm to $\Ac_{sa}$. If $\Ic \subset \Ac$ is a closed (associative) ideal, then $\Ic_{sa}$ is a JB-ideal in $\Ac_{sa}$.\\
(2) Let $(A_\alpha)_{\alpha \in \Af}$ be a collection of JB-algebras. The $\ell^{\infty}$-direct sum
$$\bigoplus_\alpha A_{\alpha} := \{(x_\alpha)_\alpha \in \prod_\alpha A_\alpha: \sup_\alpha \lVert x_\alpha \rVert < \infty\}$$
with the coordinatewise product and supremum norm is a JB-algebra. Then $\bigoplus_\alpha A_\alpha$ together with the canonical projection maps is the direct product of the collection $(A_\alpha)_{\alpha \in \Af}$ in the category of JB-algebras, since the morphisms in this category are contractive.
\end{example}

Let $A$ be a JB-algebra. The set of squares in $A$ is a convex cone
\begin{equation*}
    A_+ := \{x^2: x \in A\},
\end{equation*}
making $A$ into an Archimedean partially ordered vector space. For $a\in A$, the quadratic representation operator $U_a$ is a positive operator on $A$ of norm $\lVert a\rVert^2$.
 If $A$ has an identity element $1_A$, then $1_A$ is an order unit and the order unit norm coincides with the given one: for each $x\in A$ we have
$$ \lVert x\rVert = \inf\{\lambda > 0: -\lambda 1_A \le x \le \lambda 1_A\}.$$
Further, if $\sigma(x) := \{\lambda \in \R: U_{\lambda 1_A - x}\text{ is not bijective}\}$ denotes the \emph{spectrum} of $x$, then $$\lVert x\rVert = \sup \{|\lambda|: \lambda \in \sigma(x)\}.$$

\ind Each JB-algebra $A$ is a Jordan ideal in its \emph{unitization}
\begin{equation*}
\tilde{A} := A \oplus \R 1_{\tilde{A}},
\end{equation*}
which is given the product
\begin{equation*}
(x, \lambda) \circ (y, \mu) = (x\circ y + \lambda y + \mu x, \lambda \mu)
\end{equation*}
and a suitable norm making it into a JB-algebra (see \cite[Thm.\ 3.3.9]{HOSt84}). The ordered normed space $A$ is a GM-space as is shown in the proof of \cite[Prop.\ 3.5.4]{HOSt84}. In fact, by a slight modification of this proof, we will now show that each directed order ideal in a JB-algebra is an approximate order unit space. The following lemma is well-known in the special case $a=w$.

\begin{lemma}\label{awLem}
Let $A$ be a JB-algebra. Let $a,w\in A$ such that $-w\le a\le w$. Then $a^2 \le \lVert w\rVert w$.
\end{lemma}
\begin{proof}
We may assume that $A$ is unital. Since $A_+$ is closed, on replacing $w\in A_+$ by $w+\epsilon 1_A$ for arbitrarily small $\epsilon > 0$, we may assume that $w$ is invertible. Let $z:= U_{w^{-1/2}}(a)$. Applying the positive operator $U_{w^{-1/2}}$ to the inequality $-w\le a\le w$ gives $-1_A \le z \le 1_A$, hence $z^2\le 1_A$. It follows that $$a^2 = (U_{w^{1/2}}(z))^2=U_{w^{1/2}}(U_z(w))\le U_{w^{1/2}}(U_z(\lVert w\rVert 1_A))= \lVert w\rVert U_{w^{1/2}}(z^2) \le \lVert w\rVert w.$$
\end{proof}

It follows that each directed order ideal $I$ of a JB-algebra $A$ is a Jordan subalgebra and in fact a \emph{quadratic ideal} of $A$, i.e.\ $U_a(A) \subset I$ for each $a\in I$.

\begin{proposition}\label{IisAOUS}
Let $I$ be a directed order ideal in a JB-algebra $A$. Then $I$ is an approximate order unit space.
\end{proposition}
\begin{proof}
By \Cref{NgLem}(ii) we need only show that the open unit ball $B^{\circ}_I$ of $I$ is full and directed upwards. Since the norm on $A$ is $1$-normal, it follows that $B^{\circ}_I$ is full. Define $f\colon (-1, 1) \to (-\frac{1}{2}, \infty)$ by $$f(s) := \frac{s}{1-s} = -1 + \frac{1}{1-s} = s + \frac{s^2}{1-s}.$$
The inverse of $f$ is the function $g\colon (-\frac{1}{2}, \infty) \to (-1, 1)$, $g(t) = \frac{t}{1+t} = 1-\frac{1}{1+t}$.
Via the functional calculus, $f$ defines an order-isomorphism of $B^{\circ}_A = \{x\in A: \sigma(x) \subset (-1, 1)\}$ onto the upward directed subset $\{x\in A: \sigma(x) \subset (-\frac{1}{2}, \infty)\}$, where $\sigma(x)$ is the spectrum of $x$ in $\tilde{A}$.\\
\ind Let $a, b \in B^{\circ}_I$. The aim is to find $c\in B^{\circ}_I$ with $c\ge a,b$. Since $I$ is directed, we can choose $w\in I$ such that $-w \le a,b\le w$. Set $d := f(a) + f(b) + w$. From the last expression for $f$ we see that $$a \le f(a) \le a + (1-\lVert a\rVert)^{-1}a^2.$$
Since $I$ is full and $a^2 \in I$ by \Cref{awLem}, it follows that $f(a) \in I$; similarly $f(b) \in I$ so that $d\in I$. We also obtain $d = f(a) + f(b) + w \ge f(a) + b + w \ge f(a)$ and similarly $d \ge f(b)$. Therefore, $c := g(d) \in B_A^{\circ}$ is well-defined and satisfies $c = g(d) \ge g(f(a)) = a$, and similarly $b\le c$. Now $b \le c = g(d) \le d$ and $b,d\in I$ imply that $c\in I$. We conclude that $c\in I \cap B_A^{\circ} = B_I^{\circ}$ is a common upper bound of $a$ and $b$, as desired.
\end{proof}

The notions of state space and quasi-state space of a GM-space apply to JB-algebras. The norm dual $A^*$ of $A$ is a base-norm space with base $S(A)$ and positive unit ball $Q(A)$. The JB-algebra $A$ has an identity element if and only if $S(A)$ is weak*-compact. Each quasi-state on $A$ extends uniquely to a state on $\tilde{A}$, yielding an identification $S(\tilde{A}) \cong Q(A)$.

\subsection{JBW-algebras}\label{JBWSect}
The rôle which von Neumann algebras play in the theory of C*-algebras is played in the theory of JB-algebras by the JBW-algebras. In this section, we discuss several basic results on JBW-algebras which will be needed in the sequel. The proofs of these results may be found in \cite[Ch.\ 2]{AS03}.\\
\\
An ordered vector space $A$ is called \emph{monotone complete} if each upward directed set $D$ in $A$ which is bounded from above has a supremum. If $A$ is monotone complete, then a linear functional $\phi\colon A \to \R$ is called \emph{normal} if for each increasing net $(x_i)_{i\in I}$ having supremum $x = \sup \{x_i: i \in I\}$ it holds that $\phi(x) = \lim_i \phi(x_i)$.\\
\ind Kadison characterized von Neumann algebras abstractly as those unital C*-algebras which are monotone complete and have a separating set of normal states. This characterization also serves as the definition of a JBW-algebra.

\begin{definition} A \emph{JBW-algebra} is a monotone complete unital JB-algebra which has a separating set of normal states.
\end{definition}

Let $M$ be a JBW-algebra. Write $M_* \subset M^*$ for the set of normal linear functionals on $M$. The \emph{normal state space} $K(M) := M_* \cap S(M)$ is the set of normal states on $M$. Note that $K(M)$ is a norm-closed face of $S(M)$. We have $M_* = \spn K(M)$ and $M_*$ is the unique Banach space predual of $M$. In fact, a JB-algebra is a JBW-algebra if and only if it is a Banach dual space.

\begin{definition} The \emph{$\sigma$-weak topology} on $M$ is the weak*-topology on $M = (M_*)^*$. The \emph{$\sigma$-strong topology} on $M$ is the topology defined by the family of seminorms $a \mapsto \rho(a^2)^{1/2}$ for $\rho \in K(M)$.
\end{definition}

For each $a\in M$ the operators $T_a$ and $U_a$ are both $\sigma$-weakly and $\sigma$-strongly continuous. Further, multiplication is jointly $\sigma$-strongly continuous on bounded subsets of $M$, see \cite[Prop.\ 2.4]{AS03}. A \emph{JBW-subalgebra} of $M$ is a $\sigma$-weakly closed Jordan subalgebra $N$ of $M$. Indeed, $N$ is a JBW-algebra according to \cite[Prop.\ 2.7]{AS03}, albeit possibly with a different identity element than $M$.\\
\ind A \emph{projection} in $M$ is an element $p\in M$ such that $p = p^2$. A non-zero projection in $M$ is positive and has norm $1$. The set of projections in $M$ is a complete lattice $\Pc(M)$. The linear span of $\Pc(M)$ in $M$ is norm dense. A projection $p$ in $M$ is called an \emph{atom} if there are precisely two projections $q$ in $M$ with $q \le p$, i.e.\ $p$ is a minimal element of $\Pc(M) \setminus \{0\}$. The projection $p$ is an atom if and only if $p$ is non-zero and $U_p(M) = \R p$, see \cite[Lemma 3.29]{AS03}.\\
\ind For each atom $p$ in $M$, a normal pure state $\hat{p} \in \partial_e K(M)$ on $M$ is defined by the equation
\begin{equation}\label{Up}
 U_px = \hat{p}(x)p.
\end{equation}
The pure state $\hat{p}$ attached to an atom $p$ generalizes to JBW-algebras the vector state $\psi_{\xi}$ attached to a unit vector $\xi$ in Hilbert space.

\begin{example}\label{xiexa} Let $H$ be a complex Hilbert space and $M := \Lc(H)_{sa}$. Let $\xi \in H$ be a unit vector and consider the vector state $\psi_{\xi} \in K(M)$ given by $\psi_{\xi}(a) = \langle a\xi, \xi\rangle$. Replacing $\xi$ by $\lambda \xi$ for some $\lambda \in \C$ with $|\lambda|=1$ does not change $\psi_{\xi}$: the vector state $\psi_{\xi}$ only depends on the line $\C \xi$.
Denote by $p \in \Lc(H)_{sa}$ the projection onto the line $\C \xi$, so $p \eta = \langle \eta, \xi\rangle \xi$ for $\eta \in H$. We claim that
\begin{equation*}
\hat{p} = \psi_{\xi}.
\end{equation*}
Indeed, for $a\in \Lc(H)_{sa}$, since $\hat{p}(a)p=U_p(a)=pap$ and $p\xi=\xi$, we have
$$\hat{p}(a)\xi = \hat{p}(a)p\xi = (U_p(a))\xi=pap\xi=pa\xi=\langle a\xi, \xi\rangle\xi = \psi_{\xi}(a)\xi.$$
\end{example}

The centre of $M$ is an associative JBW-subalgebra $Z(M)$ of $M$ \cite[Prop.\ 2.36]{AS03}. If the centre of $M$ is trivial, i.e.\ $Z(M) = \R1_M$, then $M$ is called a \emph{factor}. For a projection $p$ in $M$ we denote by $c(p)$ the least projection in $Z(M)$ dominating $p$ and call $c(p)$ the \emph{central cover} of $p$. If $p$ is an atom of $M$, then $c(p)$ is an atom of $Z(M)$ \cite[Lem.\ 3.43]{AS03}.\\
\ind A JBW-algebra $M$ is called \emph{atomic} if each non-zero projection in $M$ dominates an atom. The least upper bound in $\Pc(M)$ of the set of all atoms in $M$ is a central projection $z$ such that $M_z := U_z(M)$ is atomic and $M_{1-z}$ contains no atoms \cite[Lemma 3.42]{AS03}. We write $M_{at} := M_z$ and call $M_{at}$ the \emph{atomic part} of $M$. Let $(c_\alpha)_{\alpha}$ be the collection of all atoms in $Z(M_{at})$. Each $M_\alpha := U_{c_\alpha}(M)$ is an atomic JBW-factor and we have an isomorphism
\begin{equation}\label{Mat}
M_{at} \to \bigoplus_\alpha M_\alpha, \quad
x \mapsto (U_{c_\alpha}(x))_\alpha.
\end{equation}
The atomic JBW-factors have been classified \cite[Thm.\ 3.39]{AS03}.
\begin{theorem}\label{aJBW}
The atomic JBW-factors are divided into the following classes:
\begin{enumerate}[label={(\roman*)}]
\item the self-adjoint bounded operators $\Lc(H)_{sa}$ on a non-zero real Hilbert space $H$;
\item the self-adjoint bounded operators $\Lc(H)_{sa}$ on a non-zero complex Hilbert space $H$;
\item the self-adjoint bounded operators $\Lc(H)_{sa}$ on a non-zero quaternionic Hilbert space $H$;
\item the spin factors $\R \oplus N$ with $N$ a real Hilbert space of dimension at least $2$;
\item the exceptional Albert algebra $\Lc_3(\O)_{sa}$ of self-adjoint $3 \times 3$-matrices with octonionic entries.
\end{enumerate}
These classes are mutually disjoint, with the exception that $\Lc_2(\R)_{sa}$, $\Lc_2(\C)_{sa}$ and $\Lc_2(\H)_{sa}$ are spin factors with $N$ of dimension $2$, $3$ resp.\ $5$, and that $\Lc_1(\R)_{sa} \cong \Lc_1(\C)_{sa} \cong \Lc_1(\H)_{sa} \cong \R.$
\end{theorem}

Let $\Xi$ be a non-empty subset of $K(M)$. The intersection of all faces of $K(M)$ containing $\Xi$ is a face of $K(M)$, called the \emph{face generated by} $\Xi$ and denoted $\face(\Xi)$.

\begin{proposition}\label{Fst}
Let $\sigma, \tau \in \partial_e K(M)$ be distinct extreme points of the normal state space $K(M)$ of an atomic JBW-factor $M$. Then the face $\face(\sigma, \tau)$ is norm exposed and affinely isomorphic to the closed unit ball of a real Hilbert space $N$ of dimension at least $2$.
\end{proposition}
\begin{proof}
See \cite[Prop.\ 5.55]{AS03}. 
\end{proof}

\subsection{Prime JB-algebras}\label{PrimeSec}
We give the definition of prime JB-algebras as \Cref{primeDef}, and show in \Cref{Lem} that the prime JBW-algebras are precisely the JBW-factors. In \Cref{prodint} and \Cref{Ann} we state two results on JB-ideals, which will be used later.\\

Let $A$ be a JB-algebra. Recall that a \emph{JB-ideal} in $A$ is a norm closed Jordan ideal of $A$. We first record that the product and the intersection of two JB-ideals agree. Recall that for subsets $D_1, D_2 \subset A$, we denote by $D_1 \circ D_2$ the \emph{set} of products
\begin{equation}
    D_1 \circ D_2 := \{x_1 \circ x_2: x_1 \in D_1, x_2 \in D_2\} \subset A.
\end{equation}

\begin{lemma}\label{prodint}
Let $I$ and $J$ be JB-ideals of $A$. Then $I \circ J = I \cap J$.
\end{lemma}
\begin{proof}
Since $I$ and $J$ are ideals, the inclusion $I \circ J \subset I \cap J$ is clear. Conversely, if $x \in I \cap J$, then by spectral theory $x^{1/3} \in I \cap J$, hence $x = x^{1/3} \circ (x^{1/3})^2 \in I \circ J$.
\end{proof}

We will call $I \cap J = I \circ J$ the \emph{product} of $I$ and $J$, in order to emphasize the analogy with the theory of ideals in associative rings.

\begin{definition}\label{primeDef}
We say that a JB-algebra $A \neq 0$ is \emph{prime} if the product (equivalently, intersection) of two non-zero JB-ideals in $A$ is non-zero. A JB-ideal $K$ of $A$ is called \emph{prime} if the quotient JB-algebra $A/K$ is prime.
\end{definition}

A proper JB-ideal $K$ of $A$ is prime if and only if $I \circ J \subset K$ implies $I \subset K$ or $J \subset K$ whenever $I$ and $J$ are Jordan ideals of $A$. The prime JBW-algebras are precisely the JBW-factors. For want of a reference, we include a proof of this fact.


\begin{lemma}\label{Lem}
Let $M$ be a JBW-algebra. Then $M$ is a factor if and only if $M$ is prime.
\end{lemma}
\begin{proof}
If $M$ is not a factor, there exists some central projection $c \neq 0, 1$. Setting $I := cM$ and $J := (1-c)M$, we find that $I$ and $J$ are non-zero JB-ideals of $M$ with $I \cap J = 0$.\\
\ind Now suppose that $M$ is a factor. Let $I$ and $J$ be non-zero Jordan ideals of $M$; we will show that $I\circ J \neq 0$. Denote by $\overline{I}$ the $\sigma$-weak closure of $I$, which is again a Jordan ideal of $M$. Since the product in $M$ is separately $\sigma$-weakly continuous, it follows that $\overline{I} \circ \overline{J} \subset \overline{I\circ J}$. Therefore, by passing to $\overline{I}$ and $\overline{J}$, we may assume that $I$ and $J$ are $\sigma$-weakly closed. By \cite[Prop.\ 2.39]{AS03}, we have $I = cM$ and $J = dM$ for some central projections $c$ and $d$ in $M$. Since $Z(M)\cong \R$ and $c \neq 0 \neq d$, we find that $c = 1_M = d$, so $I = J = M$ and $I \circ J = M$ is non-zero. Therefore, $M$ is prime.
\end{proof}

The following result for unital JB-algebras is the content of \cite[Cor.\ 5.37]{AS03}.

\begin{lemma}\label{Ann}
Let $A$ be a JB-algebra. Then there exists a bijective correspondence between the JB-ideals of $A$ and the weak*-closed split faces of $A^*_+$, given by taking annihilators.
\end{lemma}
\begin{proof}
Let $\tilde{A}$ be the unitization of $A$, and recall the affine homeomorphism $S(\tilde{A}) \cong Q(A)$. Using the Krein--Smulian theorem one shows that weak*-closed split faces of $A^*_+$ correspond to weak*-closed split faces of $Q(A)$ containing $0$, equivalently, of $S(\tilde{A})$ containing $\chi_0$, where $\chi_0$ is the state on $\tilde{A}$ with $\ker \chi_0 = A$. According to \cite[Cor.\ 5.37]{AS03}, taking annihilators yields an order anti-isomorphism between the set of JB-ideals of $\tilde{A}$ and the set of weak*-closed split faces of $S(\tilde{A})$. It restricts to a bijection between the weak*-closed split faces of $S(\tilde{A})$ containing $\chi_0$, and the JB-ideals of $\tilde{A}$ included in $A$, which are just the JB-ideals of $A$.
\end{proof}

\subsection{The atomic representation}\label{AtRepSect}

Let $A$ be a JB-algebra. Then the bidual $A^{**}$ of $A$ has a unique structure of JBW-algebra such that $A$ is a JB-subalgebra of $A^{**}$, see \cite[Cor.\ 2.50]{AS03}. Each state on $A$ extends uniquely to a normal state on $A^{**}$, and the state space of $A$ is affinely isomorphic to the normal state space of $A^{**}$. We will identify $S(A)$ with $K(A^{**})$, which is a norm-closed face of $S(A^{**})$.\\
\ind For each $\sigma \in S(A)$ there exists a smallest projection $p \in \Pc(A^{**})$ such that $\sigma(p)=1$; we call $p$ the \emph{support projection} of $\sigma$ and write $\mathrm{s}(\sigma) := p$. The state $\sigma \in S(A)$ is pure if and only if $\mathrm{s}(\sigma) \in \Pc(A^{**})$ is an atom. 
The assignments $\sigma \mapsto \mathrm{s}(\sigma)$ and $ p \mapsto \hat{p}|_A$ define mutually inverse bijections between $\partial_e S(A)$ and the set of atoms in $A^{**}$, where $\hat{p}\colon A^{**} \to \R$ is given by \eqref{Up}.\\
\ind Let $z$ be the central projection in $A^{**}$ such that $A^{**}_z=A^{**}_{at}$. It follows from the Krein--Milman theorem that the map $U_z|_A\colon A \to A^{**}_{at}$ is an injective Jordan homomorphism, called the \emph{atomic representation} of $A$. According to \eqref{Mat}, the JBW-algebra $A^{**}_{at}$ is isomorphic to the $\ell^\infty$-direct sum of the atomic JBW-factors $A^{**}_c$, where $c$ ranges over the atoms in $Z(A^{**}_{at})$. To each such atom $c$, we associate the homomorphism
\begin{equation}\label{pic}
\pi_c\colon A \to A^{**}_c, \quad x \mapsto U_c(x).
\end{equation}
The atomic representation of $A$ is the direct sum of these representations:
$$\bigoplus \pi_c \colon A \to A^{**}_{at} = \bigoplus A^{**}_c,$$
where $c$ ranges over the atoms in $Z(A^{**}_{at})$.

\begin{definition}\label{csup}
Let $\sigma \in \partial_e S(A)$. The \emph{central carrier} of $\sigma$ is the least central projection in $A^{**}$ with value $1$ on $\sigma$ and is denoted $c(\sigma)$.
\end{definition}

One checks that the central carrier of $\sigma$ is the central cover of the support projection of $\sigma$, hence $c(\sigma) = c(\mathrm{s}(\sigma))$ is an atom in $Z(A^{**}_{at})$. The \emph{GNS-representation} attached to $\sigma$ is defined, in terms of \eqref{pic}, by
\begin{equation*}
\pi_\sigma := \pi_{c(\sigma)}.
\end{equation*}
In view of \Cref{xiexa}, $\pi_{\sigma}$ is the JB-analogue of the GNS-representation attached to a state on a C*-algebra.

\section{The irreducible spectrum of a JB-algebra}\label{IrrSect}
This section centres around the irreducible spectrum $\hat{A}$ and the primitive spectrum $\check{A}$ of a JB-algebra. The irreducible spectrum of a C*-algebra is traditionally defined as the set of isomorphism classes of irreducible representations. However, we find it more convenient and intrinsic to define $\hat{A}$ as the set of minimal atomic central projections in the bidual of $A$. In \Cref{PrimPrim} we discuss preliminary results on irreducible representations and primitive ideals and motivate our definition of $\hat{A}$.\\
\ind Both spectra carry a natural topology called the \emph{Jacobson} resp.\ \emph{hull-kernel} topology. Although the primitive spectrum (or primitive ideal space) $\check{A}$ of a JB-algebra has been studied by several authors \cite{HOJCStr, Alfsen71}, the irreducible spectrum $\hat{A}$ seems to have attracted less attention in the literature. Therefore, we will establish several basic facts concerning these topological spaces in \Cref{IrrPrimSect}.

\subsection{Irreducible representations and primitive ideals}\label{PrimPrim}
We first define the analogue of irreducible representations of a C*-algebra for a JB-algebra $A$. The primitive ideals of $A$ will then be defined as the kernels of the irreducible representations of $A$.\\
\ind Recall that a *-representation of a C*-algebra $\Ac$ is a *-homomorphism of $\Ac$ into $\Lc(H)$ for some complex Hilbert space $H$, equivalently, into an atomic von Neumann factor. Moreover, a *-representation $\pi\colon \Ac \to \Lc(H)$ is irreducible, i.e.\ $H$ has precisely two (closed) $\pi(\Ac)$-invariant subspaces, if and only if $\pi(\Ac)$ is $\sigma$-weakly dense in $\Lc(H)$. Note that the atomic von Neumann factors are precisely the C*-algebras of the form $\Lc(H)$ for some complex Hilbert space $H$. This motivates the following definition. We remark that the terms
\emph{type-I factor representation} \cite[Def.\ 4.7]{AS03} and \emph{dense representation} \cite[§2, Definitions]{AHOS} are also used in the literature.

\begin{definition}
Let $A$ be a JB-algebra. An \emph{irreducible representation} of $A$ is a homomorphism $\pi\colon A \to V$ of $A$ into an atomic JBW-factor $V$ such that $\pi(A)$ is $\sigma$-weakly dense in $V$. Two irreducible representations $\pi\colon A \to V$ and $\pi' \colon A \to V'$ are said to be \emph{isomorphic} if there exists an isomorphism $\alpha\colon V \to V'$ such that $\pi' = \alpha \circ \pi$.
\end{definition}

If $c$ is an atom of $Z(A^{**}_{at})$, then $A^{**}_c$ is an atomic JBW-factor and $\pi_c = U_c|_A \colon A \to A^{**}_c$ is an irreducible representation. Conversely, by the following lemma each irreducible representation of $A$ is isomorphic to $\pi_c$ for a unique atom $c$ of $Z(A^{**}_{at})$. To a large extent, this lemma follows from \cite[Lem.\ 2.1 and Prop.\ 2.2]{AHOS}, but here we take a different perspective centring on the atoms of $Z(A^{**}_{at})$ rather than on split faces of $S(A)$.

\begin{lemma}\label{NewLem} Let $A$ be a JB-algebra. Then the assignment $c \mapsto \pi_c$ induces a bijection between the set of atoms of $Z(A^{**}_{at})$ and the set of isomorphism classes of irreducible representations of $A$.
\end{lemma}
\begin{proof}
Let $\pi\colon A \to V$ be an irreducible representation of $A$, where $V$ is an atomic JBW-factor. By \cite[Thm.\ 2.65]{AS03} there exists a unique $\sigma$-weakly continuous Jordan homomorphism $\tilde{\pi}\colon A^{**} \to V$ such that $\tilde{\pi}|_A = \pi$. Then $\ker(\tilde{\pi})$ is a $\sigma$-weakly closed ideal of $A^{**}$, hence by \cite[Prop.\ 2.39]{AS03} there exists a unique central projection $c$ in $A^{**}$ such that $\ker(\tilde{\pi})=A^{**}_{1-c}$. By \cite[Thm.\ 2.67]{AS03} the image $\tilde{\pi}(A^{**})$ is the $\sigma$-weak closure of $\pi(A)$, which equals $V$ by assumption. Since $\tilde{\pi}$ is a surjective $\sigma$-weakly continuous Jordan homomorphism, it induces an isomorphism $\alpha\colon A^{**}_c = A^{**}/\ker(\tilde{\pi}) \to V$ such that $\tilde{\pi} = \alpha \circ U_c$. It follows that $c$ is an atom in $Z(A^{**}_{at})$ such that $\pi = \tilde{\pi}|_A = \alpha \circ U_c|_A = \alpha \circ \pi_c$, i.e.\ $\pi$ and $\pi_c$ are isomorphic. Applying this argument to $\pi = \pi_c$ shows that $A^{**}_{1-c}= \ker(\widetilde{\pi_c})$, whence $c$ is uniquely determined by $\pi$.
\end{proof}

\begin{definition} Let $A$ be a JB-algebra. A \emph{primitive ideal} of $A$ is the kernel $\ker \pi$ of some irreducible representation $\pi\colon A \to V$ of $A$.
\end{definition}

The following two lemmas are well-known for C*-algebras, but we could not find a reference for JB-algebras.

\begin{lemma}\label{primprime}
Each primitive ideal of a JB-algebra $A$ is prime.
\end{lemma}
\begin{proof}
Let $\pi\colon A \to V$ be an irreducible representation of $A$. Suppose that $I,J\subset A$ are Jordan ideals with $I \circ J \subset \ker(\pi)$. Then $\pi(I) \circ \pi(J) = 0$. Because $\pi(A)$ is $\sigma$-weakly dense in $V$ and the product in $V$ is separately $\sigma$-weakly continuous, it follows from $\pi(A) \circ \pi(I) \subset \pi(I)$ that $V \circ \overline{\pi(I)} \subset \overline{\pi(I)}$, where bar denotes $\sigma$-weak closure. Therefore, $\overline{\pi(I)}$ and $\overline{\pi(J)}$ are JB-ideals of $V$ with $\overline{\pi(I)} \circ \overline{\pi(J)} \subset \overline{\pi(I) \circ \pi(J)} = \{0\}$. Since $V$ is a prime JB-algebra by \Cref{Lem}, it follows that $\overline{\pi(I)} = 0$ or $\overline{\pi(J)} = 0$, whence $I \subset \ker \pi$ or $J \subset \ker \pi$.
\end{proof}

We will need the following lemma in the next section.

\begin{lemma}\label{INT}
Each JB-ideal $I$ of $A$ is the intersection of $A$ with all primitive ideals containing $I$.
\end{lemma}
\begin{proof}
By considering the quotient JB-algebra $A/I$, we may assume $I=0$. The lemma then follows from the injectivity of the atomic representation $A \to A^{**}_{at}$.
\end{proof}

\subsection{The irreducible spectrum and the primitive spectrum}\label{IrrPrimSect}
In this section we define and topologize the irreducible spectrum and the primitive spectrum of a JB-algebra $A$, and establish some of their elementary properties. We show that the irreducible spectrum of a hereditary JB-subalgebra (resp.\ quotient JB-algebra) of $A$ is homeomorphic to an open (resp.\ closed) subset of $\hat{A}$. Further, \Cref{kerhull} establishes an anti-isomorphism between the lattice of JB-ideals in $A$ and the lattice of closed subsets of $\hat{A}$ (resp.\ $\check{A}$). As a consequence, we prove in \Cref{PrimIrr} that $A$ is prime if and only if its irreducible spectrum (resp.\ primitive spectrum) is an irreducible topological space.\\ 

Throughout this section, $A$ denotes a JB-algebra. We have seen in \Cref{NewLem} that the isomorphism classes of irreducible representations of $A$ correspond bijectively to the atoms in $Z(A^{**}_{at})$. Rather than defining the irreducible spectrum of $A$ as the set of isomorphism classes of irreducible representations of $A$, we opt for the following equivalent definition.

\begin{definition}
Let $A$ be a JB-algebra. The \emph{irreducible spectrum} $\hat{A}$ of $A$ is the set of atoms in $Z(A^{**}_{at})$.
\end{definition}

The irreducible spectrum of a C*-algebra carries a natural topology, called the \emph{Jacobson topology}. The same is true for JB-algebras.\\
\ind For every subset $D \subset A$ we denote
\begin{equation*}
\hull(D) := \{c \in \hat{A}: c \circ D \subset \{0\}\} = \{c\in \hat{A}: D \subset \ker \pi_c\}.
\end{equation*}
Observe that $\hull(D) = \hull(I)$, where $I$ is the JB-ideal of $A$ generated by $D$. We claim that $\{\hull(D): D \subset A\}$ is the collection of closed subsets for a topology on $\hat{A}$. Note first that $\hull(\emptyset)=\hat{A}$ and $\hull(A) = \emptyset$. Closure under arbitrary intersections follows from $\hull(\bigcup_i D_i) = \bigcap_i \hull(D_i)$.
Finally, let $I$ and $J$ be JB-ideals of $A$. For each $c \in \hat{A}$, the primitive ideal $\ker \pi_c$ is prime by \Cref{primprime}, hence $I \circ J \subset \ker \pi_c$ if and only if $I \subset \ker \pi_c$ or $J \subset \ker \pi_c$. It follows that
\begin{equation*}
\hull(I \circ J) = \hull(I) \cup \hull(J).
\end{equation*}
The \emph{Jacobson topology} on $\hat{A}$ is the topology in which the closed sets are $\hull(D)$ for $D\subset A$.\\
\ind The \emph{kernel} of a subset $X\subset \hat{A}$ is defined to be the set
$$\ker(X) := \{a\in A: a\circ X \subset \{0\}\} = \bigcap_{c\in X} \ker \pi_c.$$

\begin{lemma}\label{kerhull} Let $A$ be a JB-algebra. The maps $\ker$ and $\hull$ are mutually inverse anti-isomorphisms between the lattice of JB-ideals of $A$ and the lattice of closed subsets of $\hat{A}$.
\end{lemma}
\begin{proof}
It is straightforward that $\hull(\ker(X))=X$ if $X\subset \hat{A}$ is closed. Let $I$ be a JB-ideal of $A$. For $c\in \hat{A}$ we have $c \circ I = 0$ if and only if $I \subset \ker \pi_c$. Since $I$ is the intersection of those primitive ideals $\ker \pi_c$ in which it is contained by \Cref{INT}, it follows that $\ker(\hull(I))=I$.
\end{proof}

\begin{definition}
The \emph{primitive spectrum} $\check{A}$ of $A$ is the set of primitive ideals of $A$.
\end{definition}
From the definition of a primitive ideal and \Cref{NewLem}, we have a surjective map
\begin{align*}
\hat{A} &\to \check{A},\\
c &\mapsto \ker \pi_c.
\end{align*}
We give $\check{A}$ the quotient topology. Explicitly, a set $Y \subset \check{A}$ is closed if and only if there exists a JB-ideal $I\subset A$ with $Y = \{J \in \check{A}: I \subset J\}$. Therefore, the topology on $\check{A}$ will be called the \emph{hull-kernel} topology.\\
\ind The following proposition shows that the irreducible spectrum of a hereditary JB-subalgebra of $A$ may be identified with the open subset $\hat{A} \setminus \hull(B)$ of the irreducible spectrum of $A$.

\begin{proposition}\label{Bhat}
Let $B$ be a hereditary JB-subalgebra of a JB-algebra $A$. Then we have a natural homeomorphism $c_A \colon \hat{B} \to \hat{A} \setminus \hull(B)$ sending $d\in \hat{B}$ to its central cover $c_A(d)$ in $A^{**}$.
\end{proposition}
\begin{proof}
Let $\overline{B}$ be the $\sigma$-weak closure of $B$ in $A^{**}$, which we identify with $B^{**}$. According to \cite[Thm.\ 2.3]{Edw77}, there exists a projection $b$ in $A^{**}$ such that $\overline{B} = U_bA^{**}$. For each central projection $w\in A^{**}$ we have that $bw$ is a central projection in $B^{**}$. Further, $w\in \hull(B)$, that is $w\circ B = \{0\}$, is equivalent to $bw = 0$. We claim that the map $\hat{A} \setminus \hull(B) \to \hat{B}$, $w \mapsto bw$ is an inverse to $c_A$.\\
\ind Let $w\in \hat{A}$ with $bw \neq 0$. Then $U_{bw}(B^{**})=U_{bw}(U_w(A^{**}))$ is a corner of the atomic JBW-factor $A^{**}_w$ hence is itself an atomic JBW-factor. Therefore, $bw \in \hat{B}$. Since $0 \neq bw \le w$ and $w$ is a minimal central projection in $A^{**}$, it follows that $w = c_A(bw)$.\\
\ind Conversely, let $z\in \hat{B}$ and set $w := c_A(z)$. Let $u$ be an atom of $B^{**}$ such that $z = c_B(u)$, and put $w' := c_A(u) \in \hat{A}$. We show that $w' = w$. Since $z \ge u$ we have $w \ge w'$. On the other hand, $bw' \in Z(B^{**})$ satisfies $bw' \ge u$, hence $w' \ge bw' \ge c_B(u)=z$ and $w' \ge c_A(z) = w$. Therefore $w=w' \in \hat{A}$, and $w\not\in \hull(B)$ since $bw\ge z \neq 0$. By the previous paragraph, $bw$ is a minimal projection in $Z(B^{**})$, hence $z=bw=bc_A(z)$. We conclude that $z \mapsto c_A(z)$ and $w \mapsto bw$ are mutually inverse bijections.\\
\ind It remains to show that these maps are homeomorphisms. Let $z\in\hat{B}$ and $w:=c_A(z)$, so that $z=bw$. Then $z\circ y=w\circ y$ for all $y\in B$. Hence, for every subset $D\subset B$ one has $z\in\hull_{\hat{B}}(D)$ if and only if $c_A(z)\in\hull(D)$, that is,
\begin{equation*}
c_A(\hull_{\hat{B}}(D))=\hull(D)\setminus\hull(B).
\end{equation*}
Conversely, let $X \subset \hat{A} \setminus \hull(B)$ be relatively closed. Then $X = \hull(J) \setminus \hull(B)$ for some JB-ideal $J$ of $A$. We will prove that $c_A^{-1}(X) = \hull_{\hat{B}}(B \cap J)$ is closed in $\hat{B}$ by showing that
\begin{equation*}
\hull(J)\setminus\hull(B)=\hull(J\cap B)\setminus\hull(B).
\end{equation*}
The inclusion $\subset$ is clear. Conversely, let $w\in\hat{A}\setminus\hull(B)$ with $w\circ J\neq\{0\}$. Since $w\circ B_+\neq\{0\}$, there exists $x\in B$ with $w \circ x^2 \neq 0$. We have $U_x(J)\subset J\cap B$ since $J$ is an ideal and $B$ is a quadratic ideal of $A$. Since $\overline{U_w(J)}$ is a non-zero $\sigma$-weakly closed Jordan ideal of the atomic JBW-factor $\overline{U_w(A)}=U_wA^{**}$ we have $\overline{U_w(J)}=U_wA^{**}$. It follows that
\begin{equation}
    0 \neq w \circ x^2 = U_x(w) \in U_x(\overline{U_w(J)}) \subset \overline{w \circ U_x(J)} \subset \overline{w \circ (J \cap B)}.
\end{equation}
We conclude that $w\circ(J\cap B)\neq\{0\}$, i.e.\ $w\notin\hull(J\cap B)$. Therefore $c_A$ is a homeomorphism, as remained to be shown.
\end{proof}

\begin{lemma}\label{AmodIhat}
    Let $I$ be a JB-ideal of the JB-algebra $A$. Then we have a natural homeomorphism $\hull(I) \cong \widehat{A/I}$.
\end{lemma}
\begin{proof}
Let $z\in A^{**}$ be the central projection such that $\overline{I}=U_zA^{**}$. For $w\in \hat{A}$ we have $w\in \hull(I)$ if and only if $w \circ z = 0$, that is, $w \le 1-z$. The isomorphism between $(A/I)^{**}=A^{**}/U_zA^{**}$ and $U_{1-z}A^{**}$ yields a bijection from $\widehat{A/I}$ to $\hull(I)$. It is straightforward to check that it is a homeomorphism.
\end{proof}

\begin{lemma}\label{T0Q}
Let $A$ be a JB-algebra. The primitive spectrum $\check{A}$ is the largest $T_0$-quotient of the irreducible spectrum $\hat{A}$. In particular, each (semi)continuous real-valued function on $\hat{A}$ factors via $\check{A}$.
\end{lemma}
\begin{proof}
Let $c, c'\in \hat{A}$. Since $\ker(\{c\})=\ker \pi_c$ and $\overline{\{c\}}=\hull \ker(\{c\})$, we see that $\ker \pi_c = \ker \pi_{c'}$ if and only if $\overline{\{c\}}=\overline{\{c'\}}$. Note that $\overline{\{c\}}=\overline{\{c'\}}$ if and only if each closed subset $X\subset \hat{A}$ either contains $\{c,c'\}$ or is disjoint from $\{c,c'\}$. This proves the first assertion, from which the second immediately follows.
\end{proof}

\begin{remark} Using \Cref{T0Q} one may deduce the analogues of \Cref{Bhat} and \Cref{AmodIhat} for the primitive spectrum of a hereditary JB-subalgebra resp.\ quotient of a JB-algebra.
\end{remark}

A non-empty topological space $X$ is called \emph{irreducible} if $X$ cannot be written as the union of two proper closed subsets of $X$. Equivalently, $X$ is irreducible if and only if each non-empty open subset of $X$ is dense. We remark that a reduced commutative ring $R$ is prime (i.e.\ an integral domain) if and only if its Zariski spectrum $\Spec R$ is an irreducible topological space. The following corollary can be viewed as an analogue of this fact for JB-algebras. 

\begin{corollary}\label{PrimIrr}
Let $A$ be a JB-algebra. Then the following are equivalent:
\begin{enumerate}[label={(\roman*)}]
    \item $A$ is prime;
    \item the irreducible spectrum $\hat{A}$ is irreducible;
    \item the primitive spectrum $\check{A}$ is irreducible.
\end{enumerate}
\end{corollary}
\begin{proof}
 A JB-algebra is prime if and only if the infimum of two non-zero ideals in the lattice of ideals is non-zero. A topological space is irreducible if and only if the supremum of two proper closed subsets in the lattice of closed subsets is proper. The lattice of JB-ideals of $A$ is anti-isomorphic to the lattice of Jacobson closed subsets of $\hat{A}$ (resp.\ $\check{A}$) by \Cref{kerhull} and \Cref{T0Q}. The corollary follows.
\end{proof}

\section{JB-algebras have sufficiently many inner automorphisms}\label{TransSect}
The main result of this section is a description of the irreducible spectrum of a JB-algebra $A$ as a quotient of $\partial_e S(A)$ for the action of a certain group $\Gc(A)$ of `inner' automorphisms of $A$. The group $\Gc(A)$, defined in \Cref{GcDef}, consists of infinite products of exponentials of inner Jordan derivations of $A$ with prescribed convergence. To state this result, we recall the central carrier map
\begin{align*}
    c\colon \partial_e S(A) \to \hat{A}, \quad
    \psi &\mapsto c(\psi),
\end{align*}
sending a pure state $\psi \in \partial_e S(A)$ to the unique atom $c$ in $Z(A^{**}_{at})$ such that $\psi(c)=1$.

\begin{theorem}\label{FQI} Let $S(A)$ be the state space of a JB-algebra $A$ endowed with the weak*-topology. Then the central carrier map $c\colon \partial_e S(A) \to \hat{A}$, $\phi \mapsto c(\phi)$ is a topological quotient map for the action of $\Gc(A)$.
\end{theorem}

In \Cref{DerAp} we discuss Jordan derivations and automorphisms and define the group $\Gc(A)$. \Cref{TcSec} contains preliminary results on trace-class elements in a JBW-algebra and the trace-class norm. In \Cref{approxSect}, further preliminary results concerning the approximation of Jordan derivations and automorphisms are given. This section finishes with the proof that $\partial_e S(A)/\Gc(A)$ and $\hat{A}$ agree as sets in \Cref{GcThm}. Using this result we prove in \Cref{suffSect} as \Cref{suffMany} that when $A$ is unital the order unit space $A$ admits sufficiently many inner automorphisms. We will prove \Cref{FQI} in \Cref{FQIintrosect}. This theorem makes possible a short proof that the irreducible spectrum $\hat{A}$ is a Baire space. We then relate the lattices of closed subsets in various topological spaces associated with $A$ to one another, and to the lattice of JB-ideals in $A$.

\subsection{Jordan derivations and automorphisms}\label{DerAp}
Let $A$ be a JB-algebra. Let $\Lc(A)$ be the Banach algebra of bounded linear operators. We denote the operator norm of $\Lc(A)$ simply by $\lVert\cdot\rVert$ and the induced topology by $\nu_A$. The set of surjective isometries of $A$ is $\nu_A$-closed, and in fact a topological group in this topology. Moreover, the group of bijective Jordan homomorphisms $\Aut(A)$ is a closed subgroup. Let $\Aut^0(A)$ be the identity component of the topological group $(\Aut(A), \nu_A)$. We start by proving that $\Aut^0(A)$ fixes the irreducible spectrum and the primitive spectrum of $A$.

\begin{lemma}\label{Zfix} Let $A$ be a JB-algebra. Then $\Aut^0(A)$ fixes each central element in $A$.
\end{lemma}
\begin{proof}
The centre $Z(A)$ of $A$ is an associative JB-algebra, so that $Z(A) \cong C_0(X)$ for some locally compact Hausdorff space $X$. Each Jordan automorphism $g\in \Aut(A)$ restricts to an automorphism of $Z(A)$. Moreover, if $g\in \Aut^0(A)$, then $g|_{Z(A)} \in \Aut^0(Z(A))$. It thus suffices to prove that $\Aut^0(C_0(X))=\{\Id_{C_0(X)}\}$.\\
\ind Let $g\in \Aut(C_0(X)) \setminus \{\Id\}$. There exists a homeomorphism $\phi \neq \Id_X$ of $X$ such that $g(f)=f \circ \phi$ for all $f\in C_0(X)$. Let $x\in X$ such that $\phi(x)\neq x$. Let $f\colon X \to [0,1]$ be continuous with compact support such that $f(x)=0$ and $f(\phi(x))=1$. Then $\lVert g - \Id_{C_0(X)} \rVert \ge \lVert g(f) - f\rVert \ge |f(\phi(x))-f(x)|=1$. It follows that $\{\Id_{C_0(X)}\}$ is $\nu_{C_0(X)}$-open in $\Aut(C_0(X))$, hence $\Aut^0(C_0(X))=\{\Id_{C_0(X)}\}$.
\end{proof}

\begin{proposition}\label{stabId}
Let $A$ be a JB-algebra. Then $\Aut^0(A)$
acts trivially on each of the following:
\begin{enumerate}
    \item the centre $Z(A^{**})$ of $A^{**}$;
    \item the irreducible spectrum $\hat{A}$ of $A$;
    \item the primitive spectrum $\check{A}$ of $A$.
\end{enumerate}
Moreover, $\Aut^0(A)$ stabilizes each JB-ideal of $A$.
\end{proposition}
\begin{proof}
 By means of the canonical isometry $\Lc(A) \rightarrow \Lc(A^{**})$, $T \mapsto T^{**}$ we can view $\Aut^0(A)$ as a topological subgroup of $\Aut^0(A^{**})$. It follows from \Cref{Zfix} applied to the JBW-algebra $A^{**}$ that $\Aut^0(A^{**})$ fixes $Z(A^{**})$ elementwise. Since $\hat{A}$ is by definition a subset of $Z(A^{**})$, the action of $\Aut^0(A)$ on $\hat{A}$ is also trivial. The same holds for $\check{A}$, being a quotient of $\hat{A}$. Moreover, by \Cref{kerhull} the set of closed subsets of $\hat{A}$ is canonically in bijection with the set of JB-ideals of $A$, wherefore $\Aut^0(A)$ acts trivially on the latter set, i.e.\ $\Aut^0(A)$ stabilizes each JB-ideal of $A$.
\end{proof}

A linear map $D\colon A \to A$ is called a \emph{Jordan derivation} of $A$ if $$D(x\circ y)=x\circ D(y)+D(x)\circ y \quad \text{ for all }x,y\in A.$$
The Lie algebra of derivations on $A$ is denoted $\aut(A)$. It is known that Jordan derivations are automatically bounded (see \cite[Sec.\ 1.1]{UpmDer}), that is, $\aut(A) \subset \Lc(A)$. A bounded linear operator $D\in \Lc(A)$ is a Jordan derivation if and only if $\exp(tD) \in \Aut(A)$ for all $t\in \R$.\\
\ind One has $[T_x, T_y] := T_xT_y - T_yT_x \in \aut(A)$ for $x,y\in A$, as follows from the Jordan identity \cite[(6.3), p.\ 22]{Sa80}. The linear span of these derivations
\begin{equation*}
\intl(A) := \left\{\sum_{i=1}^n [T_{x_i}, T_{y_i}]: n \in \Z_{\ge 0}, x_i, y_i \in A\right\}
\end{equation*}
is a Lie ideal of $\aut(A)$ whose elements are called \emph{inner derivations}.

\begin{lemma}\label{xyzNm} Let $A$ be a JB-algebra and let $x,y, z \in A$. Then
\begin{equation*}
\lVert [T_x,T_y](z) \rVert \le \lVert x\rVert \lVert y\rVert \lVert z\rVert.
\end{equation*}
In words, the operator norm of the inner derivation $[T_x, T_y]$ is at most $\lVert x\rVert \lVert y\rVert$.
\end{lemma}
\begin{proof}
Each JB-algebra can be realized as a JB-subalgebra of $B \oplus C(X; \Lc_3(\O)_{sa})$ for some JC-algebra $B$ and compact Hausdorff space $X$, as has been shown in \cite{ASS78}. It therefore suffices to prove the lemma in case $A$ is a JC-algebra and in case $A$ is the Albert algebra $\Lc_3(\O)_{sa}$ of self-adjoint octonionic $3\times 3$-matrices.\\
\ind First, assume that $A$ is a JC-algebra, i.e.\ $A$ is a JB-subalgebra of $\Lc(H)_{sa}$ for some complex Hilbert space $H$. It is easily verified that $$[T_x, T_y](z) = \tfrac{1}{2}[\tfrac{1}{2}[x,y], z].$$ Since the norm of the C*-algebra $\Lc(H)$ is submultiplicative, we have $\lVert \frac{1}{2}(xy-yx)\rVert \le \frac{1}{2}(\lVert xy\rVert + \lVert yx\rVert)\le \lVert x\rVert\lVert y\rVert$. Applying the same bound to $\frac{1}{2}[x,y]$ and $z$ now shows that $$\lVert [T_x, T_y](z)\rVert = \lVert \tfrac{1}{2}[\tfrac{1}{2}[x,y], z]\rVert \le \lVert \tfrac{1}{2}[x,y]\rVert \lVert z\rVert \le \lVert x\rVert \lVert y\rVert \lVert z\rVert.$$
\ind Next, assume that $A = \Lc_3(\O)_{sa}$ is the Albert algebra. By scaling we may suppose that $x$ and $y$ belong to the closed unit ball $B_A$, and will then prove that $\lVert [T_x, T_y](z) \rVert \le \lVert z\rVert$. Observe that $[-1, 1]^3$ is the convex hull of $\{-1, 1\}^3$. By considering the spectral resolution of elements, it follows that each element of $B_A$ is a convex combination of at most $8$ elements $s\in A$ with spectrum $\sigma(s) \subset \{-1, 1\}$, i.e.\ symmetries $s$ with $s^2=1$. By bilinearity of the commutator bracket, we may therefore suppose that $x$ and $y$ are symmetries. Let $p := \frac{1}{2}(1+x)$ and $q := \frac{1}{2}(1+y)$, which are projections in $A$. It is shown in \cite[Thm.\ 6.3]{ShirshovCohn} that the JB-subalgebra $B := \JB(1,p,q,z)$ of $A$ generated by the two projections $p$ and $q$, the unit element and $z$ is a JC-algebra. Since $x,y,z\in B$, by the previous case we find that $\lVert [T_x,T_y](z)\rVert \le \lVert z\rVert$, as desired.
\end{proof}

Let $\lVert \cdot \rVert_{\intl A}$ be the largest seminorm on $\intl A$ such that $\lVert [T_x, T_y] \rVert_{\intl A} \le \lVert x\rVert \lVert y\rVert$ for all $x,y \in A$. This seminorm is given explicitly by
\begin{equation}\label{normDef}
\lVert D\rVert_{\intl A} := \inf \{\sum_{i=1}^n \lVert x_i\rVert \lVert y_i\rVert : D = \sum_{i=1}^n [T_{x_i}, T_{y_i}], n \in \Z_{\ge 0}, x_i, y_i \in A \}.
\end{equation}
 Since $\lVert [T_x, T_y] \rVert \le \lVert x\rVert \lVert y\rVert$ by \Cref{xyzNm}, for each $D\in \intl A$ we have
\begin{equation*}
\lVert D\rVert \le \lVert D\rVert_{\intl A}.
\end{equation*}
Therefore, $\lVert \cdot \rVert_{\intl A}$ is a norm on $\intl A$, and convergence in the norm $\lVert\cdot\rVert_{\intl A}$ implies convergence in the operator norm $\lVert \cdot \rVert_{\Lc(A)}$. The $\ell_1$-space of absolutely summable sequences in $\intl A$ is denoted
\begin{equation*}
\ell_1(\intl A) = \{(D_k)_{k=1}^\infty: D_k \in \intl A, \sum_{k=1}^\infty \lVert D_k\rVert_{\intl(A)} < \infty \}.
\end{equation*}

We denote by $\Ad\colon \Aut(A) \to \Lc(\aut(A))$ the adjoint representation given by $\Ad(g)(D)=gDg^{-1}$. For $g\in \Aut(A)$ and $x,y\in A$ one has $\Ad(g)([T_x, T_y]) = g[T_x, T_y]g^{-1}=[T_{g(x)}, T_{g(y)}] \in \intl(A)$, hence $\Ad(g)$ induces an isometry of the normed space $(\intl(A), \lVert\cdot\rVert_{\intl A})$ for each $g\in \Aut(A)$.\\

\begin{lemma}\label{GcDef}
Let $A$ be a JB-algebra. Then the following defines a normal subgroup of $\Aut(A)$:
\begin{equation}\label{Gceq}
\Gc(A) := \{\nu_A\text{\textendash}\lim_{m\to \infty} (\exp D_1)(\exp D_2) \cdots (\exp D_m): (D_k)_k \in \ell_1(\intl A)\} \subset \Aut(A).
\end{equation}
\end{lemma}
\begin{proof}
Let $(D_k)_k \in \ell_1(\intl A)$.
For all $m < n$ we have
\begin{align*}
\lVert (\exp D_{1})(\exp D_{2})\cdots (\exp D_m) - (\exp D_{1})(\exp D_{2})\cdots (\exp D_n) \rVert &=\\
\lVert (\exp D_{m+1})(\exp D_{m+2})\cdots (\exp D_n) - \Id_A \rVert &\le\\
\prod\nolimits_{k=m+1}^n \exp(\lVert D_k\rVert) - 1 &=
\exp(\sum\nolimits_{k=m+1}^n \lVert D_k\rVert) - 1.
\end{align*}
It follows that the sequence $((\exp D_1)(\exp D_2)\cdots (\exp D_m))_m$ is Cauchy in $\Lc(A)$, hence it has a limit $g_0$ in the Banach space $\Lc(A)$. Since $\Aut(A)$ is a closed subset of $\Lc(A)$, it follows that $g_0 \in \Aut(A)$, hence $\Gc(A) \subset \Aut(A)$.
\\
\ind We now prove that the set $\Gc(A)$ is stable under the conjugation action of $\Aut(A)$. Let $g\in \Aut(A)$ and let $(D_k)_k \in \ell_1(\intl A)$. For each $D\in \intl A$ we have $\Ad(g)D \in \intl A$ and
\begin{equation*}
g(\exp D)g^{-1}=\exp(\Ad(g)D).
\end{equation*} Since $\lVert \Ad(g)D_k\rVert_{\intl A}=\lVert D_k\rVert_{\intl A}$, we see that $(\Ad(g)D_k)_k \in \ell_1(\intl A)$. Since conjugation by $g$ defines a topological automorphism of $(\Aut(A), \nu_A)$, it follows that $g\Gc(A)g^{-1}=\Gc(A)$, as desired.\\
\ind We now prove that $\Gc(A)$ is closed under multiplication. Let $(D_k)_k, (E_l)_l \in \ell_1(\intl A)$. For each $l\ge 0$ let $$g_l := \lim_{m\to \infty} (\exp D_{l+1})(\exp D_{l+2})\cdots (\exp D_m) \in \Aut(A).$$ Since $g_l \exp(E_l) = \exp(\Ad(g_l)E_l) g_l$ and $g_{l} = (\exp D_{l+1})g_{l+1}$, it follows by induction on $n$ that
\begin{align*}
g_0(\exp E_1)(\exp E_2)\cdots (\exp E_n) =\\
(\exp D_1)(\exp \Ad(g_1)E_1)(\exp D_2)(\exp \Ad(g_2)E_2) \cdots \exp(D_{n})\exp(\Ad(g_n)E_n)g_{n}.
\end{align*}
Since $\lVert \Ad(g)E \rVert_{\intl A} = \lVert E\rVert_{\intl A}$ for all $g\in \Aut(A)$ and $E \in \intl A$, we find that $$(D_1, \Ad(g_1)E_1, D_2, \Ad(g_2)E_2, \ldots) \in \ell_1(\intl A).$$

Because $\lVert g_n - \Id_A \rVert \to 0$, we conclude that
\begin{align*}
(\lim_{m\to \infty} (\exp D_1)\cdots (\exp D_m))(\lim_{n \to \infty} (\exp E_1)\cdots (\exp E_n)) &=\\
\lim_{n\to \infty} g_0(\exp E_1)\cdots (\exp E_n) &=\\
\lim_{n \to \infty} (\exp D_1)(\exp \Ad(g_1)E_1)(\exp D_2)(\exp \Ad(g_2)E_2) \cdots \exp(D_{n})\exp(\Ad(g_n)E_n) \in \Gc(A).
\end{align*}
Therefore, $\Gc(A)$ is closed under multiplication.\\
\ind We now show that $\Gc(A)$ is closed under taking inverses. Let $(D_k)_{k} \in \ell_1(\intl A)$ and define $g_0$ as in the preceding paragraph. For each $k \ge 1$, set $D_{-k} = -D_k$. For $k\ge 0$, we set
$$h_k := \lim_{m\to \infty} (\exp D_{-m})(\exp D_{1-m})\cdots (\exp D_{-k-1}) \in \Aut(A).$$
Then $h_0$ is the inverse of $g_0$, so it suffices to prove that $h_0 \in \Gc(A)$. Since $h_k=h_{k+1}(\exp D_{-k-1})$ and $h_k \exp(D_{-k}) = \exp(\Ad(h_k)D_{-k})h_k$, by induction on $m\ge 1$ we find
\begin{align*}
    h_0 &= (\exp \Ad(h_1)D_{-1})h_1\\
    &= (\exp \Ad(h_1)D_{-1})(\exp (\Ad(h_2)D_{-2}))h_2\\
    &= (\exp \Ad(h_1)D_{-1})(\exp \Ad(h_2)D_{-2})\cdots (\exp \Ad(h_m)D_{-m})h_m.
\end{align*}
Since $\lVert \Ad(h_m)D_{-m} \rVert_{\intl A} = \lVert D_{-m}\rVert_{\intl A}$, we see that
$$(\Ad(h_1)D_{-1}, \Ad(h_2)D_{-2}, \ldots ) \in \ell_1(\intl A).$$
Because $\lVert h_m - \Id_A \rVert \to 0$, we conclude from these equations that $g_0^{-1} = h_0 \in \Gc(A)$.\\
\ind We conclude that $\Gc(A)$ is a normal subgroup of $\Aut(A)$.
\end{proof}

\begin{remark}\label{lrGc}
We have defined $\Gc(A)$ in \eqref{Gceq} as consisting of right-infinite products.
However, since $\Gc(A)$ is closed under inverses, it is equivalent to define $\Gc(A)$ using left-infinite products. That is, we have
\begin{equation}\label{Gceq2}
\Gc(A) = \{\nu_A\text{\textendash}\lim_{m\to \infty} (\exp D_m)(\exp D_{m-1}) \cdots (\exp D_2)(\exp D_1): (D_k)_k \in \ell_1(\intl A)\}.
\end{equation}
\end{remark}

It is clear from \eqref{Gceq} that
\begin{equation}\label{incl}
\Gc(A) \subset \overline{\langle \exp \intl A \rangle}^{\nu_A} \subset \Aut^0(A).
\end{equation}
Moreover, it is not difficult to show that $\Gc(A)$ is path-connected. Our preference for the group $\Gc(A)$ over the other two candidates, whose definition is admittedly more straightforward, derives from the following extension property.

\begin{lemma}
    Let $\kappa \colon A \to B$ be a homomorphism of JB-algebras.
    \begin{enumerate}
        \item For each $D\in \intl(A)$ and $\epsilon > 0$ there exists $E\in \intl(B)$ such that
    \begin{equation*}
        E \circ \kappa = \kappa \circ D \quad \text{ and } \quad \lVert E\rVert_{\intl B} < \lVert D\rVert_{\intl A} + \epsilon.
    \end{equation*}
    \item For each $g\in \Gc(A)$ there exists $h \in \Gc(B)$ such that $$h \circ \kappa = \kappa \circ g.$$
    \end{enumerate}
\end{lemma}
\begin{proof}
(i) Let $D \in \intl A$ and $\epsilon > 0$. Using the definition of $\lVert\cdot\rVert_{\intl A}$ we can find $n \in \Z_{\ge 0}$ and $x_{j}, y_{j} \in A$, where $1\le j \le n$, such that
$$D = \sum_{j=1}^{n} [T_{x_{j}}, T_{y_{j}}] \text{ and } \sum_{j=1}^{n} \lVert x_{j}\rVert \lVert y_{j}\rVert < \lVert D\rVert_{\intl A} + \epsilon.$$
Put
\begin{equation*}E := \sum_{j=1}^{n} [T_{\kappa(x_{j})}, T_{\kappa(y_{j})}] \in \intl(B).
\end{equation*}
Since $\kappa$ is a Jordan homomorphism, we have
\begin{equation*}
    \kappa(D(z)) = \kappa(\sum_{j=1}^{n}[T_{x_{j}}, T_{y_{j}}](z)) = \sum_{j=1}^{n}[T_{\kappa(x_{j})}, T_{\kappa(y_{j})}](\kappa(z)) = E(\kappa(z)).
\end{equation*}
Since $\kappa$ is contractive, we have
\begin{equation*}
\lVert E\rVert_{\intl B} \le \sum_{j=1}^{n} \lVert \kappa(x_{j})\rVert \lVert \kappa(y_{j}) \rVert \le \sum_{j=1}^{n} \lVert x_{j}\rVert\lVert y_{j}\rVert< \lVert D\rVert_{\intl A} + \epsilon.
\end{equation*}
We conclude that $\kappa \circ D = E \circ \kappa$ and $\lVert E\rVert_{\intl B}< \lVert D\rVert_{\intl A} + \epsilon$, as desired.\\
(ii) Let $g\in \Gc(A)$ and let $(D_k)_k \in \ell_1(\intl A)$ such that $$g = \nu_A\text{\textendash}\lim_{m\to \infty} (\exp D_1)(\exp D_2)\cdots (\exp D_m).$$
Using part (i), for each $k\ge 1$ we can find $E_k \in \intl(B)$ such that $\kappa \circ D_k = E_k \circ \kappa$ as well as $\lVert E_k \rVert_{\intl(B)} \le \lVert D_k\rVert_{\intl A}+2^{-k}$. We then have $(E_k)_k \in \ell_1(\intl B)$ since
\begin{equation*}
\sum_{k=1}^\infty \lVert E_k\rVert_{\intl B} \le \sum_{k=1}^\infty \lVert D_k\rVert_{\intl A} + \sum_{k=1}^\infty 2^{-k} = \sum_{k=1}^\infty \lVert D_k\rVert_{\intl A} + 1 < \infty.
\end{equation*}
Using \Cref{GcDef} the sequence $(E_k)_k \in \ell_1(\intl B)$ yields a well-defined automorphism
\begin{equation*}
    h := \nu_B\text{\textendash}\lim_{m\to \infty} (\exp E_1)(\exp E_2)\cdots (\exp E_m) \in \Gc(B).
\end{equation*}
It remains to show that $h \circ \kappa = \kappa \circ g$. It follows from $\kappa \circ D_k = E_k \circ \kappa$ that $\kappa \circ D_k^j = E_k^j \circ \kappa$ for all $j\ge 0$. The exponential series yields that
\begin{equation*}
    \kappa \circ \exp(D_k) = \exp(E_k) \circ \kappa.
\end{equation*}
Consequently, for each $m\ge 1$ we have
\begin{equation*}
    \kappa \circ (\exp D_1)(\exp D_2)\cdots (\exp D_m) = (\exp E_1)(\exp E_2)\cdots (\exp E_m) \circ \kappa.
\end{equation*}
Taking the limit $m\to \infty$ in operator norm yields $\kappa \circ g = h \circ \kappa$, as desired.
\end{proof}

It is not clear to the authors whether the same extension property is fulfilled by the assignments $A \mapsto \overline{\langle \exp \intl A\rangle}^{\nu_A}$ and $A \mapsto \Aut^0(A)$.


\subsection{Trace-class elements in JBW-algebras}\label{TcSec}
Let $M$ be a JBW-algebra. Following \cite[Def.\ 5.65]{AS03}, we call an element $a\in M$ \emph{
trace-class} if there exist orthogonal atoms $p_1,p_2,\ldots$ (i.e.\ $p_i \circ p_j = 0$ if $i \neq j$) and real numbers $\lambda_1,\lambda_2,\ldots$ such that
$$ a = \sum_{k=1}^\infty \lambda_k p_k \text{ and } \sum_{k=1}^\infty |\lambda_k| < \infty.$$
The trace-class elements form a Jordan ideal $M_{tr}$ of $M$; see \cite[Lemma 5.69]{AS03}. The trace resp.\ trace norm of $a$ are defined by
$$\tr(a) := \sum_{k=1}^\infty \lambda_k, \quad \lVert a\rVert_{tr} := \sum_{k=1}^\infty |\lambda_k|.$$
Then $(M_{tr}, \lVert\cdot\rVert_{tr})$ is a Banach space, on which $\tr \colon M_{tr} \to \R$ is a continuous linear functional.
\\
\ind If $M = \Lc(H)_{sa}$, then $M_{tr}$ consists of the self-adjoint trace-class operators on $H$ \cite[p.\ 183]{AS03}, and the functional $\tr$ is given by the usual trace of a trace-class operator. We have the following norm inequality, which is well known for trace-class operators on Hilbert space.

\begin{lemma}\label{treq} Let $x,y\in M$ and $a\in M_{tr}$. Then the element $x\circ a$ is trace-class and $$\lVert x \circ a\rVert_{tr}\le \lVert x\rVert \lVert a\rVert_{tr}.$$
Furthermore, we have
\begin{equation}
    \lVert [T_x, T_y](a)\rVert_{tr} \le \lVert x\rVert \lVert y\rVert \lVert a\rVert_{tr}.
\end{equation}
\end{lemma}
\begin{proof}
Define $\tau_a, \tau_{a\circ x}\in M_*$ by $\tau_{a}(z) = \tr(a \circ z)$ and $\tau_{a\circ x}(z)=\tr((a\circ x)\circ z)$ for $z\in M$ (cf.\ \cite[Thm.\ 5.70]{AS03}). As remarked on \cite[p.\ 183]{AS03}, the argument in \cite[Lemma 5.18]{AS03} yields the associativity property $\tr((a\circ w)\circ z)=\tr(a\circ (w\circ z))$ for all $w,z\in M$. We find that
$$\tau_{a\circ x}(z)=\tr((a\circ x)\circ z)=\tr(a\circ (x\circ z))=\tau_a(x\circ z) = T_x^*(\tau_a)(z).$$ Using \cite[Lemma 5.60 and Thm.\ 5.70]{AS03} we obtain
$$\lVert a\circ x\rVert_{tr} = \lVert \tau_{a\circ x}\rVert = \lVert T_x^*(\tau_a)\rVert \le \lVert T_x\rVert \lVert \tau_a\rVert = \lVert x\rVert \lVert a\rVert_{tr}.$$
Similarly, by iterated application of the associativity property, we have
\begin{align*}
    \tau_{[T_x,T_y](a)}(z) = \tr([T_x, T_y](a) \circ z) &= \tr((x \circ (y \circ a)) \circ z - (y \circ (x\circ a)) \circ z)\\
    &= \tr(a \circ ((z \circ x) \circ y) - a \circ ((z \circ y) \circ x))\\
    &= \tr(a \circ [T_y, T_x](z)) = \tau_a([T_y, T_x](z)) = [T_y, T_x]^*(\tau_a)(z).
\end{align*}
Using \Cref{xyzNm}, we infer that
\begin{equation}
    \lVert [T_x, T_y](a) \rVert_{tr} = \lVert \tau_{[T_x,T_y](a)} \rVert = \lVert [T_y, T_x]^*(\tau_a)\rVert \le \lVert [T_y, T_x]\rVert \lVert \tau_a \rVert \le \lVert x\rVert \lVert y\rVert \lVert a\rVert_{tr}.
\end{equation}
\end{proof}
Note that although $M_{tr}$ is an ideal of $M$, it is generally not norm-closed.


\ind The following two results show that multiplication by trace-class elements converts $\sigma$-strong convergence (on bounded sets) into convergence in the trace-norm. Recall that $z_j \to z$ in the $\sigma$-strong topology if and only if $\phi((z_j - z)^2) \to 0$ for each normal positive functional (or normal state) $\phi \in M_*$.

\begin{proposition}\label{MtrThm} Let $M$ be a JBW-algebra and let $a\in M_{tr}$ be a trace-class element. Then the map
\begin{equation*}
\{\cdot,a,\cdot\}\colon M \times M \to M_{tr}, \quad (x, y) \mapsto \{x, a, y\}
\end{equation*}
is jointly $\sigma$-strong-to-$\lVert\cdot\rVert_{tr}$ continuous.
\end{proposition}
\begin{proof}
Let $u \in M_{tr}$ be an atom and let $x,y \in M$. Using \cite[Lemma 1.30]{AS03} and the fact that $U_x(u)$ is a multiple of an atom, we have $\lVert U_xu\rVert_{tr} = \lVert U_xu\rVert = \lVert U_u(x^2)\rVert = \hat{u}(x^2).$ Since $\{x,u,y\} = \frac{1}{4}(U_{x+y}(u) - U_{x-y}(u))$, we obtain
$$\lVert\{x, u, y\}\rVert_{tr} \le \tfrac{1}{4} (\hat{u}((x+y)^2)+\hat{u}((x-y)^2)) = \tfrac{1}{2}(\hat{u}(x^2)+\hat{u}(y^2)).$$
For any $\lambda > 0$ we have
$$\lVert\{x, u, y\}\rVert_{tr} = \lVert\{\lambda x, u, \lambda^{-1}y\}\rVert_{tr} \le \tfrac{1}{2}(\lambda^2 \hat{u}(x^2) + \lambda^{-2} \hat{u}(y^2)).$$
If $\hat{u}(x^2) \hat{u}(y^2) > 0$ taking $\lambda = (\hat{u}(y^2)/\hat{u}(x^2))^{1/4}$ yields
\begin{equation*}
\lVert\{x, u, y\}\rVert_{tr} \le \hat{u}(x^2)^{1/2}\hat{u}(y^2)^{1/2}.
\end{equation*}
If $\hat{u}(x^2)=0$ (resp.\ $\hat{u}(y^2)=0$), the same conclusion follows by letting $\lambda \to \infty$ (resp.\ $\lambda \to 0$).\\
Let $(x_i)_i$ and $(y_i)_i$ be nets in $M$ converging $\sigma$-strongly to $x$ resp.\ $y$. Since
$$\{x_i, u, y_i\} - \{x, u, y\} = \{x_i - x, u, y_i - y\} + \{x_i - x, u, y\} + \{x, u, y_i - y\},$$ we obtain
\begin{align}\label{ntrip}
\lVert \{x_i, u, y_i\} - \{x, u, y\} \rVert_{tr} &\le \hat{u}((x_i-x)^2)^{1/2}\hat{u}((y_i-y)^2)^{1/2} \\&\phantom{=} + \hat{u}((x_i-x)^2)^{1/2}\hat{u}(y^2)^{1/2} + \hat{u}(x^2)^{1/2}\hat{u}((y_i-y)^2)^{1/2}. \notag
\end{align}
Now write $a = \sum_{k=1}^\infty \lambda_k u_k$ where $u_1, u_2, \ldots$ are orthogonal atoms and $\sum_{k=1}^\infty |\lambda_k| = \lVert a \rVert_{tr} < \infty$. Put $\phi := \sum_{k=1}^\infty |\lambda_k| \hat{u}_k \in M_*$. 
By the Cauchy--Schwarz inequality,
\begin{align*}
E_1^{(i)} := \sum_{k=1}^\infty |\lambda_k|^{1/2} \hat{u}_k((x_i-x)^2)^{1/2} \cdot |\lambda_k|^{1/2} \hat{u}_k((y_i-y)^2)^{1/2} &\le\\ (\sum_{k=1}^\infty |\lambda_k|\hat{u}_k((x_i-x)^2))^{1/2}(\sum_{k=1}^\infty |\lambda_k|\hat{u}_k((y_i-y)^2))^{1/2} &=\\ \phi((x_i-x)^2)^{1/2}\phi((y_i-y)^2)^{1/2} &\to 0.
\end{align*}

Similarly,
$$E_2^{(i)} := \sum_{k=1}^\infty |\lambda_k| \hat{u}_k((x_i-x)^2)^{1/2} \hat{u}_k(y^2)^{1/2} \le \phi((x_i-x)^2)^{1/2}\phi(y^2)^{1/2} \to 0,$$
$$E_3^{(i)} := \sum_{k=1}^\infty |\lambda_k| \hat{u}_k(x^2)^{1/2} \hat{u}_k((y_i-y)^2)^{1/2} \le \phi(x^2)^{1/2}\phi((y_i-y)^2)^{1/2} \to 0.$$

Using \eqref{ntrip} we obtain as $i\to \infty$ the desired convergence in the trace-norm:
\begin{align*}
\lVert \{x_i, a, y_i\} - \{x, a, y\}\rVert_{tr} \le \sum_{k=1}^\infty |\lambda_k| \lVert \{x_i, u_k, y_i\} - \{x, u_k, y\}\rVert_{tr} \le E^{(i)}_1 + E^{(i)}_2 +E^{(i)}_3 \to 0.
\end{align*}
\end{proof}



\begin{theorem}\label{MtrThmw} Let $M$ be a JBW-algebra and let $a\in M_{tr}$ be a trace-class element. For each positive integer $n$, the map
\begin{align*}
M \times M \times \cdots \times M &\to (M_{tr}, \lVert\cdot\rVert_{tr}),\\
(x_1, x_2, \ldots, x_n) &\mapsto T_{x_1}T_{x_2}\cdots T_{x_n}(a)
\end{align*}
is jointly $\sigma$-strong-to-$\lVert\cdot\rVert_{tr}$ continuous on bounded subsets.
\end{theorem}
\begin{proof}
The case $n=1$ has been shown in \Cref{MtrThm} by taking $y=1_M$. Assume we are given for each $j\in \{1,2,\ldots,n\}$ a bounded net $(x^{(i)}_j)_i$ in $M$ which converges $\sigma$-strongly to $x_j$, say. It is to be shown that $\lim_i \lVert T_{x^{(i)}_1}T_{x^{(i)}_2}\cdots T_{x^{(i)}_n}(a) - T_{x_1}T_{x_2}\cdots T_{x_n}(a)\rVert_{tr} = 0$.\\
\ind For $1\le j< n$, set $y_j := T_{x_{j+1}}T_{x_{j+2}}\cdots T_{x_n}(a)$ and $y_n := a$. Then we see that
$$T_{x^{(i)}_1}T_{x^{(i)}_2}\cdots T_{x^{(i)}_n}(a) - T_{x_1}T_{x_2}\cdots T_{x_n}(a) =
\sum_{j=1}^n T_{x_1^{(i)}}T_{x_2^{(i)}}\cdots T_{x_{j-1}^{(i)}}((x^{(i)}_j - x_j) \circ y_j).$$
By the case $n=1$, since $y_j$ is independent of $i$, we have $$\lVert (x_j^{(i)} - x_j) \circ y_j\rVert_{tr} \stackrel{i}{\to} 0.$$ By assumption, there exists $C>0$ such that $\lVert x^{(i)}_j\rVert \le C$ for all $i$ and $j$. By \Cref{treq}, the restriction of $T_{x^{(i)}_j}$ to $M_{tr}$ has $\lVert\cdot\rVert_{tr}$-operator norm at most $C$. We conclude that $$\lVert T_{x^{(i)}_1}T_{x^{(i)}_2}\cdots T_{x^{(i)}_n}(a) - T_{x_1}T_{x_2}\cdots T_{x_n}(a)\rVert_{tr} \le \sum_{j=1}^{n} C^{j-1} \lVert (x_j^{(i)} - x_j) \circ y_j\rVert_{tr} \stackrel{i}{\to} 0.$$
\end{proof}

\subsection{Approximating Jordan derivations and automorphisms}\label{approxSect}
Throughout this section, $A$ denotes a JB-algebra. We will prove in \Cref{GcThm} that two pure states on $A$ have the same central carrier if and only if they lie in the same $\Gc(A)$-orbit. The proof is based on several results concerning the approximation of Jordan derivations and automorphisms.\\
\ind Let $\tau_A$ be the strong operator topology on $\Lc(A)$, which is weaker than the topology induced by the operator norm, which we denoted $\nu_A$. Note that $\aut(A)$ is $\tau_A$-closed in $\Lc(A)$. Denoting by $\langle S\rangle$ the subgroup generated by a subset $S$ of a group $G$, we have
\begin{equation*}
\intl A \subset \aut A\text{ and }\langle \exp \intl A \rangle \subset \langle \exp \aut A \rangle \subset \Aut^0(A).
\end{equation*}


The question whether these inclusions are equalities, possibly after taking closures in a suitable topology, has been extensively studied for C*-algebras, see e.g.\ \cite{SakCW}. For JB- and JBW-algebras, this question was studied by Upmeier in \cite{UpmDer} and \cite{UpmAut}. For a general JB-algebra $A$, one cannot expect $\aut(A) = \intl(A)$ to hold. In fact, for a JBW-algebra $M$ Upmeier showed \cite[Thm.\ 3.5]{UpmDer} that $\aut(M) = \intl(M)$ if and only if the spin factor representations of $M$ have uniformly bounded dimensions, i.e.\ $M$ has bounded $I_2$-part in the sense of \cite[Def.\ 1.2]{UpmAut}. Moreover, if $M$ is an infinite-dimensional spin factor, then $\intl(M)$ is not dense in $\aut(M)$ with respect to the operator norm topology $\nu_M$, see \cite[Example 3.7]{UpmDer}. Upmeier has shown that $\intl(A)$ is dense in $\aut(A)$ with respect to the strong operator topology $\tau_A$.

\begin{theorem}[Upmeier]\label{UpmInt}
Let $A$ be a JB-algebra. Then
$$\aut(A) = \overline{\intl(A)}^{\tau_A}.$$
\end{theorem}
\begin{proof}
One easily checks that the proof for unital JB-algebras given in \cite[Thm.\ 4.2]{UpmDer} is valid also for non-unital JB-algebras.
\end{proof}

Now let $M$ be a JBW-algebra, which carries the $\sigma$-weak topology and the $\sigma$-strong topology.
We denote by $s_{M}$ (resp.\ $\sigma_M$) the topology on $\Lc(M)$ given by pointwise convergence in the $\sigma$-strong topology (resp.\ in the $\sigma$-weak topology). Note that $\tau_M$ is stronger than $s_{M}$, which in turn is stronger than $\sigma_M$. Because multiplication in $M$ is separately $\sigma$-weakly continuous, we have that $\aut(M)$ is $\sigma_M$- and $s_M$-closed in $\Lc(M)$.\\
\ind If $A$ is a (possibly non-unital) JB-algebra, then $A^{**}$ is a JBW-algebra in which $A$ is $\sigma$-strongly dense (the proof for unital JB-algebras in \cite[Thm.\ 2.69]{AS03} generalizes). We have an injective isometric algebra homomorphism $\iota\colon \Lc(A) \to \Lc(A^{**})$, $\iota(T) = T^{**}$ given by taking biadjoints. The map $\iota$ induces an injective Lie algebra homomorphism from $\aut(A)$ into $\aut(A^{**})$, whose image is dense with respect to the pointwise $\sigma$-strong topology $s_{A^{**}}$.

\begin{theorem}\label{IntAut}
For each JB-algebra $A$ we have
$$\aut(A^{**}) = \overline{\iota(\intl(A))}^{s_{A^{**}}}.$$
\end{theorem}
\begin{proof}
Since $\intl(A^{**})$ is dense in $\aut(A^{**})$ with respect to the strong operator topology by \Cref{UpmInt}, by linearity it suffices to show that each $[T_a, T_b]$ with $a,b\in A^{**}$ is in the $s_{A^{**}}$-closure of $\{\iota([T_x, T_y]): x,y\in A\}$. By Kaplansky's density theorem, choose bounded nets $(x_i)_i$ and $(y_i)_i$ converging $\sigma$-strongly to $a$ resp.\ $b$. Since multiplication on $A^{**}$ is jointly $\sigma$-strongly continuous on bounded sets, we see that $[T_{x_i}, T_{y_i}](x) \to [T_a, T_b](x)$ $\sigma$-strongly for each $x\in A^{**}$. We conclude that $[T_a, T_b]$ is the $s_{A^{**}}$-limit of the net $(\iota([T_{x_i}, T_{y_i}]))_i$ in $\iota(\intl(A))$, as desired.
\end{proof}

The goal of the rest of this section is to prove the analogous result for Jordan automorphisms.

\begin{theorem}\label{ApprThm}
For each JB-algebra $A$ we have
\begin{equation*}
\Aut^{0}(A^{**}) \subset \overline{\iota \langle \exp \intl A \rangle}^{s_{A^{**}}}.
\end{equation*}
\end{theorem}

Upmeier showed in \cite[Thm.\ 2.6(1)]{UpmAut} for a JBW-algebra $M$ that $\Aut^{0}(M) \subset \overline{\langle \exp \intl M\rangle}^{\tau_M}$. He also proved for each unital JB-algebra $B$ as \cite[Thm.\ 2.6(2)]{UpmAut} weak operator density of the group $\Inw(B) := \langle \{U_x: x \in B\text{ invertible}\}\rangle \cap \Aut(B)$ in $\Aut^0(B)$.
Note that \Cref{ApprThm} implies \cite[Thm.\ 2.6(2)]{UpmAut} in view of $\langle \exp \intl A \rangle \subset \overline{\Inw (A)}^{\nu_A}$ (cf.\ \cite[§2, p.\ 25]{UpmAut}) and the fact that the topology $s_{A^{**}}$ on $\iota(\Aut(A)) \subset \Lc(A^{**})$ pulls back along $\iota$ to a topology on $\Aut(A) \subset \Lc(A)$ which is stronger than the weak operator topology.\\
\ind The proof of \Cref{ApprThm} is based on an approximation argument using the $\sigma$-strong topology. Since we will later want to apply essentially the same argument with the topology defined by the norm $\lVert\cdot\rVert_{tr}$ on $M_{tr}$, we give the argument simultaneously for both topologies in the following lemma.


\begin{lemma}\label{claim}
Consider
$$S := \exp (\sum_{j_1=1}^{k_1} [T_{x_{1,j_1}}, T_{y_{1,j_1}}])\exp (\sum_{j_2=1}^{k_2} [T_{x_{2,j_2}}, T_{y_{2,j_2}}]) \cdots \exp (\sum_{j_t=1}^{k_t} [T_{x_{t,j_t}}, T_{y_{t,j_t}}]) \in \langle \exp \intl(A^{**}) \rangle,$$
where $x_{h,j}, y_{h,j} \in A^{**}$ for all $h,j$. Using Kaplansky's density theorem, choose $\sigma$-strongly convergent nets $x^{(i)}_{h,j} \stackrel{i}{\to} x_{h,j}$ and $y^{(i)}_{h,j} \stackrel{i}{\to} y_{h,j}$ where $x^{(i)}_{h,j}, y^{(i)}_{h,j} \in A$ satisfy $\lVert x^{(i)}_{h,j}\rVert \le \lVert x_{h,j}\rVert$ and $\lVert y^{(i)}_{h,j}\rVert \le \lVert y_{h,j}\rVert$ for all $h,i,j$. For each $i$, set
$$S^{(i)} := \exp (\sum_{j_1=1}^{k_1} [T_{x^{(i)}_{1,j_1}}, T_{y^{(i)}_{1,j_1}}])\exp (\sum_{j_2=1}^{k_2} [T_{x^{(i)}_{2,j_2}}, T_{y^{(i)}_{2,j_2}}]) \cdots \exp (\sum_{j_t=1}^{k_t} [T_{x^{(i)}_{t,j_t}}, T_{y^{(i)}_{t,j_t}}]) \in \iota \langle \exp \intl A \rangle.$$
Then the following assertions hold.\\
(1) For each $a\in A^{**}$ we have $S^{(i)}(a) \to S(a)$ in the $\sigma$-strong topology as $i \to \infty$.\\
(2) For each $a\in A^{**}_{tr}$ we have $\lVert S^{(i)}(a) - S(a)\rVert_{tr} \to 0$ as $i \to \infty$.
\end{lemma}
\begin{proof}
For each $h \in \{1,2,\ldots, t\}$ and $i$, define $$D_h := \sum_{j=1}^{k_h} [T_{x_{h,j}}, T_{y_{h,j}}]$$ and $$D^{(i)}_h := \sum_{j=1}^{k_h} [T_{x^{(i)}_{h,j}}, T_{y^{(i)}_{h,j}}],$$ so that
$$S = (\exp D_1)(\exp D_2)\cdots(\exp D_t)$$ and $$S^{(i)} = (\exp D^{(i)}_1)(\exp D^{(i)}_2)\cdots (\exp D^{(i)}_t).$$
Using \Cref{xyzNm} we see that $D_h$ and $D_h^{(i)}$ have operator norm at most $d_h := \sum_{j=1}^{k_h} \lVert x_{h,j}\rVert \lVert y_{h,j} \rVert$.\\
\ind Let $a\in A^{**}$. Then for all $h_1, \ldots, h_m \in \{1, 2, \ldots, t\}$ one has
$$D^{(i)}_{h_1}D^{(i)}_{h_2}\cdots D^{(i)}_{h_m}(a) \stackrel{i}{\to} D_{h_1}D_{h_2}\cdots D_{h_m}(a)$$
in the $\sigma$-strong topology, because multiplication on $A^{**}$ is jointly $\sigma$-strongly continuous on bounded sets. Moreover, if $a\in A^{**}_{tr}$ then the convergence is in trace norm by virtue of \Cref{MtrThmw}. It follows from the exponential series that
\begin{align*}
S^{(i)}(a) - S(a) &= (\exp D^{(i)}_1)(\exp D^{(i)}_2)\cdots (\exp D^{(i)}_t)(a) - (\exp D_1)(\exp D_2)\cdots (\exp D_t)(a)\\
&= \sum_{n_1,n_2,\ldots,n_t=0}^{\infty} \frac{(D^{(i)}_{1})^{n_1}(D^{(i)}_{2})^{n_2} \cdots (D^{(i)}_{t})^{n_t}(a) - D_1^{n_1}D_2^{n_2}\cdots D_t^{n_t}(a)}{n_1!n_2!\cdots n_t!}.
\end{align*}
\ind We claim that the above expression converges $\sigma$-strongly to $0$ as $i \to \infty$. Using that $\lVert D_h\rVert \le d_h$ and $\lVert D_h^{(i)}\rVert \le d_h$ we can bound each term of the series in norm by $2\lVert a\rVert d_1^{n_1}\cdots d_t^{n_t}/(n_1!n_2!\cdots n_t!)$. Moreover, the series $\sum_{n_1,\ldots,n_t=0}^\infty d_1^{n_1}\cdots d_t^{n_t}/(n_1!n_2!\cdots n_t!) = \exp(d_1)\cdots \exp(d_t)$ is convergent. Since each term in the series converges $\sigma$-strongly to $0$ as $i \to \infty$, it follows that the net $(S^{(i)}(a) - S(a))_i$ is $\sigma$-strongly null, showing (1).\\
\ind Now assume in addition that $a \in A^{**}_{tr}$. In this case, we can bound each term in the $\lVert \cdot \rVert_{tr}$-norm using \Cref{treq} by $2\lVert a\rVert_{tr} d_1^{n_1}\cdots d_t^{n_t}/(n_1!n_2!\cdots n_t!)$. Moreover, each individual term is $\lVert \cdot \rVert_{tr}$-null by \Cref{MtrThmw}. We conclude that $\lVert S^{(i)}(a) - S(a)\rVert_{tr} \to 0$ as $i \to \infty$, which shows (2).
\end{proof}

\begin{proof}[Proof~of~\Cref{ApprThm}]
According to \cite[Thm.\ 2.6(1)]{UpmAut} we have $\Aut^0(A^{**}) \subset \overline{\langle \exp \intl A^{**}\rangle}^{\tau_{A^{**}}}.$ It follows from \Cref{claim} that $$\langle \exp \intl A^{**}\rangle \subset \overline{\iota(\langle \exp \intl A\rangle)}^{s_{A^{**}}}.$$
Since $\tau_{A^{**}}$ is stronger than $s_{A^{**}}$, \Cref{ApprThm} follows.
\end{proof}


Finally, we prove \Cref{GcThm} in the equivalent formulation \Cref{JBAP}. In order to keep notation simple, we identify $T\in \Aut(A)$ and $D \in \aut A$ with $\iota(T) = T^{**} \in \Aut(A^{**})$ resp.\ $\iota(D) = D^{**} \in \aut(A^{**})$, the extensions to $A^{**}$ given by the biadjoint.

\begin{theorem}\label{GcA} Let $A$ be a JB-algebra. Let $p,q\in A^{**}$ be atoms with $c(p)=c(q)$. Then there exists $T \in \Gc(A)$ with $T(p)=q$.
\end{theorem}
\begin{proof}
Let $M := A^{**}$ be the bidual of $A$. We may assume that $p$ and $q$ are distinct. Let $e = p \vee q$ be the supremum of $p$ and $q$ in the projection lattice of $M$. Since $c(p)=c(q)$, by \cite[Lem.\ 5.53]{AS03} the corner $M_e := U_e(M)$ is a spin factor. Let $V \subset M_e$ be a three-dimensional subspace containing $p$, $q$ and $e$. Then $V$ is a JB-subalgebra of the spin factor $M_e$ and in fact a $3$-dimensional spin factor $V = \R e + H$. Choose an oriented orthonormal basis $(e_1, e_2)$ of the Hilbert space $H$. Then $u := 2p-e$ and $v := 2q-e$ are symmetries of $V$, which are contained in $H$. For $x\in H$ we have $[T_{e_2}, T_{e_1}](x) = \langle e_1, x\rangle e_2 - \langle e_2, x\rangle e_1,$ so $[T_{e_2}, T_{e_1}]|_H$ is the infinitesimal generator of a rotation group on $H$ whose matrix representation in the basis $(e_1, e_2)$ is
\begin{align*}
\exp(t[T_{e_2}, T_{e_1}])|_H = \begin{pmatrix} \cos t & -\sin t\\
\sin t & \cos t
\end{pmatrix}.
\end{align*}

\ind Write $f := \measuredangle (p, q) \in (-\pi , \pi]$ for the oriented angle from $u$ to $v$. Note that $f$ is defined so as to satisfy
$\exp(f[T_{e_2}, T_{e_1}])(u)=v$. Let $D:= f[T_{e_2}, T_{e_1}] \in \intl(M)$.

Because $e$ commutes with $e_1$ and $e_2$, we see that $\exp D$ fixes $e$, so $p = \frac{1}{2}(u+e)$ and $q=\frac{1}{2}(v+e)$ yield
$$(\exp D)(p) = q, \quad D := [T_{fe_2}, T_{e_1}].$$
Note that each proper symmetry $s \neq \pm e$ in $M_{e}$ is a difference of two orthogonal atoms in $M$, so $\lVert s\rVert_{tr}=2$. It follows that
\begin{equation*}
\lVert p-q\rVert_{tr} = \tfrac{1}{2} \lVert u-v\rVert_{tr} = \sqrt{(1-\cos f)^2+\sin^2 f}.
\end{equation*}
\ind Moreover, by \Cref{stabId}, for each $g\in \Aut^0(A)$ the element $p' := g(p)$ is an atom in $A^{**}$ with $c(p')=c(p)=c(q)$. Consequently, $|\measuredangle(p',q)|$ is defined and the above equation, applied to $p'$ instead of $p$, rewrites as
\begin{equation}\label{ftr}
\tfrac{1}{2}\lVert p'-q\rVert_{tr}^2 = 1-\cos(\measuredangle (p',q)).
\end{equation}

\ind Set $p_0 := p$. We will recursively construct a sequence of atoms $p_1, p_2, \ldots$ in $A^{**}$ with $c(p_k)=c(p)$ and $D_0, D_1, D_2, \ldots$ in $\intl A$ such that for all $k\ge 0$ we have
\begin{equation}\label{Du}
p_{k+1}=(\exp D_k)p_k, \quad \lVert D_k\rVert_{\intl A} \le 2^{-k}|f|, \quad |\measuredangle(p_k, q)|\le 2^{-k}|f|.
\end{equation}
We start by constructing $D_0 \in \intl(A)$ satisfying
\begin{equation}\label{Dub}
\lVert D_0\rVert_{\intl A} \le |\measuredangle(p_0, q)|, \quad |\measuredangle((\exp D_0)p_0, q)| < \tfrac{1}{2}|\measuredangle(p_0, q)|.
\end{equation}
Choose, using Kaplansky's density theorem, $\sigma$-strongly convergent nets $x^{(i)} \stackrel{i}{\to} fe_2$ and $y^{(i)} \stackrel{i}{\to} e_1$ where $x^{(i)}, y^{(i)} \in A$ satisfy $\lVert x^{(i)} \rVert \le |f|$ and $\lVert y^{(i)} \rVert \le 1$. Set $D^{(i)} := [T_{x^{(i)}}, T_{y^{(i)}}]$ and $D := [T_{fe_2}, T_{e_1}]$. According to \Cref{claim}(2) we have $\lVert (\exp D^{(i)})p_0 - q \rVert_{tr} = \lVert (\exp D^{(i)} - \exp D)p_0\rVert_{tr}\to 0$. Using \eqref{ftr} we find that
$\measuredangle((\exp D^{(i)})p_0, q) \to 0$. Let $D_0 := D^{(i_0)} = [T_{x^{(i_0)}}, T_{y^{(i_0)}}]$, where $i_0$ is chosen large enough so that $|\measuredangle ((\exp D^{(i_0)})p_0, q)| < |f|/2$. We then find that $D_0 \in \intl(A)$ and furthermore $\lVert D_0\rVert_{\intl A} \le \lVert x^{(i_0)} \rVert \lVert y^{(i_0)}\rVert \le |f|$. Moreover, $p_1 := (\exp D_0)p_0$ fulfills $|\measuredangle (p_1, q)| < |f|/2$ and is an atom in $M$ with $c(p_1)=c(p_0) = c(p)$. Ergo, we have constructed $D_0$ and $p_1$ satisfying \eqref{Du} as well as \eqref{Dub}.\\
\ind Now let $k\ge 1$ be given and suppose $p_k$ has been defined. If $p_k = q$, then we let $D_j=0$ and $p_{j+1}=p_k$ for all $j\ge k$ and the construction of the sequences is complete. Otherwise, by the same method used to find $D_0$ and $p_1$, we construct $D_k \in \intl A$ with $$\lVert D_k\rVert_{\intl A} \le |\measuredangle(p_k, q)|, \quad |\measuredangle ((\exp D_k)p_k, q)| < \tfrac{1}{2}|\measuredangle(p_k, q)|.$$
Set $p_{k+1} := (\exp D_k)p_k$. By induction we see that $|\measuredangle(p_k, q)|\le 2^{-k}|\measuredangle (p_0, q)|=2^{-k}|f|$, hence $\lVert D_k\rVert_{\intl A} \le |\measuredangle(p_k, q)| \le 2^{-k}|f|$. This completes the construction of the sequences satisfying \eqref{Du}.\\
\ind For each $k\ge 0$, set
$$S_k := (\exp D_{k-1})(\exp D_{k-2})\cdots (\exp D_0).$$
Since $\sum_k \lVert D_k \rVert_{\intl A} \le \sum_{k=0}^\infty 2^{-k}|f| = 2|f| < \infty$, we have $(D_k)_k \in \ell_1(\intl A)$. It follows from \eqref{Gceq2} that $(S_k)_k$ converges in operator norm to some $T \in \Gc(A)$. Moreover, in norm we have $T(p) = \lim_{k \to \infty} S_k(p) = \lim_{k \to \infty} p_{k} = q,$
since $\measuredangle (p_k, q) \to 0$ implies $\lVert p_k - q\rVert \to 0$ due to \eqref{ftr}. We conclude that $T\in \Gc(A)$ satisfies $T(p) = q$, as desired. 
\end{proof}

\begin{theorem}\label{JBAP}
Let $A$ be a JB-algebra and let $p,q\in A^{**}$ be atoms. Then $c(p) = c(q)$ if and only if there exists $T \in \Gc(A)$ such that $T^{**}(p) = q$.
\end{theorem}

\begin{proof}
We have shown the only if direction in the preceding \Cref{GcA}. For the if direction, assume $T\in \Gc(A)$ fulfills $T^{**}(p) = q$. Then $T\in \Aut^0(A)$ by \eqref{incl}, hence $T$ fixes $Z(A^{**})$ elementwise by \Cref{stabId}. It follows that $c(q) = c(T^{**}(p))=T^{**}(c(p))=c(p)$, as desired.
\end{proof}


\begin{theorem}\label{GcThm}
Let $A$ be a JB-algebra.
Let $\phi$ and $\psi$ be pure states on $A$. Then $c(\phi) = c(\psi)$ if and only if there exists $T \in \Gc(A)$ such that $\phi \circ T = \psi$.
\end{theorem}
\begin{proof}
Recall that assigning to a pure state $\sigma$ of $A$ its support projection $\mathrm{s}(\sigma)$ defines a bijection between $\partial_e S(A)$ and the set of atoms of $A^{**}$ such that $c(\sigma)=c(\mathrm{s}(\sigma))$; moreover it is easy to check that $\mathrm{s}(\sigma \circ T) = (T^{**})^{-1}(\mathrm{s}(\sigma))$. Therefore, the present theorem is merely a dual formulation of \Cref{JBAP} and hence proven.
\end{proof}


\subsection{JB-algebras have sufficiently many inner automorphisms}\label{suffSect}
In this section, we will prove that each unital JB-algebra $A$ admits sufficiently many inner automorphisms. More precisely, we prove in \Cref{suffMany} that the weak*-closed split face of $S(A)$ generated by a pure state $\phi \in \partial_e S(A)$ equals the weak*-closed convex hull of the orbit of $\phi$ under the action of the group $\Gc(A)$. The crux of the argument is contained in \Cref{suf}, which will also be the key ingredient in the proof of \Cref{FQI} in the next section.\\
\ind The definition of inner automorphisms is due to Alfsen and Andersen \cite{AlfAnd}.

\begin{definition}
Let $E$ be a complete order unit space with state space $S(E)$. For each pure state $\phi \in \partial_e S(E)$ we denote by $F_\phi$ the smallest weak*-closed split face of $S(E)$ containing $\phi$. An \emph{inner automorphism} of $E$ is a unital automorphism $T$ of $E$ such that $T^*(F_\phi)=F_\phi$ for all $\phi \in \partial_e S(E)$. The group of inner automorphisms of $E$ is denoted $\mathcal{U}(E)$. We say that $E$ admits \emph{sufficiently many inner automorphisms} if for each $\phi \in \partial_e S(E)$ it holds that
\begin{equation*}
F_\phi = \overline{\co}^{w*} \{T^*(\phi): T \in \mathcal{U}(E)\}.
\end{equation*}
\end{definition}

\begin{lemma}\label{GA}
Let $A$ be a unital JB-algebra and let $T\in \Aut(A)$. Then the following are equivalent:
\begin{enumerate}
    \item $T \in \mathcal{U}(A)$, i.e.\ $T$ is an inner automorphism of $A$;
    \item $T$ stabilizes each JB-ideal of $A$;
    \item $T$ acts trivially on the set of primitive ideals $\check{A}$.
\end{enumerate}
Moreover, we have $\Gc(A) \subset \Aut^0(A) \subset \Uc(A)$.
\end{lemma}
\begin{proof}
Let $\phi \in \partial_e S(A)$, and let $F_{\phi}$ be the weak*-closed split face of $S(A)$ generated by $\phi$. It follows from \Cref{suf} that $F_{\phi} = S(A) \cap I^{\perp}$, where $I := \ker \pi_{c(\phi)}$ is a primitive ideal. The equivalence of (i) and (iii) now follows from the bijective correspondence between weak*-closed split faces of $S(A)$ and JB-ideals of $A$, cf.\ \Cref{Ann}. Since each JB-ideal is the intersection of a set of primitive ideals according to \Cref{INT}, it follows that (iii) $\implies$ (ii), whereas the implication (ii) $\implies$ (iii) is trivial.\\
\ind Finally, the group $\Aut^0(A)$ stabilizes each JB-ideal of $A$ by \Cref{stabId}, hence its elements are inner automorphisms of $A$. Having seen that $\Gc(A) \subset \Aut^0(A)$ in \eqref{incl}, we conclude that $\Gc(A) \subset \Aut^0(A) \subset \Uc(A)$.
\end{proof}

The proof of the next theorem is an adaptation of \cite[Thm.\ 4.3.3]{Ped79} to the JB-algebra setting.

\begin{theorem}\label{suf}
Let $A$ be a unital JB-algebra. Let $R \subset \partial_e S(A)$ be a $\Gc(A)$-stable set and put $F:= \overline{\co}^{w*}(R)$. Let $X := \{c(\phi): \phi \in R\} \subset \hat{A}$ be the image of $R$ under the central carrier map.
\begin{enumerate}[label={\upshape (\arabic*)}]
    \item The JB-ideal $I := \ker(X)$ of $A$ satisfies $F = \{\phi \in S(A): \phi(I) = 0\}$, and $F$ is a weak*-closed split face of $S(A)$.
    \item If $R$ is in addition relatively weak*-closed in $\partial_e S(A)$, then $X = \hull(I)$ is Jacobson closed and we have
\begin{equation*}
R = F \cap \partial_e S(A) = \{\phi \in \partial_e S(A): c(\phi) \in X\}.
\end{equation*}
\end{enumerate}
\end{theorem}
\begin{proof}
(1) Since $R$ is $\Gc(A)$-invariant, by \Cref{GcThm} we have $R = \{\phi \in \partial_e S(A): c(\phi) \in X\}$.
Since $S(A)$ is weak*-compact, we have $F := \overline{\co}^{w*} R \subset S(A)$.
Set $I := \bigcap_{\phi \in F} \ker(\phi) = \bigcap_{c \in X} \ker \pi_c$, and let $E = S(A) \cap I^{\perp}$ be the annihilator of $I$ in $S(A)$. We may identify $E$ with the state space of $A/I$.\\
\ind It is clear that $F \subset E$ and we claim that $F = E$. If not, there exists a state $\psi \in E \setminus F$. By the Hahn--Banach theorem, there exists a weak*-continuous affine function $\hat{x}$ on $E$ with $\hat{x}(\psi) > 1$ and $|\hat{x}(\phi)| \le 1$ for all $\phi \in F$. Let $x$ be the element of $A/I$ such that $\phi(x)=\hat{x}(\phi)$ for each $\phi \in E$.\\
\ind We defined $I$ as the kernel of the homomorphism $$\pi_X := \bigoplus_{c\in X} \pi_c\colon A \to \bigoplus_{c\in X} U_cA^{**} =: N.$$
The induced homomorphism $\overline{\pi}_X\colon A/I \to N$ is injective, hence isometric.
Note that $N$ is an atomic JBW-algebra
such that the atoms $u$ in $N$, viewed as atoms in $A^{**}$, correspond bijectively to the elements of $R$ by sending $u$ to the state $\hat{u} \circ \pi_X$ on $A$.
It follows that
\begin{equation*}
\lVert x\rVert_{A/I} = \lVert \overline{\pi}_X(x) \rVert_N = \sup_{u \in N\text{ atom}} \lVert U_u(\overline{\pi}_X(x))\rVert = \sup_{u \in N\text{ atom}} |\hat{u}(\overline{\pi}_X(x))| = \sup_{\phi \in R} |\phi(x)| \le 1.
\end{equation*}
On the other hand, because $E$ is the state space of $A/I$ and contains $\psi$, we find that $$\lVert x\rVert_{A/I} = \sup\nolimits_{\chi \in E} |\chi(x)| \ge \psi(x) > 1,$$ a contradiction. We conclude that $F = E = S(A) \cap I^{\perp}$. Since $F$ is the annihilator in $S(A)$ of the JB-ideal $I$, we find that $F$ is a split face of $S(A)$ by \cite[Cor.\ 5.37]{AS03}.\\
(2) Assume additionally that $R$ is relatively weak*-closed in $\partial_e S(A)$. It follows from Milman's theorem \cite[V.8.3, Lem.\ 5]{DunSch58} that $F \cap \partial_e S(A) = R.$
Therefore, we obtain $$R = F \cap \partial_e S(A) = \{\phi \in \partial_e S(A): \phi(I) = 0\} = \{\phi \in \partial_e S(A): c(\phi) \in \hull(I)\}.$$ Hence the image of $R$ in $\hat{A}$ is given by $X = \{c(\phi): \phi \in R\} = \hull(I)$, which is Jacobson closed.
\end{proof}

\begin{theorem}\label{suffMany} Let $A$ be a unital JB-algebra. Then $A$ has sufficiently many inner automorphisms.
\end{theorem}
\begin{proof}
Let $\psi \in \partial_e S(A)$. It follows from \Cref{suf} that $$F := \overline{\co}^{w*} \{T^*(\psi): T \in \Gc(A)\}$$ is a weak*-closed split face of $S(A)$. Since any closed split face of $S(A)$ is stable under $\Gc(A)$, the weak*-closed split face generated by $\psi$ equals $F$. Since $\Gc(A) \subset \Uc(A)$ by \Cref{GA}, we conclude that $A$ admits sufficiently many inner automorphisms.
\end{proof}

\subsection{The irreducible spectrum as a quotient of the pure state space}\label{FQIintrosect}
Let $A$ be a JB-algebra. One may reformulate \Cref{GcThm} by saying that the central carrier map $c\colon \partial_e S(A) \to \hat{A}$ induces a bijection between $\partial_e S(A)/\Gc(A)$ and $\hat{A}$. In this section, we complete the proof of \Cref{FQI} by showing that this bijection is a homeomorphism for the natural topologies on both sets. With this theorem in hand, we give in \Cref{hatBaire}, following Glimm, a new proof that $\hat{A}$ is a Baire space. Finally, we prove as \Cref{Bij} that the lattice of JB-ideals of $A$ is anti-isomorphic to the lattices of closed subsets of $\hat{A}$, of $\check{A}$ and of $\Delta(A)$.

The proof of \Cref{FQI} in the non-unital case involves the unitization $\tilde{A} := A \oplus \R 1_{\tilde{A}}$, about which we first make some preliminary remarks. The isometric embedding $A \subset \tilde{A}$ induces a weak*-continuous surjective map $\tilde{A}^* \to A^*$, which restricts to a weak*-homeomorphism $S(\tilde{A}) \to Q(A)$, $\chi \mapsto \chi|_A$. Denote by $\chi_0 \in S(\tilde{A})$ the state on $\tilde{A}$ which vanishes identically on $A$. Note that
\begin{equation}\label{deltaetilde}
\partial_e Q(A) = \{0\} \cup \partial_e S(A).
\end{equation}
Set $c_0 := c(\chi_0)$; then $c_0$ is a central atom in $\tilde{A}^{**}$ such that $\tilde{A}^{**}= \R c_0 \oplus A^{**}$. It follows that
\begin{equation}\label{hattilde}
\hat{\tilde{A}} = \{c_0\} \sqcup \hat{A}.
\end{equation}
Moreover, $\{c_0\} = \hull(A)$ is closed in $\hat{\tilde{A}}$, and $\hat{A}$ has the relative topology of $\hat{\tilde{A}}$ by \Cref{Bhat}. However, one cannot view $\hat{\tilde{A}}$ as the one-point compactification of $\hat{A}$, as the example $A=K(H_\C)_{sa}$ with $H_\C$ an infinite-dimensional complex Hilbert space shows.
We now relate the groups $\Gc(A)$ and $\Aut^0(A)$ for a non-unital JB-algebra $A$ to the corresponding groups for its unitization $\tilde{A} = A \oplus \R1_{\tilde{A}}$.

\begin{lemma}\label{AAtilde4}
Let $A$ be a JB-algebra and let $\tilde{A}$ be its unitization. Then we have natural isomorphisms
\begin{equation*}
    \intl(A) \cong \intl(\tilde{A}), \quad \aut(A) \cong \aut(\tilde{A}), \quad \Gc(A) \cong \Gc(\tilde{A}), \quad \Aut^0(A) \cong \Aut^0(\tilde{A}).
\end{equation*}
\end{lemma}
\begin{proof}
First, note that each $T \in \Aut(A)$ extends to a unital automorphism $\tilde{T} \in \Aut(\tilde{A})$ given by $\tilde{T}(x+\lambda1_{\tilde{A}})=T(x)+\lambda 1_{\tilde{A}}$ for $x\in A$ and $\lambda \in \R$. Since $B_{\tilde{A}} \subset [-1,1] 1_{\tilde{A}} + 2B_A$, we see that the natural extension map $(\Aut(A), \nu_A) \to (\Aut(\tilde{A}), \nu_{\tilde{A}})$ is continuous. On the other hand, each $S\in \Aut^0(\tilde{A})$ leaves the ideal $A \subset \tilde{A}$ invariant by \Cref{stabId}, and it is plain that the restriction map $(\Aut^0(\tilde{A}), \nu_{\tilde{A}}) \to (\Aut^0(A), \nu_A)$, $S \mapsto S|_A$ is a continuous group homomorphism. Since it has a continuous inverse, we obtain an isomorphism of topological groups
\begin{equation}\label{Aut0tilde}
    (\Aut^0(A), \nu_A) \cong (\Aut^0(\tilde{A}), \nu_{\tilde{A}}).
\end{equation}
\ind Further, each derivation $D$ of $A$ extends to a derivation $\tilde{D}$ on $\tilde{A}$ with $\tilde{D}(1_{\tilde{A}})=0$. Conversely, let $\tilde{D} \in \aut(\tilde{A})$. Then $\tilde{D}(1)=0$, and for each $x\in A$ one has $\tilde{D}(x^2)=2x\circ \tilde{D}(x) \in A$, whence $\tilde{D}(\tilde{A}) \subset A$. Hence we obtain a natural Lie algebra isomorphism $\aut(A) \cong \aut(\tilde{A})$. Since $1_{\tilde{A}}$ centralizes $A$ and $B_{\tilde{A}} \subset [-1,1] 1_{\tilde{A}} + 2B_A$, we have $\intl(A) \cong \intl(\tilde{A})$ topologically. This fact and the definitions of $\Gc(A)$ and $\Gc(\tilde{A})$ imply that the topological isomorphism \eqref{Aut0tilde} induces an isomorphism $\Gc(A) \cong \Gc(\tilde{A})$. We conclude.
\end{proof}

\begin{proof}[Proof~of~\Cref{FQI}]
First assume that $A$ is a unital JB-algebra. Let $X \subset \hat{A}$ be a Jacobson closed subset. Let $I = \ker(X)$ be the corresponding JB-ideal, so that $X = \hull(I)$. For a pure state $\phi \in \partial_e S(A)$ we have
$$\phi|_I =0 \iff \mathrm{s}(\phi) \circ I = 0 \iff c(\phi) \circ I = 0 \iff c(\phi) \in X.$$
Since $I\subset A$ is $\Gc(A)$-invariant by \Cref{stabId} and \eqref{incl}, it follows that the preimage of $X$ in $\partial_e S(A)$ is weak*-closed and $\Gc(A)$-stable.\\
\ind Conversely, let $R \subset \partial_e S(A)$ be $\Gc(A)$-stable and relatively weak*-closed. Then by \Cref{suf} the image of $R$ in $\hat{A}$ is Jacobson closed. This proves that $c\colon \partial_e S(A) \to \hat{A}$ is a topological quotient map for unital JB-algebras $A$.\\
\ind Now suppose that $A$ is non-unital and let $\tilde{A}$ be its unitization. Recall from \Cref{AAtilde4} the isomorphism $\Gc(A) \cong \Gc(\tilde{A})$. By the previous paragraph, $c\colon \partial_e S(\tilde{A}) \to \hat{\tilde{A}}$ is a quotient map for the action of $\Gc(\tilde{A})$. The restriction of a quotient map to a saturated open subset remains a quotient map. It therefore follows from \eqref{deltaetilde} and \eqref{hattilde} that $c\colon \partial_e S(A) \to \hat{A}$ is a quotient map for the action of $\Gc(A)$.
\end{proof}

Hanche-Olsen has proved that the primitive spectrum of a unital JB-algebra is a Baire space \cite[Cor.\ 4.2]{HOSplit}. Using \Cref{T0Q} one could deduce that the irreducible spectrum $\hat{A}$ is a Baire space as well. However, since we now have \Cref{FQI} at our disposal, we can prove directly that $\hat{A}$ is a Baire space by adapting Glimm's original proof for C*-algebras \cite{GlimmI}.

\begin{theorem}\label{hatBaire} Let $A$ be a JB-algebra. Then the irreducible spectrum $\hat{A}$ is a Baire space.
\end{theorem}
\begin{proof}
By a theorem of Choquet \cite[Cor.\ I.5.14]{Alfsen71}, the set of extreme points $\partial_e Q(A)$ of the compact convex set $Q(A)$ is a Baire space. Since $\partial_e S(A)$ is an open subset of $\partial_e Q(A)$, it is a Baire space as well. The central carrier map $c\colon \partial_e S(A) \to \hat{A}$ is continuous and open, because by \Cref{FQI} it is the topological quotient map for the action of the group $\Gc(A)$ by homeomorphisms. The image of a Baire space under a continuous open map is again a Baire space. This shows that the irreducible spectrum $\hat{A}$ is a Baire space. Finally, it is plain that the largest $T_0$-quotient of a topological space $Y$ is Baire if and only if $Y$ is Baire. Therefore, \Cref{T0Q} yields that $\check{A}$ is a Baire space.
\end{proof}

The following lemma describes the relation between the facial topology on $\Delta(A)$ and the Jacobson topology on $\hat{A}$. Extending \Cref{csup}, we define the \emph{central carrier} of $\psi \in \Delta(A)$ to be the least central projection in $A^{**}$ taking the value $\lVert \psi \rVert$ on $\psi$. Note that $\psi$ is a multiple of the pure state $\psi/\lVert \psi\rVert$ and that one has $c(\psi)=c(\psi/\lVert \psi\rVert)$.

\begin{lemma}\label{DeltaAhat}
Let $A$ be a JB-algebra. The central carrier map $c\colon \Delta(A) \to \hat{A}$ is a topological quotient map. In fact, the map which sends $X \subset \hat{A}$ to $c^{-1}(X) \subset \Delta(A)$ defines a bijection between the closed subsets of $\Delta(A)$ and of $\hat{A}$.
\end{lemma}
\begin{proof}
Recall from \Cref{Ann} that the weak*-closed split faces of $A^*_+$ are given by $I^{\perp} \cap A^*_+$, where $I$ ranges over the JB-ideals of $A$. Therefore, the facially closed subsets of $\Delta(A)$ have the shape $I^{\perp} \cap \Delta(A) = \{\psi \in \Delta(A): \psi|_I = 0\}$. Note that for $\psi \in \Delta(A)$ and a JB-ideal $I$ we have $\psi|_I = 0$ if and only if $c(\psi)\circ I = \{0\}$, whence $c^{-1}(\hull(I)) = I^{\perp} \cap \Delta(A)$. On the other hand, the Jacobson closed subsets $X$ of $\hat{A}$ have the shape $X = \hull(I)$. It follows that the facially closed subsets of $\Delta(A)$ are precisely the sets having the shape $c^{-1}(X)$ for some Jacobson closed subset $X$ of $\hat{A}$.
\end{proof}


\begin{theorem}\label{Bij}
Let $A$ be a JB-algebra. Then the lattice of JB-ideals of $A$ is anti-isomorphic to the lattice formed by each of the following collections of sets:
\begin{enumerate}[label={\upshape(\roman*)}]
    \item the weak*-closed split faces of $A^*_+$;
    \item the facially closed subsets of $\Delta(A)$;
    \item the $\Gc(A)$-stable relatively weak*-closed subsets of $\partial_e S(A)$;
    \item the closed subsets of $\hat{A}$;
    \item the closed subsets of $\check{A}$.
\end{enumerate}
If $A$ is unital, then we may add:
\begin{enumerate}[label={\upshape(\roman*')}]
    \item the weak*-closed split faces of $S(A)$;
\end{enumerate}
\end{theorem}

\begin{proof}
According to \Cref{Ann}, the lattice of JB-ideals is anti-isomorphic to the lattice in (i). It follows from \Cref{T0Q}, \Cref{DeltaAhat} and \Cref{FQI} that the lattices in (ii), (iii), (iv) and (v) are pairwise isomorphic.\\
\ind We will now prove that the lattices in (i) and (ii) are isomorphic.
By definition of the facial topology, the map which sends a weak*-closed split face $G$ of $A^*_+$ to $G \cap \Delta(A)$ is a surjection onto the facially closed subsets of $\Delta(A)$. Injectivity follows from our claim that $G$ is the weak*-closed convex hull of $(G \cap \Delta(A)) \cup \{0\}$. Indeed, since $G \cap Q(A)$ is weak*-compact, by the Krein--Milman theorem it is the weak*-closed convex hull of its extreme points. Because the norm on $A^*_+$ is additive, the non-zero extreme points span extremal rays of $G$, and since $G$ is a split face of $A^*_+$, these rays are also extremal in $A^*_+$. This proves our claim.\\
\ind Finally, assume that $A$ is unital. It follows from the Krein--Smulian theorem that for each weak*-closed split face $F$ of $S(A)$, the cone $\R_+ F$ is a weak*-closed split face of $A^*_+$. Conversely, if $G$ is a weak*-closed split face of $A^*_+$ then $G \cap S(A)$ is seen to be a weak*-closed split face of $S(A)$. Thus the lattices in (i) and (i') are isomorphic.
\end{proof}


\section{A generalization of Kadison's anti-lattice theorem}\label{KALSect}
In this section, we will prove the equivalences in \Cref{INTROJBAL}.

\subsection{A pure-state representation of the vector lattice cover}\label{RieszcSect}
In this section, we will give a representation for the vector lattice completion of an approximate order unit space. In fact, our methods apply to each directed ordered vector space whose positive cone is determined by extremal positive functionals.\\

Let $A$ be a directed ordered vector space. The \emph{dual cone} $A^{\vee}_+$ of $A$ is the set of all positive linear functionals on $A$, that is,
$$A^{\vee}_+ = \{f\colon A \to \R \mid f \text{ is linear and }f(A_+)\subset \R_+\}.$$
Note that $A^{\vee}_+ \cap -A^{\vee}_+ = \{0\}$ since $A = A_+ - A_+$ by assumption. Given a subset $\Xi \subset A^{\vee}_+$, we consider the positive linear map
\begin{equation*}
\rho_{\Xi}\colon A \to \R^{\Xi}, \quad \rho_{\Xi}(x) = (\chi(x))_{\chi \in \Xi}.
\end{equation*}
We say that $\Xi$ \emph{determines positivity} if $\rho_{\Xi}$ is bipositive, that is, if for each $x\in A$ the following implication holds:
$$\chi(x) \ge 0 \text{ for all }\chi \in \Xi \implies x \ge 0.$$
Note that if (a subset of) $A^{\vee}_+$ determines positivity, then $A$ is necessarily Archimedean.\\
\ind We call $f\in A_+^{\vee} \setminus \{0\}$ an \emph{extremal positive functional} on $A$ if $\R_+ f := \{\lambda f: \lambda \in \R_+\}$ is a face of $A^{\vee}_+$, that is, for each linear map $g\colon A\to \R$ with $0\le g \le f$ one has $g=\lambda f$ for some $\lambda \in [0,1]$. The following characterization of extremal positive functionals will be useful.


\begin{lemma}\label{Hayes} Let $A$ be a directed ordered vector space and let $\phi \in A^{\vee}_+$. Then the following are equivalent:
\begin{enumerate}[label={\upshape(\roman*)}]
    \item $\phi$ is zero or $\phi$ is an extremal positive functional on $A$;
    \item for all $x,y \in A$ one has
\begin{align*}
\inf \{\phi(z): z\in A, z \ge x \text{ and }z\ge y\} = \max\{\phi(x), \phi(y)\};
\end{align*}
    \item for each finite non-empty subset $F \subset A$ one has
\begin{align*}
    \inf \{\phi(z): z \ge F\} = \max \{\phi(w): w \in F\}.
\end{align*}
\end{enumerate}
\end{lemma}
\begin{proof}
The equivalence of (i) and (ii) has been shown by Hayes (cf.\ \cite[Thm.\ 1.8.1]{Jameson}). The equivalence of (ii) and (iii) is shown in \cite[Lemma 2.3.17]{preRsz}.
\end{proof}

We will now give a functional representation of the vector lattice completion of an approximate order unit space.

\begin{theorem}\label{RieszCover}
Let $A$ be a directed ordered vector space and let $\Xi \subset A^{\vee}_+$ be a set of extremal positive functionals on $A$ which determines positivity. Let $L$ be the vector sublattice of $\R^{\Xi}$ generated by $\rho_{\Xi}(A)$. Then $(L, \rho_{\Xi})$ is a vector lattice completion of $A$.
\end{theorem}
\begin{proof}
As we remarked above, $A$ is a directed Archimedean ordered vector space, hence $A$ is a vector prelattice.
Let $(A^{\rho}, \iota)$ be a vector lattice completion of $A$. We shall construct a bipositive map $\kappa\colon A^{\rho} \to \R^{\Xi}$ such that $\kappa \circ \iota = \rho_{\Xi}$. Let $\chi \in \Xi$, so that condition (iii) in \Cref{Hayes} holds.
It follows from \cite[Prop.\ 2.3.18]{preRsz} that $\chi$ is a prelattice homomorphism. Therefore, by \cite[Thm.\ 2.3.12]{preRsz} there exists a unique lattice homomorphism $\hat{\chi}\colon A^{\rho} \to \R$ such that $\hat{\chi}\circ \iota = \chi$. We define the map
\begin{equation*}
\kappa \colon A^{\rho} \to \R^{\Xi}, \quad \kappa(y) = (\hat{\chi}(y))_{\chi \in \Xi}.
\end{equation*}
Then $\kappa$ is a lattice homomorphism with $\kappa \circ \iota = \rho_{\Xi}$. Because $\iota(A)$ generates $A^{\rho}$ as a vector lattice and $\kappa$ is a lattice homomorphism, the vector lattice $L$ generated by $\rho_{\Xi}(A) = \kappa(\iota(A))$ in $\R^{\Xi}$ is equal to $\kappa(A^{\rho})$. Since $\rho_{\Xi}$ is bipositive, and $\iota(A)$ is order dense in $A^{\rho}$, it follows that $\kappa$ is bipositive. Therefore $\kappa\colon A^{\rho} \to \kappa(A^{\rho})$ is a vector lattice isomorphism. It follows that $(\kappa(A^{\rho}), \kappa \circ \iota) = (L, \rho_{\Xi})$ is also a vector lattice completion of $A$.
\end{proof}

\begin{remark}
More generally, let $A$ be a vector prelattice and $(\chi_j\colon A \to Y_j)_{j\in J}$ a positivity-determining collection of prelattice homomorphisms of $A$ into vector lattices $Y_j$. Define the map $\theta\colon A \to \prod_{j\in J} Y_j$ by $\theta(a) = (\chi_j(a))_j$ and let $L$ be the vector sublattice of $\prod_{j\in J} Y_j$ generated by $\theta(A)$. Then $(L, \theta)$ is the vector lattice completion of $A$.
\end{remark}

\begin{corollary}\label{disjChar}
Let $A$ and $\Xi$ be as in \Cref{RieszCover}. Then elements $x_1, \ldots, x_n \in A$ are jointly disjoint in $A$ if and only if for each $\chi \in \Xi$ there exists $i \in \{1,2, \ldots, n\}$ such that $\chi(x_i)=0$.
\end{corollary}
\begin{proof}
\Cref{RieszCover} yields a vector lattice completion $(L, \rho_{\Xi})$, where $L$ is a vector sublattice of $\R^{\Xi}$ and $\rho_{\Xi}(x) = (\chi(x))_{\chi \in \Xi}$ for each $x\in A$. Therefore, $x_1, \ldots, x_n \in A$ are jointly disjoint in $A$ if and only if $\bigwedge_{i=1}^n |\rho_{\Xi}(x_i)| = 0$, that is $\bigwedge_{i=1}^n |\chi(x_i)| = 0$ for each $\chi \in \Xi$. Since $\R$ is joint-disjointness-free, the corollary follows.
\end{proof}


\begin{corollary}\label{JBVLC}
Let $A$ be an approximate order unit space (e.g.\ a JB-algebra) and set $\Xi := \partial_e S(A)$. Let $\rho_{\Xi}\colon A \to \R^{\Xi}$ and $L$ be defined as in \Cref{RieszCover}. Then $(L, \rho_{\Xi})$ is the vector lattice completion of $A$. Moreover, elements $x_1, \ldots, x_n \in A$ are jointly disjoint in $A$ if and only if for each $\psi \in \partial_e S(A)$ there exists $i \in \{1,2, \ldots, n\}$ such that $\psi(x_i)=0$.
\end{corollary}
\begin{proof}
Since the dual norm is additive on $A^*_+$, it is not difficult to see that each pure state in $ \partial_e S(A)$ spans an extremal ray of $A^*_+$. Because $A$ is boundedly positively generated, a positive functional in $A^{\vee}_+$ is continuous if it is dominated by a continuous positive functional in $A^*_+$. Therefore, $A^*_+$ is a hereditary cone in $A^{\vee}_+$. Consequently, each $\psi \in \partial_e S(A)$ also spans an extremal ray of $A^{\vee}_+$, hence $\psi$ is an extremal positive functional on $A$.
It follows from \Cref{KadQThm} that $\partial_e Q(A)$ determines positivity; since $\partial_e Q(A) = \partial_e S(A) \cup \{0_{A^{*}}\}$ we deduce that $\Xi = \partial_e S(A)$ determines positivity. The corollary now follows from \Cref{RieszCover} and \Cref{disjChar}.
\end{proof}

If $M$ is an atomic JBW-algebra, then a functional representation of the vector lattice completion of $M$ is possible involving only normal pure states. Note that for a real, complex or quaternionic Hilbert space $H$ the \emph{normal} pure states on $\Lc(H)_{sa}$ are simply given by the vector states of unit vectors in $H$, while general pure states are less easy to describe.

\begin{theorem}\label{AJBWVLC}
Let $M$ be an atomic JBW-algebra and let $\Xi := \partial_e K(M) = M_* \cap \partial_e S(M)$ be the set of pure normal states on $M$. Let $\rho_{\Xi}\colon M \to \R^{\Xi}$ and $L$ be defined as in \Cref{RieszCover}. Then $(L, \rho_{\Xi})$ is the vector lattice completion of $M$. Moreover, elements $x_1, \ldots, x_n \in M$ are jointly disjoint in $M$ if and only if for each normal pure state $\psi \in \partial_e K(M)$ there exists $i \in \{1,2, \ldots, n\}$ such that $\psi(x_i)=0$.
\end{theorem}
\begin{proof}
Since $M$ is atomic, $K(M)$ is the norm-closed convex hull of $\partial_e K(M)$ by \cite[Thm.\ 5.61]{AS03}. Therefore, the fact that $K(M)$ determines positivity on $M$ yields that $\Xi$ also determines positivity. The proof is finished by applying \Cref{RieszCover} and \Cref{disjChar} to the set $\Xi := \partial_e K(M)$.
\end{proof}

\subsection{Disjointness in JB-algebras}\label{DisjSect}

In this section we will prove our main theorem \Cref{INTROJBAL} as \Cref{JBAL}. It has been shown in \cite[Prop.\ 4.1--4.4]{KaRovG} that atomic JBW-factors are disjointness-free. Our following theorem implies that atomic JBW-factors are even joint-disjointness-free.




\begin{theorem}\label{atomicDisj}
Let $M$ be an atomic JBW-factor. Let $F \subset M \setminus \{0\}$ be an at most countable subset. Then there exists a normal pure state $\phi$ with $\phi(x) \neq 0$ for all $x \in F$. Moreover, $M$ is joint-disjointness-free.
\end{theorem}
\begin{proof}
In view of \Cref{AJBWVLC}, the second statement follows from the first applied to finite $F$. To prove the first statement, we will consider two cases: (1) $M$ is isomorphic to $\Lc(H)_{sa}$, where $\K \in \{\R, \C, \H\}$ and $H$ is a Hilbert space over $\K$ and (2) $M$ is reflexive. Because spin factors and finite-dimensional JB-algebras are reflexive, these two cases are exhaustive by \Cref{aJBW}.\\
(1) We will view $H$ as a real Hilbert space with induced norm $\lVert \cdot \rVert$. Let $S_H := \{\xi \in H: \lVert \xi \rVert = 1\}$ be the unit sphere. Then $S_H$ is a complete metric space, hence a Baire space.\\
\ind Let $x\in \Lc(H)_{sa}$ be non-zero. We claim that the open set
$V_x := \{\xi \in S_H: \langle \xi, x \xi \rangle \neq 0 \}$ is dense in $S_H$. Indeed, let $\xi \in S_H$ be arbitrary. If $\xi \in V_x$ we are done, so assume $\langle \xi, x\xi \rangle = 0$. Owing to $x\neq 0$, we can choose $\eta \in S_H$ such that $\langle \eta, x\eta\rangle \neq 0$. Since $\xi$ and $\eta$ are linearly independent, for each $t\in [0,1]$ we obtain a unit vector
$$\xi_t := \frac{(1-t)\xi + t\eta}{\lVert (1-t)\xi + t\eta\rVert} \in S_H.$$
If $t>0$ is sufficiently small, then $\langle \xi_t, x\xi_t \rangle \neq 0$, i.e.\ $\xi_t \in V_x$. Since $\lim_{t\to 0} \xi_t = \xi_0 = \xi$, this shows that $\xi \in \overline{V_x}$, as desired.\\
\ind By the Baire category theorem, the intersection $\bigcap_{x\in F}V_x$ is dense in $S_H$, hence non-empty. Choose $\xi \in \bigcap_{x\in F}V_x$. Because $\langle \xi, x\xi \rangle \neq 0$ for all $x\in F$, the vector state attached to $\xi$ is the required normal pure state on $M$.\\
(2) If $M$ is reflexive, then all states on $M$ are normal, i.e.\ $S(M)=K(M)$. By \cite[Cor.\ I.5.14]{Alfsen71}, the set $\partial_e S(M) \subset M^*$ of pure states on $M$ is a Baire space in the relative weak*-topology.\\
\ind Let $x\in M$ be non-zero. We claim that the open set
$$V_x := \{\tau \in \partial_e S(M): \tau(x) \neq 0\}$$ is dense in $\partial_e S(M)$. Let $\sigma \in \partial_e S(M) \setminus V_x$, so that $\sigma(x) = 0$. Since $x\neq 0$, there exists $\tau \in \partial_e S(M)$ such that $\tau(x) \neq 0$. Since the normal state space $S(M)=K(M)$ of the atomic JBW-factor $M$ has the Hilbert ball property as stated in \Cref{Fst}, we may identify $\face(\sigma, \tau)$ with the closed unit ball $B_N$ of a Hilbert space $N$ of dimension at least $2$, and $\partial_e K(M) \cap \face(\sigma, \tau)$ with the unit sphere $S_N$. Let $N' \subset N$ be a two-dimensional plane containing $\sigma$ and $\tau$. Then $S_{N'}\setminus V_x$ is the intersection of the circle $S_{N'}$ with a line through $\sigma$, hence consists of at most two points. Therefore its complement $S_{N'}\cap V_x$ is dense in $S_{N'}$. Therefore, $\sigma \in \overline{S_{N'}\cap V_x} \subset \overline{V_x}$, as desired.\\
\ind By the Baire category theorem, the countable intersection $\bigcap_{x\in F}V_x$ is weak*-dense in $\partial_e S(M)$, so in particular it is non-empty. It follows that there exists $\phi \in \partial_e S(M)$ with $\phi(x)\neq 0$ for all $x\in F$. Since $M$ is reflexive, $\phi$ is normal. This completes the proof of case (2) and the theorem.
\end{proof}

We obtain the following characterizations of joint disjointness. We remark that in case $|F|=2$ and $A=\Ac_{sa}$ for a C*-algebra $\Ac$, the equivalences (i) $\iff$ (vi) $\iff$ (vii) have been shown using algebraic methods in \cite[Thm.\ 2.4]{Jokela}. We also record that the equivalence (iii) $\iff$ (iv) in case $|F|=2$ is proven (for general atomic JBW-algebras) in \cite[Thm.\ 6.5]{KaRovG}.

\begin{theorem}\label{disjElem}
Let $A$ be a JB-algebra. Let $F = \{x_1, \ldots, x_n\} \subset A$ be a finite subset. Then the following are equivalent:
\begin{enumerate}[label={\upshape(\roman*)}]
    \item $x_1,\ldots,x_n$ are jointly disjoint in $A$;
    \item for each $\psi \in \partial_e S(A)$ there exists $x\in F$ with $\psi(x) = 0$;
    \item $x_1,\ldots,x_n$ are jointly disjoint in $A^{**}_{at}$;
    \item for each $c\in \hat{A}$ there exists $x\in F$ with $x \circ c = 0$;
    \item $\bigcup_{x\in F}\hull(x) = \hat{A}$;
    \item $\bigcap_{x\in F}J_x = \{0\}$, where $J_x$ is the JB-ideal of $A$ generated by $x$;
    \item $(((J_{x_1} \circ J_{x_2}) \circ J_{x_3}) \circ \cdots \circ J_{x_n}) = \{0\}$.
\end{enumerate}
\end{theorem}
\begin{proof}
In view of $S(A) \cong K(A^{**})$, the correspondence between pure states on
$A$ and atoms of $A^{**}_{at} = \bigoplus_{c\in \hat{A}} A^{**}_c$ yields that
\begin{equation}\label{IMP}
    \partial_e S(A) \cong \partial_e K(A^{**}_{at}) \cong \bigsqcup_{c\in \hat{A}} \partial_e K(A^{**}_c).
\end{equation}
Now, (i) $\iff$ (ii) has been shown in
\Cref{JBVLC}. Since $A^{**}_{at}$ is an atomic JBW-algebra, by \Cref{AJBWVLC}, $y_1, \ldots, y_n \in A^{**}_{at}$ are jointly disjoint in $A^{**}_{at}$ if and only if for each normal pure state $\psi \in \partial_e K(A^{**}_{at})$ there exists $i \in \{1,\ldots,n\}$ with $\psi(y_i)=0$. The first isomorphism in \eqref{IMP} yields (ii) $\iff$ (iii), and the second that $y_1,\ldots, y_n \in A^{**}_{at}$ are jointly disjoint in $A^{**}_{at}$ if and only if $y_1 \circ c, y_2 \circ c, \ldots, y_n \circ c$ are jointly disjoint in $A^{**}_c$ for each $c\in \hat{A}$. Since each $A^{**}_c$ is joint-disjointness-free by \Cref{atomicDisj}, we obtain (iii) $\iff$ (iv). Now (iv) $\iff$ (v) holds by the definition $\hull(x) := \{c \in \hat{A}: c \circ x = 0\}$. Further, (v) $\iff$ (vi) follows from the order-anti-isomorphism between the lattice of JB-ideals of $A$ and the lattice of closed subsets of $\hat{A}$ established in \Cref{kerhull}. Finally, (vi) $\iff$ (vii) follows from the agreement of the product and the intersection of two JB-ideals, shown in \Cref{prodint}, applied inductively.
\end{proof}

We now arrive at the proof of the main theorem of this article, which was stated as \Cref{INTROJBAL} in the introduction. Topping showed in \cite[Prop.\ 22]{Topping65} that a JW-algebra is an anti-lattice if and only if it is a factor. For a general JB-algebra, the anti-lattice property can be characterized in numerous ways and implies the (generally stronger) property of being joint-disjointness-free.

\begin{theorem}\label{JBAL}Let $A$ be a non-zero JB-algebra. Then the following are equivalent:
\begin{enumerate}
    \item $A$ is prime;
    \item $A$ is an anti-lattice;
    \item a non-empty finite subset of $A$ has an infimum only if it has a least element;
    \item $A$ is disjointness-free;
    \item $A$ is joint-disjointness-free;
    \item for each countable set $F \subset A \setminus \{0\}$ there exists a pure state $\psi$ on $A$ with $\psi(x)\neq 0$ for all $x \in F$;
    \item the irreducible spectrum $\hat{A}$ of $A$ is irreducible;
    \item the primitive spectrum $\check{A}$ of $A$ is irreducible.
\end{enumerate}
If $A$ is a JBW-algebra, these statements are further equivalent to:
\begin{enumerate}[start=9]
    \item $A$ is a factor.
\end{enumerate}
\end{theorem}

\begin{proof}[Proof~of~\Cref{JBAL}]
(i) $\iff$ (vii) $\iff$ (viii) have been shown in \Cref{PrimIrr}. If (vi) holds for all finite sets $F$, then (v) holds by \Cref{JBVLC}. Furthermore, (v) $\implies$ (iv) $\implies$ (ii) as well as (v) $\implies$ (iii) $\implies$ (ii) are plain.\\
(vii) $\implies$ (vi): Suppose $\hat{A}$ is irreducible and let $F \subset A \setminus \{0\}$ be countable. For each $x\in F$, we put $$V_x := \hat{A} \setminus \hull(x) = \{z \in \hat{A}: z \circ x \neq 0\} .$$
Then $V_x \neq \emptyset$ since $x\neq 0$, hence $V_x$ is open dense in $\hat{A}$ by irreducibility. By \Cref{hatBaire}, $\hat{A}$ is a Baire space. The Baire category theorem yields that the countable intersection $\bigcap_{x\in F}V_x$ is non-empty. Let $z\in \bigcap_{x\in F}V_x$ and put $M :=A^{**}_z$. By \Cref{atomicDisj} applied to the countable set $\{z\circ x: x \in F\} \subset M \setminus \{0\}$, there exists a normal pure state $\psi' \in \partial_e K(M)$ with $\psi'(z\circ x)\neq 0$ for all $x\in F$. Identifying $K(M)$ with a face of $K(A^{**})=S(A)$, we see that $\psi := \psi'\circ U_z|_A \in \partial_e S(A)$ is a pure state on $A$ such that $\psi(x)\neq 0$ for all $x\in F$.\\
(ii) $\implies$ (i): We prove the contrapositive. Assume that $A$ is not prime. Then there exist non-zero JB-ideals $I_1$ and $I_2$ of $A$ such that $I_1 \cap I_2 = 0$. Choose positive non-zero $x_k \in I_k$, and let $J_{x_k}$ be the JB-ideal generated by $x_k$. Then $J_{x_1} \cap J_{x_2} \subset I_1 \cap I_2 = \{0\}$, so \Cref{disjElem}(vi)$\implies$(i) shows that $x_1, x_2 \in A_+ \setminus \{0\}$ are disjoint, hence have infimum zero. Therefore, $A$ is not an anti-lattice.\\
\ind Finally, if $A$ is a JBW-algebra, then the equivalence of (i) and (ix) has been shown in \Cref{Lem}.
\end{proof}

\subsection{Bands in a JB-algebra}\label{BandSect}
Recall that a subset of a vector prelattice $A$ is called a \emph{band} if it is the disjoint complement of some subset of $A$. In each Archimedean vector lattice, the set of bands, ordered by inclusion, is a complete Boolean algebra \cite[Thm.\ 22.7]{Zaanen1}. It has been shown by Gl\"uck \cite[Cor.\ 3.9]{GluckBands} that the set of \emph{projection bands} $B$, i.e.\ bands $B$ such that $A = B \oplus B^d$, in a vector prelattice $A$ forms a Boolean algebra. In this section we prove that the bands in a JB-algebra form a complete Boolean algebra isomorphic to the Boolean algebra of regular open subsets of the irreducible spectrum of $A$. At the end, we give an algebraic description of the disjoint complement of a subset of a JB-algebra, generalizing \cite[Cor.\ 2.7]{Jokela}.

\begin{proposition}\label{DdDes}
Let $A$ be a JB-algebra. Let $D\subset A$ be a subset. Then the disjoint complement $D^d$ of $D$ is given by
\begin{equation*}
D^d = \ker(\hat{A} \setminus \hull(D)).
\end{equation*}
\end{proposition}
\begin{proof}
Let $a\in A$. By \Cref{disjElem}, we have $a \in D^d$ if and only if for each $c\in \hat{A}$ either $c \circ a = 0$ or $c \circ D \subset \{0\}$. Hence, $a\in D^d$ if and only if for all $c \in \hat{A} \setminus \hull(D)$ one has $c \circ a = 0$, that is, $a \in \ker(\hat{A} \setminus \hull(D))$.
\end{proof}


Recall from \Cref{kerhull} that the lattices of JB-ideals of $A$ and of closed subsets of $\hat{A}$ are anti-isomorphic via the hull and kernel maps. A subset of a topological space is called \emph{regular closed} if it is the closure of its interior.

\begin{theorem}\label{BandThm}
Let $A$ be a JB-algebra. The hull-kernel correspondence restricts to an anti-isomorphism between the poset of bands in $A$ and the poset of regular closed subsets of $\hat{A}$.
\end{theorem}
\begin{proof}
Let $B = D^d$ be a band. It follows from \Cref{DdDes} that $B$ is a JB-ideal such that $\hull(B) = \overline{\hat{A} \setminus \hull(D)}$ is the closure of an open set, hence regular closed.\\
\ind Conversely, if $X \subset \hat{A}$ is the closure of some open set $\hat{A} \setminus \hull(D)$ with $D \subset A$, then \Cref{DdDes} implies that $\ker(X) = D^d$ is a band.
\end{proof}

\begin{corollary}\label{BandBool}
The set of bands in a JB-algebra, ordered by inclusion, is a complete Boolean algebra.
\end{corollary}
\begin{proof}
The regular closed sets of any topological space form a complete Boolean algebra under inclusion.
\end{proof}

It has been shown in \cite[Cor.\ 2.7]{Jokela} that for a C*-algebra $\Ac$ and a subset $D\subset \Ac_{sa}$, the disjoint complement $D^d$ is the annihilator in $\Ac_{sa}$ of the closed two-sided ideal $\Ic$ generated by $D$. If $I$ is the JB-ideal of $\Ac_{sa}$ generated by $D$, then $\Ic = I \oplus \mathrm{i}I$ by \cite[Section 3]{HOJCStr}, so $D^d$ is also the annihilator of $I$ in $\Ac_{sa}$. In the following proposition, we extend this description of the disjoint complement to JB-algebras and also provide a dual description. We first prove the following lemma, for which we could not find a convenient reference.

\begin{lemma}\label{annId}
Let $A$ be a JB-algebra and let $I$ be a Jordan ideal of $A$. Then
$\{x\in A: x \circ I = \{0\}\}$ is a JB-ideal of $A$.
\end{lemma}
\begin{proof}
We may replace $I$ by its norm closure, so assume that $I$ is a JB-ideal. There exists a central projection $z \in A^{**}$ such that $zA^{**}$ is the $\sigma$-weak closure of $I$ in $A^{**}$. Then for $x\in A$ we have by $\sigma$-weak continuity of the multiplication operator $T_x$ the equivalences
\begin{equation*}
    \{0\} = x \circ I \iff \{0\} = x \circ (zA^{**}) = (z\circ x) \circ A^{**} \iff z \circ x = 0 \iff x \in (1-z)A^{**} \cap A,
\end{equation*}
hence $\{x\in A: x \circ I = \{0\}\} = (1-z)A^{**} \cap A$ is a JB-ideal of $A$.
\end{proof}

\begin{proposition}\label{Jokela}
Let $A$ be a JB-algebra. Let $D \subset A$ and let $I$ be the JB-ideal generated by $D$. Then we have
\begin{equation}\label{Iddesc}
D^d = I^d = \{x\in A: x \circ I = \{0\}\}.
\end{equation}
Further, the JB-ideal $D^d$ is the largest Jordan ideal $K$ of $A$ such that $K \circ D \subset \{0\}$.
\end{proposition}
\begin{proof}
Let $F\subset A$ be any subset and let $K$ be the JB-ideal of $A$ generated by $F$. By \Cref{annId} we have
\begin{equation*}
    I \circ F \subset \{0\} \iff I \circ K = \{0\} \iff D \circ K \subset \{0\}.
\end{equation*}
Also, since $F^d$ and $I^d$ are JB-ideals, we have
\begin{equation*}
    D \subset F^d \iff I \subset F^d \iff F \subset I^d \iff K \subset I^d.
\end{equation*}
By \Cref{disjElem}(i)$\iff$(vii) for $x\in I$, $y\in K$ we have that $x$ and $y$ are disjoint if and only if $J_x \circ J_y = \{0\}$, whence
\begin{equation*}
    K \subset I^d \iff I \circ K = \{0\}.
\end{equation*}
Therefore, $F \subset D^d \iff F \subset I^d \iff I \circ F \subset \{0\}$; since $F$ was an arbitrary subset of $A$ this proves \eqref{Iddesc}.\\
\ind Hence, we have $I \circ D^d = \{0\}$. Now let $K$ be a Jordan ideal with $D \circ K = \{0\}$; we show that $K \subset D^d$. By continuity of the product, we may assume that $K$ is norm closed, hence a JB-ideal. By the above equivalences, $D \circ K \subset \{0\}$ yields $I\circ K = \{0\}$, which in turn gives $K \subset I^d = D^d$, as desired.
\end{proof}

\subsection{JB-algebras are localizable}\label{PrelatHom}
Let $A$ be a JB-algebra and let $I \subset A$ be a directed order ideal. We show in \Cref{prelat} that the inclusion map $I \to A$ is a prelattice homomorphism and deduce in \Cref{IdisjA} that for $x_1,\ldots, x_n\in I$, joint disjointness in $I$ is equivalent to joint disjointness in $A$. \Cref{prelat} also yields that JB-algebras are localizable vector prelattices in the sense introduced by Stennder \cite{JankoLoc}. We thus obtain in \Cref{localizableThm} a description of the vector lattice completion of a (non-unital) JB-algebra as the direct limit of the directed system of vector lattice completions of its principal order ideals.

\ind The restriction of a pure state on a C*-algebra to a hereditary C*-subalgebra is known to be a multiple of a pure state. The same result holds for JB-algebras, as follows from the fact that quadratic representation maps preserve extremal rays.

\begin{lemma}\label{herLem}
Let $J$ be a (non-zero) hereditary JB-subalgebra of a JB-algebra $A$. Let $\psi$ be a pure state on $A$. Then there exists $\alpha \in [0,1]$ and a pure state $\phi$ on $J$ such that $\psi|_J = \alpha\phi$.
\end{lemma}
\begin{proof}
By \cite[Thm.\ 2.3 and Thm.\ 3.3]{Edw77} there exists a unique projection $p$ in $A^{**}$ such that $J = A \cap U_p(A^{**})$ and $J$ is $\sigma$-weakly dense in $U_p(A^{**})$, which we identify with $J^{**}$. Let $u$ be the atom of $A^{**}$ such that $\psi = \hat{u}$, that is, $\psi(x)u=U_u(x)$ for each $x\in A$. By the proof of \cite[Lemma 3.41]{AS03}, $U_p(u)$ is a multiple of some atom in $A^{**}$, say $U_p(u)=\alpha v$ with $\alpha \in \R$ and $v \in A^{**}$ an atom. Since $0\le U_p(u) \le p$ we have $\alpha \in [0, 1]$. In case $U_p(u)=0$, then $U_uU_p=0$ by \cite[Prop.\ 2.18]{AS03}, which yields $\psi|_J=0=0\phi$, where $\phi \in \partial_e S(J)$ is arbitrary. Henceforth assume $\alpha \neq 0$. Then $v = \alpha^{-1}U_p(u) \in U_p(A^{**}) = J^{**}$. Let $\phi \in \partial_e S(J)$ be the pure state on $J$ corresponding to $v$. For each $x\in J \subset U_p(A^{**})$ we have, using the fundamental formula \eqref{ff},
$$\psi(x)U_p(u) = U_p(\psi(x)u)=U_pU_u(x)=U_pU_uU_p(x) = U_{U_p(u)}(x).$$
Since $U_p(u)=\alpha v$ holds, $\alpha\psi(x)v = \alpha^2 U_v(x) = \alpha^2 \phi(x)v$.
We conclude that $\psi|_J = \alpha \phi$ as desired.
\end{proof}

\begin{lemma}\label{stillPure}
Let $I$ be a directed order ideal of a JB-algebra $A$. Let $\psi \in \partial_e S(A)$ be a pure state on $A$. Then $\psi|_{I}$ is either zero or an extremal positive functional on $I$.
\end{lemma}
\begin{proof}
We may assume that $I \neq 0$. Let $J = \overline{I}$ be the norm closure of $I$ in $A$. We claim that $J$ is a hereditary JB-subalgebra of $A$. Indeed, $H := I_+$ is a convex non-empty hereditary cone in $A_+$. It is proven in \cite[Thm.\ 3.5]{Edw79} that the norm closure $\overline{H}$ is also a convex non-empty hereditary cone in $A_+$. By the proof of \cite[Thm.\ 2.3]{Edw79}, $J':=\{x\in A: x^2 \in \overline{H}\}$ is a hereditary JB-subalgebra of $A$ with $\overline{H} = J'\cap A_+$. Therefore, $J' = \overline{H} - \overline{H} = \overline{I} = J$ is a hereditary JB-subalgebra of $A$. By \Cref{herLem} we have $\psi|_J = \alpha \phi$ for some $\alpha \in [0,1]$ and pure state $\phi$ on $J$. If $\alpha = 0$, then $\psi|_I = 0$ and we are done. Assume from now on that $\alpha \neq 0$.\\
\ind In this case, we will prove that $\phi|_I$ is an extremal positive functional on $I$. Since $I$ is norm dense in $J$, we have $\phi|_I \neq 0$. Suppose that $\phi|_I = \chi_0 + \chi_1$ with $\chi_0, \chi_1 \in I^{\vee}_+$. For $0 \le x \in I$ we have $0\le \chi_i(x)\le \phi(x) \le \lVert \phi \rVert \lVert x\rVert$. Setting $B_{I,+} := \{x \in I_+: \lVert x\rVert \le 1\}$, we find that $\chi_i(B_{I,+}) \subset [0, \lVert \phi \rVert]$. By \Cref{IisAOUS} and \Cref{NgLem}(iii), $I$ is an approximate order unit space and hence is boundedly positively generated. So there exists $\epsilon > 0$ with $\epsilon B_I \subset B_{I,+} - B_{I,+}$, whence $|\chi_i(x)| \le \epsilon^{-1}\lVert \phi \rVert \lVert x\rVert$ for all $x\in I$.
This proves that $\chi_i$ is continuous and hence $\chi_i$ extends uniquely to a continuous linear functional $\chi_i'$ on $J$. Since $H = I_+$ is norm dense in $\overline{H} = J_+$, we find that $\chi_i'$ is positive. It follows from $\overline{I}=J$ and continuity of the functionals that $\chi'_0 + \chi'_1 = \phi$. Because $\phi$ is an extremal vector of $J^*_+$, we find that $\chi'_0$ and $\chi'_1$ are multiples of $\phi$, hence $\chi_0=\chi'_0|_I$ and $\chi_1 = \chi'_1|_I$ are multiples of $\phi|_I$. This shows that $\phi|_I$ is an extremal positive functional on $I$, as desired. We conclude that $\psi|_{I} = (\psi|_J)|_{I} = \alpha \phi|_{I}$ is an extremal positive functional on $I$.
\end{proof}

\begin{theorem}\label{prelat}
Let $A$ be a JB-algebra. Let $I_0$ and $I_1$ be directed order ideals of $A$ with $I_0 \subset I_1$. Then the inclusion map $j\colon I_0 \to I_1$ is a prelattice homomorphism.
\end{theorem}
\begin{proof}
Let $\Xi_{k} := \{\phi|_{I_k}: \phi \in \partial_e S(A)\} \setminus \{0\}$ for $k\in \{0,1\}$. By \Cref{stillPure}, $\Xi_k$ consists of extremal positive functionals on $ I_k$. Recall the map $\rho_{\Xi_k}\colon I_k \to \R^{\Xi_k}$, $\rho_{\Xi_k}(x) = (\chi(x))_{\chi \in \Xi_k}$.
Since $\partial_e S(A)$ determines positivity on $A$, we have that $\Xi_k$ determines positivity on $I_k$. Hence, by \Cref{RieszCover}
the vector lattice $I_k^{\rho}$ generated by $\rho_{\Xi_k}(I_k)$ in $\R^{\Xi_k}$ is the vector lattice completion of $I_k$.
The restriction map $r\colon \Xi_1 \to \Xi_0 \cup \{0\}$ induces a lattice homomorphism $r^\#\colon \R^{\Xi_0} \to \R^{\Xi_1}$ such that for $x\in I_0$ one has
$$r^\#(\rho_{\Xi_0}(x))=\rho_{\Xi_1}(j(x)).$$ Moreover, $r^{\#}$ restricts to a lattice homomorphism $j^\rho\colon I_0^\rho \to I_1^\rho$. Thus $j^\rho$ is the desired van Haandel extension of $j$ showing that $j$ is a prelattice homomorphism.
\end{proof}

\begin{corollary}\label{IdisjA}
Let $A$ be a JB-algebra. Let $I$ be a directed order ideal of $A$, and let $x_1,\ldots,x_n\in I$. Then $x_1,\ldots, x_n$ are jointly disjoint in $I$ if and only if they are jointly disjoint in $A$.
\end{corollary}
\begin{proof}
The inclusion map $j\colon I \to A$ is a bipositive prelattice homomorphism by \Cref{prelat}. As a result, the van Haandel extension $j^\rho\colon I^\rho \to A^\rho$ is bipositive by \cite[Cor.\ 3.10]{JankoLoc} and hence an injective lattice homomorphism. Hence for $y_1,\ldots, y_n \in I^{\rho}$ we have $\bigwedge_{i=1}^n |y_i| = 0$ in $I^{\rho}$ if and only if $\bigwedge_{i=1}^n |j^{\rho}(y_i)| = 0$ in $A^{\rho}$. The corollary follows from the definition of joint disjointness, by letting $y_i$ be the image of $x_i$ in $I^{\rho}$.
\end{proof}

Stennder introduced the following definition in \cite[Def.\ 4.1]{JankoLoc}. Let $E$ be a vector prelattice and let $P_E$ be the set of all $x\in E_+$ for which the inclusion map $I_x \to E$ is a prelattice homomorphism. Then $E$ is \emph{localizable} if the set $P_E$ is majorizing in $E$.
It is shown in \cite[Lemma 4.5(a)]{JankoLoc} that the vector lattice completion $E^{\rho}$ of the localizable vector prelattice $E$ is the filtered union of the vector lattice completions $(I_x)^{\rho}$ of the principal order ideals $I_x$ with $x\in P_E$. Alternatively, by \cite[Cor.\ 3.10]{JankoLoc} one may say that $E^{\rho}$ is isomorphic to the colimit of the directed system of bipositive lattice homomorphisms $(I_x)^\rho \to (I_y)^\rho$ for $x,y\in P_E$ with $I_x \subset I_y$, so that
\begin{equation}\label{Erho}
E^{\rho} = \bigcup_{x\in P_E} (I_x)^{\rho} \cong \varinjlim_{x \in P_E} (I_x)^\rho.
\end{equation}
We obtain the following corollary for JB-algebras.

\begin{corollary}\label{localizableThm}
Let $A$ be a JB-algebra. Then $A$ is localizable with $P_A = A_+$, and there exists a natural isomorphism in the category of vector lattices
$$A^{\rho} \cong \varinjlim_{a\in A_+} (I_a)^{\rho}.$$
\end{corollary}
\begin{proof}
We have shown in \Cref{prelat} that $P_A = A_+$ and hence $A$ is localizable. Let $x,y\in A_+$ be such that $I_x \subset I_y$. By \Cref{prelat} and \cite[Lemma 3.4]{JankoLoc} the inclusion maps induce bipositive lattice homomorphisms $I_x^{\rho} \to I_y^{\rho}$ and $I_x^{\rho} \to A^\rho$. We therefore obtain a bipositive lattice homomorphism $\varinjlim_{a\in A_+} (I_a)^\rho \to A^\rho$, which is surjective by \eqref{Erho} and hence is an isomorphism.
\end{proof}

\section{The order centre of a JB-algebra}\label{OCSect}
The main result of this section is \Cref{OZThm} characterizing the order centre of a not necessarily unital JB-algebra. Parts of this theorem were stated as \Cref{IntroOZTHM} in the introduction. In the following section, we relate the ideal centre and the multiplier centre.

\subsection{The ideal centre and the multiplier centre}\label{IMcSect}
Let $A$ be a JB-algebra with bidual $A^{**}$. Following \cite{IdealCentre}, the \emph{ideal centre} of $A$ is defined to be the set of central elements in $A^{**}$ which idealize $A$, i.e.\
$$\IZ(A) = \{z\in Z(A^{**}): z \circ A \subset A\}.$$

The ideal centre is the actual centre of the JB-algebra $\{x\in A^{**}: x \circ A \subset A\}$ considered in \cite[Thm.\ 2]{Edw80Mul}, but this will not concern us.



\ind We define a \emph{central multiplier} of $A$ to be a linear operator $S\colon A \to A$ such that $S(x\circ y)=S(x) \circ y$ for all $x,y \in A$. Note that this equation is left-right symmetric by commutativity of the product. We denote by $\MZ(A)$ the vector space of central multipliers of $A$, ordered by the cone $\MZ(A)_+ = \{f\in \MZ(A): f(A_+) \subset A_+\}$.

\begin{lemma}\label{MZbd} Let $T$ be a central multiplier on a JB-algebra $A$. Then $T$ is bounded.
\end{lemma}
\begin{proof}
We apply the closed graph theorem. Let $x_n \to x$ and $T(x_n) \to y$ in $A$; we show $T(x)=y$. For each auxiliary $z\in A$, one has $T(x_n) \circ z = x_n \circ T(z) \to x \circ T(z) = T(x) \circ z$ and $T(x_n) \circ z \to y \circ z$, whence $T(x)\circ z = y \circ z$. Taking $z= T(x)-y$ gives $z^2=0$, so $z=0$, hence $T(x) = y$. By the closed graph theorem, $T$ is bounded.
\end{proof}

It follows that $\MZ(A)$ is the commutant of $\{T_a: a \in A\}$ in $\Lc(A)$, hence it is a closed unital subalgebra of $\Lc(A)$.

\begin{lemma}\label{IZMZ} For each JB-algebra $A$, we have a unital isomorphism of unital associative JB-algebras
\begin{align*}
\IZ(A) &\to \MZ(A),\\
z &\mapsto T_z|_A.
\end{align*}
\end{lemma}
\begin{proof}
Let $z\in \IZ(A)$. Then $T_z(A) \subset A$ and $T_z$ commutes with $\{T_a\in \Lc(A^{**}): a \in A\}$. Therefore, $T_z|_A \in \MZ(A)$ and the map is well-defined. The map is injective since $y\circ A = 0$ implies $y =0$ for each $y\in A^{**}$. To show it is surjective, let $T \in \MZ(A)$. Let $(e_i)_i$ be a bounded approximate identity for $A$, which converges $\sigma$-strongly to $1_{A^{**}}$ in $A^{**}$. By \Cref{MZbd} the net $(T(e_i))_i$ in $A^{**}$ is bounded, hence after passing to a subnet we may assume it converges $\sigma$-weakly to some $z\in A^{**}$. Because multiplication on $A^{**}$ is separately $\sigma$-weakly continuous, we have $\sigma$-weak convergence $T(e_i) \circ x \to z \circ x$ for each $x\in A$. Because $T$ is a central multiplier and $(e_i)_i$ converges $\sigma$-weakly to $1_{A^{**}}$, we find $T(e_i)\circ x = e_i \circ T(x) \to T(x)$, also $\sigma$-weakly. We deduce that $T_z(x) = z\circ x = T(x)$ for each $x\in A$. It follows that $T_z(A) \subset A$, and because $T$ commutes with $\{T_a \in \Lc(A): a\in A\}$, so does $T_z|_A$. Since $A$ is $\sigma$-weakly dense in $A^{**}$, it follows that $T_a \circ T_z = T_z \circ T_a$ in $\Lc(A^{**})$ for all $a\in A^{**}$, hence $z\in \IZ(A)$ and surjectivity is proven. Finally, since $\IZ(A) \subset Z(A^{**})$ it is straightforward to check that the map is a unital isomorphism of associative JB-algebras.
\end{proof}

\subsection{The ideal, order and multiplier centre of a JB-algebra agree}\label{IOMcSect}
For unital JB-algebras it has been shown in \cite[Thm.\ 8.12]{KaRovG} that the order centre and the algebraic centre agree. The following theorem extends this result to general JB-algebras and gives several other descriptions of the order centre.


\begin{theorem}\label{OZThm}
Let $A$ be a JB-algebra. Then we have natural isometric isomorphisms of unital associative commutative algebras
\begin{equation*}
\OZ(A) \cong C_b(\Delta(A)) \cong C_b(\hat{A}) \cong C_b(\partial_e S(A))^{\Gc(A)} \cong \IZ(A) \cong \MZ(A).
\end{equation*}
\end{theorem}
\begin{proof}
The isomorphism $\IZ(A) \cong \MZ(A)$ has been established in \Cref{IZMZ}.
Since JB-algebras are GM-spaces, the first isomorphism $\OZ(A) \cong C_b(\Delta(A))$ follows from Wils's \Cref{WilsThm}. It follows from \Cref{T0Q} and \Cref{DeltaAhat} that $\check{A}$ is the largest $T_0$-quotient of $\Delta(A)$ and of $\hat{A}$, hence $C_b(\Delta(A)) \cong C_b(\hat{A}) \cong C_b(\check{A})$. \Cref{FQI} asserts that the central carrier map induces a homeomorphism $\partial_e S(A)/\Gc(A) \to \hat{A}$, hence $C_b(\partial_e S(A))^{\Gc(A)} \cong C_b(\partial_e S(A)/\Gc(A)) \cong C_b(\hat{A})$.\\
\ind We now prove that $\OZ(A) \subset \MZ(A)$. Let $T \in \OZ(A)$ and let $\lambda_T \in C_b(\hat{A})$ be the corresponding function such that $T^*(\psi) = \lambda_T(c(\psi))\psi$ for all $\psi \in \partial_e S(A)$, which exists by \Cref{WilsThm}. Let $c \in \hat{A}$ and $x\in A$; we claim that $$c \circ T(x) = \lambda_T(c)c\circ x.$$ Indeed, for each $\psi \in \partial_e S(A)$ with $c(\psi)=c$ we have $$\psi(c \circ T(x)) = \psi(T(x)) = \lambda_T(c(\psi))\psi(x) = \lambda_T(c)\psi(c \circ x).$$ Because $\{\psi \in \partial_e S(A): c(\psi)=c\}$ separates points on $A^{**}_c$, this establishes our claim.
For $x,y\in A$ it follows from centrality of $c$ that
$$c \circ T(x\circ y) = \lambda_T(c)c \circ (x\circ y)=\lambda_T(c)(c\circ x)\circ y=(c\circ T(x))\circ y=c\circ (T(x)\circ y).$$
Since $c\in \hat{A}$ is arbitrary and the atomic representation of $A$ is injective, we find $T(x\circ y)=T(x)\circ y$, hence $T\in \MZ(A)$. It follows that $T = T_z|_A$ for a unique $z\in \IZ(A)$.\\
\ind Conversely, let $z\in \IZ(A)$. We claim that the operator $T_z|_A\colon A \to A$ belongs to the order centre $\OZ(A)$. To see this, note that $T_w \ge 0$ for each $w\in Z(A^{**})_+$. Since $\lVert z\rVert 1_{A^{**}} \pm z \ge 0$, it follows that for each $x\in A^{**}_+$ one has $0 \le (\lVert z\rVert 1_{A^{**}} \pm z)\circ x = \lVert z\rVert x \pm z\circ x,$ hence
$$-\lVert z\rVert x \le T_z(x) \le \lVert z\rVert x.$$
Because $T_z(A)\subset A$, we conclude that $T_z|_A \in \OZ(A)$. Finally, the bijection $\IZ(A) \to \OZ(A)$, $z \mapsto T_z|_A$ is seen to be a unital homomorphism of JB-algebras and hence is isometric.
\end{proof}

\begin{remark}
The appearance of the group $\Gc(A)$ in the description of the order centre of $A$ is quite natural. Indeed, an element $z\in A$ is central if and only if $[T_x, T_y](z) = 0$ for all $x,y\in A$, equivalently, if and only if $D(z)=0$ for each inner Jordan derivation $D \in \intl A$. Since $\Gc(A)$ is topologically generated by $\{\exp D: D \in \intl A\}$, it follows that $Z(A) = A^{\Gc(A)}$.\\
\ind Now assume for simplicity that $A$ is unital. Kadison's \Cref{KadThm} describes the centre of $A$ as
$$Z(A) \cong \{f\colon S(A) \to \R\text{ affine weak*-continuous and $\Gc(A)$-invariant}\}.$$
In contrast, \Cref{OZThm} describes the order centre of $A$ as
$$\OZ(A) \cong \{f\colon \partial_e S(A) \to \R\text{ bounded weak*-continuous and $\Gc(A)$-invariant}\}.$$

\end{remark}

\section*{Acknowledgement}
The authors are grateful to Florian Boisen, Anke Kalauch, Janko Stennder and Onno van Gaans for helpful conversations about pre-Riesz spaces.

\section*{AI disclosure}
The work on this article started in the summer of 2025 and was for the major part carried out without
the aid of AI models. All proofs have been conceived by the authors, except for those of \Cref{awLem} and \Cref{IisAOUS}, which were provided by Claude Opus 5.5/5.6 High. Further, Claude was used to scan for and fix typos and errors in the article and to perform literature searches. 
The authors have written the article manually and did not use AI systems to draft or write parts of this article. The authors take full responsibility for the mathematical contents of this article.

\bibliography{references}

@article{Edw80Mul,
 author = {Edwards, C. M.},
 title = {Multipliers of {JB}-algebras},
 fjournal = {Mathematische Annalen},
 journal = {Math. Ann.},
 issn = {0025-5831},
 volume = {249},
 pages = {265--272},
 year = {1980},
 language = {English},
 doi = {10.1007/BF01363899},
 url = {https://eudml.org/doc/163405},
 zbMATH = {3651204},
 Zbl = {0418.46041}
}

@Book{Alfsen71,
 Author = {Alfsen, E. M.},
 Title = {Compact convex sets and boundary integrals},
 FSeries = {Ergebnisse der Mathematik und ihrer Grenzgebiete},
 Volume = {57},
 Series = {Ergeb. Math. Grenzgeb.},
 Year = {1971},
 Publisher = {Springer-Verlag, Berlin},
 zbMATH = {3333596},
 Zbl = {0209.42601}
}

@article{AlfAnd,
 author = {Alfsen, Erik M. and Andersen, T. B.},
 title = {Split faces of compact convex sets},
 fjournal = {Proceedings of the London Mathematical Society. Third Series},
 journal = {Proc. Lond. Math. Soc. (3)},
 issn = {0024-6115},
 volume = {21},
 pages = {415--442},
 year = {1970},
 language = {English},
 doi = {10.1112/plms/s3-21.3.415},
 zbMATH = {3329305},
 Zbl = {0207.12204}
}

@article{Sher51,
 author = {Sherman, S.},
 title = {Order in operator algebras},
 fjournal = {American Journal of Mathematics},
 journal = {Am. J. Math.},
 issn = {0002-9327},
 volume = {73},
 pages = {227--232},
 year = {1951},
 language = {English},
 doi = {10.2307/2372173},
 zbMATH = {3065325},
 Zbl = {0042.35001}
}

@article{vGKDisj,
 author = {Kalauch, Anke and van Gaans, Onno},
 title = {Disjointness in partially ordered vector spaces},
 fjournal = {Positivity},
 journal = {Positivity},
 issn = {1385-1292},
 volume = {10},
 number = {3},
 pages = {573--589},
 year = {2006},
 language = {English},
 doi = {10.1007/s11117-005-0015-0},
 zbMATH = {5070787},
 Zbl = {1109.46006}
}

@article{ASS78,
author = {Alfsen, E. M. and Shultz, F. W. and St{\o}rmer, E.},
year = {1978},
pages = {11–56},
title = {A {G}elfand–{N}aimark theorem for {J}ordan algebras},
volume = {28},
fjournal = {Advances in Mathematics},
journal = {Adv. Math.},
doi = {10.1016/0001-8708(78)90044-0}
}

@book{BraKoe,
 author = {Braun, H. and Koecher, M.},
 title = {Jordan-Algebren},
 fseries = {Grundlehren der Mathematischen Wissenschaften},
 series = {Grundlehren Math. Wiss.},
 issn = {0072-7830},
 volume = {128},
 year = {1966},
 publisher = {Springer-Verlag, Berlin},
 zbMATH = {3234486},
 Zbl = {0145.26001}
}

@book{SakCW,
 author = {Sakai, S.},
 title = {{{\(C^ *\)}}-algebras and {{\(W^ *\)}}-algebras},
 fseries = {Ergebnisse der Mathematik und ihrer Grenzgebiete},
 series = {Ergeb. Math. Grenzgeb.},
 volume = {60},
 year = {1971},
 publisher = {Springer-Verlag, Berlin},
 language = {English},
 zbMATH = {3348793},
 Zbl = {0219.46042}
}

@InProceedings{GluckBands,
author={Gl{\"u}ck, J.},
title={On Disjointness, Bands and Projections in Partially Ordered Vector Spaces},
booktitle={Positivity and its Applications},
year={2021},
publisher={Springer International Publishing, Cham},
pages={141-171},
editor={Kikianty, E.
and Mabula, M.
and Messerschmidt, M.
and van der Walt, J. H. 
and Wortel, M.},
}

@article{UpmDer,
 ISSN = {00255521, 19031807},
 URL = {http://www.jstor.org/stable/24491372},
 author = {Harald Upmeier},
 journal = {Math. Scand.},
 number = {2},
 pages = {251--264},
 publisher = {Aarhus Univ., Aarhus},
 title = {Derivations of {J}ordan {C}*-algebras},
 urldate = {2026-04-07},
 volume = {46},
 year = {1980}
}

@Book{AS03,
 Author = {Alfsen, E. M. and Shultz, F. W.},
 Title = {Geometry of state spaces of operator algebras},
 ISBN = {0-8176-4319-2},
 Year = {2003},
 Publisher = {Birkh{\"a}user, Boston, MA},
 zbMATH = {1885140},
 Zbl = {1042.46001}
}

@book{HOSt84,
 author = {Hanche-Olsen, H. and St{\o}rmer, E.},
 title = {Jordan operator algebras},
 fseries = {Monographs and Studies in Mathematics},
 series = {Monogr. Stud. Math.},
 volume = {21},
 year = {1984},
 publisher = {Pitman, Boston, MA},
 zbMATH = {3893796},
 Zbl = {0561.46031}
}

@phdthesis{vanHaandel,
    author = {van Haandel, Maris},
    title = {Completions in Riesz space theory},
    school = {Katholieke Universiteit Nijmegen (now Radboud Universiteit Nijmegen)},
    year = {1993},
}

@article{KadAL,
 author = {Kadison, Richard V.},
 title = {Order properties of bounded self-adjoint operators},
 fjournal = {Proceedings of the American Mathematical Society},
 journal = {Proc. Am. Math. Soc.},
 issn = {0002-9939},
 volume = {2},
 pages = {505--510},
 year = {1951},
 language = {English},
 doi = {10.2307/2031784},
 zbMATH = {3066163},
 Zbl = {0043.11501}
}

@article{Archbold,
 author = {Archbold, R. J.},
 title = {Prime {{\(C^ *\)}}-algebras and antilattices},
 fjournal = {Proceedings of the London Mathematical Society. Third Series},
 journal = {Proc. Lond. Math. Soc. (3)},
 issn = {0024-6115},
 volume = {24},
 pages = {669--680},
 year = {1972},
 language = {English},
 doi = {10.1112/plms/s3-24.4.669},
 zbMATH = {3371046},
 Zbl = {0234.46063}
}

@article{KaRovG,
 author = {Kalauch, Anke and Roelands, Mark and van Gaans, Onno},
 title = {Order theoretical structures in atomic {JBW}-algebras: disjointness, bands, and centres},
 fjournal = {Positivity},
 journal = {Positivity},
 issn = {1385-1292},
 volume = {28},
 number = {1},
 note = {Paper No. 10},
 year = {2024},
 language = {English},
 doi = {10.1007/s11117-023-01024-1},
 zbMATH = {7805346},
 Zbl = {1544.46016}
}

@book {Sa80,
    AUTHOR = {Satake, I.},
     TITLE = {Algebraic structures of symmetric domains},
    SERIES = {Kan\^o{} Memorial Lectures},
    VOLUME = {4},
 PUBLISHER = {Iwanami Shoten, Tokyo; Princeton University Press, Princeton,
              NJ},
      YEAR = {1980},
     PAGES = {xvi+321},
   MRCLASS = {32-02 (17C35 32Mxx 53C35)},
  MRNUMBER = {591460},
MRREVIEWER = {S.\ Murakami},
}

@article{AHOS,
 author = {Alfsen, E.M. and Hanche-Olsen, H. and Shultz, F.W.},
 title = {State spaces of {C}*-algebras},
 fjournal = {Acta Mathematica},
 journal = {Acta Math.},
 issn = {0001-5962},
 volume = {144},
 pages = {267--305},
 year = {1980},
 language = {English},
 doi = {10.1007/BF02392126},
 zbMATH = {3717977},
 Zbl = {0458.46047}
}

@article{CenterAK,
 author = {Alfsen, Erik M. and Andersen, Tage Bai},
 title = {On the concept of centre in {$A(K)$}},
 journal = {J. Lond. Math. Soc. (2)},
 issn = {0024-6107},
 volume = {4},
 pages = {411--417},
 year = {1972},
 language = {English},
 doi = {10.1112/jlms/s2-4.3.411},
 zbMATH = {3367574},
 Zbl = {0232.46016}
}

@misc{ShirshovCohn,
  author = {Roelands, Mark and Tiersma, Samuel},
  title  = {On the {S}hirshov--{C}ohn theorem for {JB}-algebras},
  year   = {Preprint, 2026},
  eprint = {arXiv:2605.24427},
}

@book{Ped79,
 author = {Pedersen, G.K.},
 title = {C*-algebras and their automorphism groups},
 fseries = {London Mathematical Society Monographs},
 series = {Lond. Math. Soc. Monogr.},
 volume = {14},
 year = {1979},
 publisher = {Academic Press, London},
 language = {English},
 zbMATH = {3647575},
 Zbl = {0416.46043}
}

@book{DunSch58,
 author = {Dunford, N. and Schwartz, J.T.},
 title = {Linear operators, {p}art {I}: {general} theory},
 year = {1958},
 language = {English},
 publisher = {Wiley, New York, NY},
 howpublished = {Pure and {Applied} {Mathematics}. {Vol}. 7. {New} {York} and {London}: {Interscience} {Publishers}. xiv, 858 p. (1958).},
 zbMATH = {3137662},
 Zbl = {0084.10402}
}

@article{Edw79,
author = {Edwards, C. M.},
title = {On the Facial Structure of a {J}{B}-Algebra},
journal = {J. Lond. Math. Soc. (2)},
volume = {19},
number = {2},
pages = {335-344},
year = {1979}
}

@book{Topping65,
 author = {Topping, D. M.},
 title = {Jordan algebras of self-adjoint operators},
 fseries = {Memoirs of the American Mathematical Society},
 series = {Mem. Am. Math. Soc.},
 issn = {0065-9266},
 volume = {53},
 isbn = {978-0-8218-1253-2; 978-0-8218-9998-4},
 year = {1965},
 publisher = {American Mathematical Society, Providence, RI},
 language = {English},
 doi = {10.1090/memo/0053},
 zbMATH = {3222371},
 Zbl = {0137.10203}
}

@article{Edw77,
author = {Edwards, C. M.},
title = {Ideal Theory in {J}{B}-Algebras},
journal = {J. Lond. Math. Soc. (2)},
volume = {16},
number = {3},
pages = {507-513},
year = {1977}
}

@article{KaLevG,
author = {Kalauch, A. and Lemmens, B. and van Gaans, O.},
year = {2014},
title = {Riesz completions, functional representations, and anti-lattices},
volume = {18},
number = {1},
pages = {201-218},
journal = {Positivity},
doi = {10.1007/s11117-013-0240-x}
}

@book{preRsz,
 author = {Kalauch, A. and van Gaans, O.},
 title = {Pre-Riesz spaces},
 fseries = {De Gruyter Expositions in Mathematics},
 series = {De Gruyter Expo. Math.},
 issn = {0938-6572},
 volume = {66},
 isbn = {978-3-11-047539-5; 978-3-11-047629-3},
 year = {2019},
 publisher = {De Gruyter, Berlin},
 language = {English},
 doi = {10.1515/9783110476293},
 zbMATH = {6944287},
 Zbl = {1430.46002}
}

@article {JankoLoc,
    AUTHOR = {Stennder, Janko},
     TITLE = {Localization in pre-{R}iesz spaces and factorization of
              multilinear {R}iesz* homomorphisms},
   JOURNAL = {Positivity},
    VOLUME = {29},
      YEAR = {2025},
    NUMBER = {3},
      ISSN = {1385-1292,1572-9281},
      note = {Paper No. 36},
   MRCLASS = {46A40 (06F20 47B65)},
  MRNUMBER = {4910988},
MRREVIEWER = {Bahri\ Turan},
       DOI = {10.1007/s11117-025-01128-w},
       URL = {https://doi.org/10.1007/s11117-025-01128-w},
}

@article {UpmAut,
    AUTHOR = {Upmeier, Harald},
     TITLE = {Automorphism groups of {J}ordan {$C\sp{\ast} $}-algebras},
   JOURNAL = {Math. Z.},
  FJOURNAL = {Mathematische Zeitschrift},
    VOLUME = {176},
      YEAR = {1981},
    NUMBER = {1},
     PAGES = {21--34},
      ISSN = {0025-5874,1432-1823},
   MRCLASS = {46L05 (17C65)},
  MRNUMBER = {606168},
MRREVIEWER = {E.\ St\o rmer},
       DOI = {10.1007/BF01258901},
       URL = {https://doi.org/10.1007/BF01258901},
}

@book {Jameson,
    AUTHOR = {Jameson, Graham},
     TITLE = {Ordered linear spaces},
    SERIES = {Lecture Notes in Mathematics},
    VOLUME = {141},
 PUBLISHER = {Springer-Verlag, Berlin},
      YEAR = {1970},
     PAGES = {xv+194},
   MRCLASS = {46A40},
  MRNUMBER = {438077},
MRREVIEWER = {Alan\ J.\ Ellis},
}

@article {NgDual,
    AUTHOR = {Ng, {K}ung-{F}u},
     TITLE = {The duality of partially ordered {B}anach spaces},
   JOURNAL = {Proc. London Math. Soc. (3)},
  FJOURNAL = {Proceedings of the London Mathematical Society. Third Series},
    VOLUME = {19},
      YEAR = {1969},
     PAGES = {269--288},
      ISSN = {0024-6115,1460-244X},
   MRCLASS = {46.06},
  MRNUMBER = {247426},
MRREVIEWER = {R.\ D.\ McWilliams},
       DOI = {10.1112/plms/s3-19.2.269},
       URL = {https://doi.org/10.1112/plms/s3-19.2.269},
}

@article {IdealCentre,
    AUTHOR = {Dixmier, J.},
     TITLE = {Ideal center of a {$C\sp{\ast} $}-algebra},
   JOURNAL = {Duke Math. J.},
  FJOURNAL = {Duke Mathematical Journal},
    VOLUME = {35},
      YEAR = {1968},
     PAGES = {375--382},
      ISSN = {0012-7094,1547-7398},
   MRCLASS = {46.65},
  MRNUMBER = {230138},
MRREVIEWER = {E.\ St\o rmer},
       URL = {http://projecteuclid.org/euclid.dmj/1077377623},
}

@article {Wils,
    AUTHOR = {Wils, Wilbert},
     TITLE = {The ideal center of partially ordered vector spaces},
   JOURNAL = {Acta Math.},
  FJOURNAL = {Acta Mathematica},
    VOLUME = {127},
      YEAR = {1971},
     PAGES = {41--77},
      ISSN = {0001-5962,1871-2509},
   MRCLASS = {46A40},
  MRNUMBER = {463881},
MRREVIEWER = {G.\ K.\ Pedersen},
       DOI = {10.1007/BF02392051},
       URL = {https://doi.org/10.1007/BF02392051},
}

@article{HOSplit,
 author = {Hanche-Olsen, Harald},
 title = {Split faces and ideal structure of operator algebras},
 fjournal = {Mathematica Scandinavica},
 journal = {Math. Scand.},
 issn = {0025-5521},
 volume = {48},
 pages = {137--144},
 year = {1981},
 language = {English},
 doi = {10.7146/math.scand.a-11906},
 url = {https://eudml.org/doc/166744},
 zbMATH = {3725100},
 Zbl = {0463.46054}
}

@misc{Jokela,
      title={Disjointness, Orthogonality and Commutativity in {C}*-Algebras}, 
      author={Jani Jokela},
      year={Preprint, 2026},
      eprint={arXiv:2611.31425},
      archivePrefix={arXiv},
      primaryClass={math.OA},
      url={https://arxiv.org/abs/2611.31425}, 
}

@article{HOJCStr,
title={On the Structure and Tensor Products of {JC}-Algebras},
volume={35},
DOI={10.4153/CJM-1983-059-8},
number={6},
journal={Canad. J. Math.},
author={Hanche-Olsen, Harald},
year={1983},
pages={1059–1074}
}

@article{KLvGBands,
 author = {Kalauch, Anke and Lemmens, Bas and van Gaans, Onno},
 title = {Bands in partially ordered vector spaces with order unit},
 fjournal = {Positivity},
 journal = {Positivity},
 issn = {1385-1292},
 volume = {19},
 number = {3},
 pages = {489--511},
 year = {2015},
 language = {English},
 doi = {10.1007/s11117-014-0311-7},
 zbMATH = {6484281},
 Zbl = {1334.46003}
}

@article{GlimmI,
 author = {Glimm, J.},
 title = {Type {I} {{\(C^ *\)}}-algebras},
 fjournal = {Annals of Mathematics. Second Series},
 journal = {Ann. Math. (2)},
 issn = {0003-486X},
 volume = {73},
 pages = {572--612},
 year = {1961},
 language = {English},
 doi = {10.2307/1970319},
 zbMATH = {3244875},
 Zbl = {0152.33002}
}

@book {Zaanen1,
    AUTHOR = {Luxemburg, W. A. J. and Zaanen, A. C.},
     TITLE = {Riesz spaces. {V}ol. {I}},
    SERIES = {North-Holland Mathematical Library},
 PUBLISHER = {North-Holland Publishing Co., Amsterdam-London; American
              Elsevier Publishing Co., Inc., New York},
      YEAR = {1971},
     PAGES = {xi+514},
   MRCLASS = {46A40 (06A65)},
  MRNUMBER = {511676},
MRREVIEWER = {S.\ J.\ Bernau},
}

\end{document}